\documentclass[11pt]{amsart}
\usepackage{graphicx} 
\usepackage{amssymb,amscd,color,latexsym,epsfig,xypic,hyperref,changepage, slashed}
\usepackage[mathscr]{euscript}
\usepackage{tikz-cd}
\usepackage{tikz}
\usetikzlibrary{calc,trees,positioning,arrows,chains,shapes.geometric,%
    decorations.pathreplacing,decorations.pathmorphing,shapes,%
    matrix,shapes.symbols,arrows.meta}

\tikzcdset{tikzcd left hook/.tip = {cm left hook[scale=2]},
                 tikzcd right hook/.tip = {cm left hook[scale=2,swap]}}

\DeclareFontFamily{OT1}{rsfs}{}
\DeclareFontShape{OT1}{rsfs}{n}{it}{<-> rsfs10}{}
\DeclareMathAlphabet{\curly}{OT1}{rsfs}{n}{it}

\DeclareFontFamily{U}{mathb}{\hyphenchar\font45}
\DeclareFontShape{U}{mathb}{m}{n}{
      <5> <6> <7> <8> <9> <10> gen * mathb
      <10.95> mathb10 <12> <14.4> <17.28> <20.74> <24.88> mathb12
      }{}
\DeclareSymbolFont{mathb}{U}{mathb}{m}{n}

\makeatletter
\newcommand{\eqnum}{\refstepcounter{equation}\textup{\tagform@{\theequation}}}
\makeatother
\renewcommand\;{\hspace{.6pt}}

\newcommand\C{\mathbb C}
\newcommand\Q{\mathbb Q}
\newcommand\R{\mathbb R}

\newcommand\Z{\mathbb Z}

\newcommand\HH{\mathbb H}

\newcommand\LL{\mathbb L}

\newcommand\PP{\mathbb P}

\newcommand\cO{\mathcal O}

\renewcommand\cD{\mathcal D}
\newcommand\cE{\mathcal E}
\newcommand\cF{\mathcal F}

\newcommand\cI{\mathcal I}

\renewcommand\cL{\mathcal L}
\newcommand\cM{\mathcal M}
\newcommand\cN{\mathcal N}
\newcommand\cP{\mathcal P}

\newcommand\cZ{\mathcal Z}
\renewcommand\t{\mathfrak t}
\newcommand\g{\mathfrak g}

\renewcommand\d{\mathsf d}

\newcommand\eps{\epsilon}

\renewcommand\({\big(}
\renewcommand\){\big)}

\makeatletter
\newcommand{\so}{\ \ext@arrow 0359\Rightarrowfill@{}{\hspace{3mm}}\ }
\makeatother
\newcommand{\rt}[1]{\xrightarrow{\ #1\ }}
\newcommand\To{\longrightarrow}

\newcommand\into{\hookrightarrow}
\newcommand{\Into}{\ensuremath{\lhook\joinrel\relbar\joinrel\rightarrow}}
\newcommand\onto{\to\hspace{-3mm}\to}

\newcommand\Mapsto{\longmapsto}

\renewcommand\_{^{}_}

\newcommand{\mat}[4]{\left(\begin{array}{cc} \!\!#1 & #2\!\! \\ \!\!#3 &
#4\!\!\end{array}\right)}
\newcommand\<{\langle}
\renewcommand\>{\rangle}

\newfont{\bigtimesfont}{cmsy10 scaled \magstep5}
\newcommand{\bigtimes}{\mathop{\lower0.9ex\hbox{\bigtimesfont\symbol2}}}
\renewcommand\={\ =\ }

\newcommand\dbar{\overline\partial}
\newcommand\udot{^{\bullet}}
\newcommand{\Wedge}{\mbox{\Large $\wedge$}}

\DeclareMathSymbol{\lefttorightarrow}{3}{mathb}{"FC}
\DeclareMathSymbol{\righttoleftarrow}{3}{mathb}{"FD}

\newcommand\op{\operatorname}
\newcommand\pt{\op{pt}}

\newcommand\ch{\op{ch}}
\newcommand\rk{\op{rank}}
\newcommand\vir{\op{vir}}
\newcommand\vd{\op{vd}}

\newcommand\im{\op{im}}
\newcommand\id{\op{id}}

\newcommand\Hom{\op{Hom}}
\renewcommand\hom{\curly H\!om}
\newcommand\End{\op{End}}
\newcommand\Ext{\op{Ext}}

\newcommand\Pic{\op{Pic}}

\newcommand\Spec{\op{Spec}}

\newcommand\Sym{\op{Sym}}

\renewcommand\t{\mathfrak t}
\renewcommand\g{\mathfrak g}

\newcommand\cd{\begin{tikzcd}}
\newcommand\ecd{\end{tikzcd}}
\renewcommand\mat[1]{\begin{pmatrix} #1 \end{pmatrix}}

\newcommand\beq[1]{\begin{equation}\label{#1}}
\newcommand\eeq{\end{equation}}
\newcommand\beqa{\begin{eqnarray*}}
\newcommand\eeqa{\end{eqnarray*}}

\newcommand\arXiv[1]{\href{http://arxiv.org/abs/#1}{arXiv:#1}}
\newcommand\mathAG[1]{\href{http://arxiv.org/abs/math/#1}{math.AG/#1}}

\newcommand\mathDG[1]{\href{http://arxiv.org/abs/math/#1}{math.DG/#1}}
\newcommand\hepth[1]{\href{http://arxiv.org/abs/hep-th/#1}{hep-th/#1}}

\DeclareRobustCommand{\SkipTocEntry}[3]{}
\makeatletter
\newcommand\@dotsep{4.5}
\def\@tocline#1#2#3#4#5#6#7{\relax
  \ifnum #1>\c@tocdepth 
  \else
    \par \addpenalty\@secpenalty\addvspace{#2}%
    \begingroup \hyphenpenalty\@M
    \@ifempty{#4}{%
      \@tempdima\csname r@tocindent\number#1\endcsname\relax
    }{%
      \@tempdima#4\relax
    }%
    \parindent\z@ \leftskip#3\relax \advance\leftskip\@tempdima\relax
    \rightskip\@pnumwidth plus1em \parfillskip-\@pnumwidth
    #5\leavevmode #6\relax
    \leaders\hbox{$\m@th
      \mkern \@dotsep mu\hbox{.}\mkern \@dotsep mu$}\hfill
    \hbox to\@pnumwidth{\@tocpagenum{#7}}\par
    \nobreak
    \endgroup
  \fi}
\makeatother

\makeatletter \@addtoreset{equation}{section} \makeatother
\renewcommand{\theequation}{\thesection.\arabic{equation}}
\newtheorem{defn}[equation]{Definition}
\newtheorem{thm}[equation]{Theorem}
\newtheorem*{thm*}{Theorem}
\newtheorem{lem}[equation]{Lemma}
\newtheorem{cor}[equation]{Corollary}
\newtheorem{prop}[equation]{Proposition}
\newtheorem{conj}[equation]{Conjecture}

\theoremstyle{definition}
\newtheorem{rmk}[equation]{Remark}
\newtheorem{ex}[equation]{Example}

\title[$PU(r)$ monopole equations]{A $(-2)$-shifted symplectic structure for the $PU(r)$ monopole equations}
\author{Martijn Kool, Jan Manschot and Richard P. Thomas}

\begin{document}
\begin{abstract} \noindent 
We define a new enumerative sheaf theory on algebraic surfaces using
nonabelian Seiberg-Witten equations and $(-2)$-shifted symplectic
structures. The compact moduli space admits a $\C^*$ action with two
fixed loci: the instanton locus (the moduli space of stable
sheaves) and the monopole locus parametrising lower rank
objects.

This ultimately reduces all instanton invariants to known integrals over Hilbert schemes. It gives a much simpler proof of Mochizuki’s formula and proves two generalisations. It has applications to the universality of Segre invariants, the equivalence of Donaldson and Seiberg-Witten invariants, and it extends known Vafa-Witten calculations.

We argue the invariants provide a mathematical definition of the partition function of topologically twisted $\cN=2$
supersymmetric Yang-Mills theory with gauge group $SU(r)$ and a hypermultiplet in the fundamental representation (SQCD), formulated on an algebraic surface. \vspace{-6mm} 
\end{abstract}


\maketitle


\section{Introduction}
\label{intro}
Fix a smooth connected polarised complex surface $(S,\cO_S(1))$ and a line bundle $L$ on $S$. We consider torsion-free coherent sheaves $E$ with fixed Chern classes $(r\ge2,c_1(L),c_2)$ together with fields
\beq{abe}
\alpha\in H^0(E),\quad\beta\in\Hom(E,K_S),\quad\eps \colon L\rt\sim\det E.
\eeq
(Later we will twist $E$ by a line bundle \eqref{twist} which we ignore for now.)
In this paper we introduce a moduli space of quadruples $(E,\alpha,\beta,\eps)$ satisfying
\begin{itemize}
\item $(\alpha\circ\beta)\_0\,=\,0\,\in\,\Hom(E,E\otimes K_S)\_0$ and
\item the stability condition of Definition \ref{stble}: $p\_G<p\_{E/F}$ for all saturated subsheaves $0\ne G \subseteq F\subsetneq E$ with $G\subseteq\ker\beta$ and $\im\alpha\subseteq F$.
\end{itemize}
By the first condition $\alpha\circ\beta$ is a multiple of the identity, but it is rank 1 and so vanishes (as does its trace $\beta\circ\alpha$). In turn this implies that \emph{at least one of $\alpha,\,\beta$ is zero}\footnote{This only holds at closed points of moduli space, it need not hold over nonreduced bases such as $\C[u,v]/(u^2,v^2)$ where $\alpha=(u,v),\,\beta=(v,u)$ satisfy $(\alpha\circ\beta)\_0=0$ but $\alpha\circ\beta\ne0$.\label{fn1}} and the moduli space $\cM=\cM_\alpha\cup\cM_\beta$ is a union of two pieces
\begin{itemize}
\item the $\alpha$-branch $\cM_\alpha$, on which $\beta\equiv0$ and
\item the $\beta$-branch $\cM_\beta$, on which $\alpha\equiv0$,
\end{itemize}
meeting in the ``instanton locus" $\cM^L_{\op{inst}}$ of (semi)stable sheaves $(E,0,0,\eps)$.

Throughout the paper we assume for simplicity that $(r,c_1(L),c_2)$ are chosen so that stable\,=\,semistable; for instance when $r=2$ and $\deg E$ is odd. The moduli space $\cM$ is then a projective Deligne-Mumford stack. It does \emph{not} admit a perfect obstruction theory \cite{BF} in general, but we prove it carries a \emph{$(-2)$-shifted symplectic structure} with symmetric virtual tangent bundle
$$
R\Hom(E,E)\_0\xrightarrow{(\alpha,\beta)}R\Gamma(E)\oplus R\Hom(E,K_S)\xrightarrow{(-\beta,\alpha)}R\Hom(E,E\otimes K_S)\_0
$$
at $(E,\alpha,\beta,\eps)$. Thus it inherits a virtual cycle from \cite{BJ,OT1,KP1},
$$
[\cM]^{\vir}\ \in\ A_{\vd}(\cM), \quad\text{where } \vd\,=\,\chi(\cO_S)-\chi(E,E)+\chi(E)
$$
is \emph{half} the rank of the virtual tangent bundle.

Moreover, $\cM$ carries a $\C^*$ action\footnote{This is where the framing $\eps$ of $\det E$ is crucial; without it we would have an isomorphism $\lambda^{-1} \cdot\id_E \colon (E,\lambda\alpha,\lambda^{-1}\beta)\rt\sim(E,\alpha,\beta)$.
\label{epsfootnote}}
given by scaling $\alpha$ and $\beta$,
\beq{acshun}
(E,\alpha,\beta,\eps)\ \Mapsto\ (E,\lambda\alpha,\lambda^{-1}\beta,\eps) \quad\text{ for }\lambda\,\in\,\C^*
\eeq
with two fixed loci
\begin{enumerate}
\item[(I)] The instanton locus $\cM^L_{\op{inst}}$ of stable sheaves $(E,0,0,\eps)$. 
\item[(M)] The $\alpha$- and $\beta$-branches of the ``\emph{monopole locus}" where $E\cong A\oplus B$ splits into at least two factors, with the field $\alpha$ or $\beta$ taking nonzero values in precisely one of them. 
\end{enumerate}
The virtual cycle lifts naturally to $A^{\C^*}_{\vd}(\cM)$ so we may use the virtual localisation formula of \cite{OT1} to express integrals of equivariant classes in terms of integrals on (I) and (M).

We begin with the integral of the equivariant class 1,
\beq{int1}
\int_{[\cM]^{\vir}}1\ \in\ t^{-\vd}\cdot\Q,
\eeq
where $t=c_1(\t)\in H^2(B\C^*)$ is the equivariant parameter\,---\,the first Chern class of the weight one irreducible representation $\t$ of $\C^*$. Some results are
\begin{enumerate}
\item We re-express the instanton contribution (I) to the integral \eqref{int1} as the virtual Segre integrals of \cite{GK3}; see Section \ref{sec:inst}. This was anticipated from the physical perspective in \cite{AFM2, FMM}.
\item When $h^{2,0}(S)>0$ there is a remarkable duality between the contribution to \eqref{int1} of the $\alpha$- and $\beta$-branches of the monopole locus. For $r=2$, we show that their sum becomes independent of the polarization $\cO_S(1)$ and removes the stability condition altogether; see Theorem \ref{thm:added}. \item When $r=2$ we express the monopole contribution (M) in terms of Hilbert schemes and, when $h^{2,0}(S)>0$, use \cite{GT2} to evaluate them in terms of Seiberg-Witten invariants; see Proposition \ref{prop:univmono}.
\item When $\vd>0$ the invariant \eqref{int1} is zero for dimension reasons, giving (I)\,=\,$-$(M). Therefore, for $r=2$ and surfaces with $h^{2,0}(S)>0$, we express the Segre integrals in terms of Seiberg-Witten invariants and universal functions, establishing part of \cite[Conjecture 2.8]{GK3} in the range $\vd>0$; see Corollary \ref{cor:Segre}.
\item The invariants \eqref{int1} can be nonzero for $\vd=0$ and, perhaps counterintuitively, $\vd<0$, but vanish for $\vd>0$. Thus their generating series is a \emph{finite} Laurent series which we show in Section \ref{sec:univSegre} agrees perfectly with the evaluation of partition functions of topologically twisted $\cN=2$ supersymmetric Yang-Mills theory with a hypermultiplet in the fundamental representation (or ``SQCD") on smooth, oriented four-manifolds \cite{AFM2, FMM}.
\item More generally, in Section \ref{sec:univinst} we evaluate \emph{any} instanton integral when $r=2$ and $h^{2,0}(S)>0$. We replace 1 in \eqref{int1} by a polynomial expression in slant products with the Chern character of the universal sheaf and use the line bundle twist \eqref{vv} below to arrange that the integral over $\cM$ vanishes for degree reasons. Then the localisation formula expresses the instanton integral in terms of monopole contributions. These are Seiberg-Witten invariants and integrals over Hilbert schemes; see Theorem \ref{thm:Mochistyle}.
\item This gives a much simpler proof of Mochizuki's formula \cite[Theorem 1.4.6]{M2} used in \cite{GNY3} to prove the Donaldson\,=\,Seiberg-Witten formula. We also prove two generalisations. The first is ``\emph{the strong form of Mochizuki's formula}" conjectured in \cite{GNY3}. The second is an extension to $b_1(S) > 0$, which allows us to extend previous calculations of the instanton part of Vafa-Witten invariants \cite{TT1} to the $b_1(S)>0$ case; see Corollary \ref{cor:strongMoc}.
\end{enumerate}

\subsection{Line bundle twist}\label{Twist} Replacing $E$ by $V=E\otimes L^{-1/r}$ (when $L=\det E$ has an $r$th root) gives a trivial determinant bundle invariant under twisting $E$ by line bundles (at least when $b_1(S)=0$). Further twisting by $K_S^{1/2}$ gives something more symmetric between $\alpha$ and $\beta$ and makes better contact with the Dirac operators used in the physics literature.

Whether these twists exist or not, more generally we can choose another line bundle $\cL$ (not to be confused with $L=\det E$) with
\beq{mod}
\begin{aligned}
c_1(\cL) &\,=\, c_1(E)+sc_1(S)\hspace{-5mm}&&\mod r && \text{ when }r\,=\,2s\text{ is even,} \\
c_1(\cL) &\,=\, 2c_1(E)+rc_1(S)\hspace{-5mm}&&\mod 2r && \text{ when $r$ is odd.}
\end{aligned}
\eeq
In the first case there is an $r$th root of $L^{-1}\otimes K_S^s\otimes\cL$ which we may twist \nolinebreak by,
\beq{twist}
E'\ :=\ E\otimes(\det E)^{-\frac1r}\otimes K_S^{\frac12}\otimes\cL^{\frac1r},
\eeq
and in the second case we may twist by a $(2r)$th root of $L^{-2}\otimes K_S^r\otimes\cL$,
\beq{twist2}
E'\ :=\ E\otimes(\det E)^{-\frac1r}\otimes K_S^{\frac12}\otimes\cL^{\frac1{2r}}.
\eeq
Twisting by a line bundle changes very little\,---\,except the stability condition \eqref{stayble} to second order, but under good conditions (like $r=2$ and odd $\deg E$) it is equivalent to slope stability \eqref{slopes} which \emph{is} invariant under twisting. So in the next Sections we work with the sheaves $E$, developing theory that we will apply, from Section \ref{sec:univ} onwards, to the sheaves $E'$ (\ref{twist}, \ref{twist2}) instead.\medskip

We make crucial use of the extra flexibility that $\cL$ gives us in Section \ref{sec:univinst}. By choosing it arbitrarily positive we can ensure that
\beq{vv}
\vd(\cM)\ >\ v\,:=\,\vd(\cM^L_{\op{inst}})
\eeq
and so arrange that degree $v$ insertions integrate to zero over $\cM$ while localising to standard $(\otimes\cL)$-independent integrals over $\cM^L_{\op{inst}}$. Thus, in principle, we get expressions for \emph{any} instanton integral in terms of monopole contributions.

Notice this condition \eqref{vv} has a very different flavour to the condition $\vd>0$ used in the Segre application in (4) above. For fixed $L$ and $\cL$ the latter is a lower bound for the discriminant $\Delta(E)$ of $E$; hence for infinitely many $\Delta(E)$ it gives an equivalence between Segre integrals and Seiberg-Witten invariants. Conversely, for fixed $L$ and $\cL$,
the condition $\vd>v$ \eqref{vv} is an upper bound for the discriminant $\Delta(E)$, so equates instanton and monopole integrals for only finitely many values of $\Delta(E)$. However, by then varying $\cL$ without changing the instanton integral, we can relate it to a monopole integral for arbitrary $\Delta(E)$.

\subsection*{Pidstrigach-Tyurin programme}
When $r=2$ our working gives an algebro-geometric realisation of the Pidstrigach-Tyurin programme \cite{FL1, PT} to use the nonabelian Seiberg-Witten equations to interpolate between the Donaldson theory (I) and abelian Seiberg-Witten theory (M) of four-manifolds $X$.

Our use of the virtual localisation formula \cite{OT1} replaces their cobordism argument when $X$ is an algebraic surface $(S,\cO_S(1))$.
Our condition \eqref{vv} ensuring the positive virtual codimension $\vd-\,v$ of $\cM^L_{\op{inst}}\subset\cM$  mirrors Feehan-Leness \cite[Theorem 1]{FL2} and Mochizuki \cite[Theorem 1.4.6]{M2}.


\subsection*{Outlook}
There are a number of natural generalisations for future investigation, some of which we will address in \cite{KMT}.
\begin{itemize}
\item Varying $L$ instead of fixing it, by working relative to $\Pic_{c_1(E)}(S)$ to define slightly different invariants when $b_1(S)\ne0$.
\item Extending the theory to the strictly semistable case by developing a Joyce-Song pair version\,---\,involving quintuples $(E,\alpha,\beta,\eps,s)$ with $s\in H^0(E(N))$\,---\,and using the CY$^4$ wall crossing formula \cite{BKLT}.
\item Studying the $K$-theoretic invariants $\chi\(\cO^{\vir}_{\cM}\otimes V)$ for insertions $V$.
\item Doing higher rank calculations, using (induction on) the rank reduction result (I)$\,=-$(M) above.
\item Studying the $h^{2,0}(S)=0$ case, where things are more complicated as the miraculous coincidence of the $\alpha$- and $\beta$-branch calculations of Theorem \ref{thm:added} no longer occurs.
\item Studying the monopole equation for multiple spinors $(\alpha^j,\beta^j)$, $j=1,\dots, N_f\leq 4$ \cite{BW, DGP, AFM2, FMM}.
\item Finding a link to Bojko's 4d-2d correspondence \cite{Boj}. 
\end{itemize}

\subsection*{Notation} We use $\pi_A,\,\pi_B$ to denote the projections from a product $A\times B$ to $A$ and $B$ respectively.

We suppress pullbacks when it makes notation more readable.

We often abbreviate tensor products and intersection numbers, so for line bundles $L_1, L_2$, the expression $L_1L_2$ might mean $L_1 \otimes L_2$  or $\int_S c_1(L_1) c_1(L_2)$  depending on the context (which we hope should make it obvious).

We use ${}^\vee$ for derived dual of complexes and $^*$ for duals of vector spaces and vector bundles.

\subsection*{Acknowledgements} We thank Elias Furrer, Lothar G\"ottsche and Gregory Moore for useful discussions and correspondence. M.K. was supported by ERC
Consolidator Grant FourSurf 101087365 and NWO Vici Grant VI.C.252.022. R.P.T. was supported by a Royal Society research professorship.

\subsection*{AI disclosure} ChatGPT-6 Astra Pro was used to discuss ideas, answer questions and proof read the paper. It contributed enormously in Appendices \ref{app1} and \ref{app2} by simplifying the stability condition (after many iterations) and\,---\,most crucially\,---\,finding the references \cite{S1,S2}. This meant we could take the construction of the moduli space (almost) off the shelf, instead of having to do a laborious GIT construction. It also gave a first, truly awful, draft of Appendix \ref{app1}.

\setcounter{tocdepth}{1}
\setcounter{tocdepth}{1}
\begin{adjustwidth}{-15mm}{0cm}
  \tableofcontents
\end{adjustwidth}

\section{The $PU(r)$ monopole equations}\label{moneqn}

This Section describes the physics background, and a differential geometric description of the $PU(r)$ Seiberg-Witten (or monopole) equations on K\"ahler surfaces.
We then give a purely holomorphic description, and show why the differential geometric equations provide a natural ``halving" of the holomorphic equations in the sense of \cite{BJ}. This shows there should be a way to produce a virtual cycle using $(-2)$-shifted symplectic structures,  which is the approach taken in the rest of the paper. So an incurious algebraic geometer could skip this background and start in Section \ref{stabmod}, where the paper begins again in the language of algebraic geometry.

\subsection{Physics background}
The $PU(r)$ monopole equations are a nonabelian analogue of the Seiberg-Witten equations for a $U(1)$ connection \cite{Witten:1994cg}. They arise from $\mathcal{N}=2$ supersymmetric Yang-Mills theory combined with matter fields in the fundamental representation (or ``$\mathcal{N}=2$ SQCD"), much like the quark multiplets in quantum chromodynamics. With the
Donaldson-Witten topological twist \cite{Wit1}, this theory is invariant under a BRST symmetry $Q$, which ensures that the theory is formally independent of the metric. 

To formulate the equations, let $X$ be a smooth, oriented four-manifold, and let $P\to X$ be a $G$-principal bundle. For us $G$ will be $SU(2),\,PU(2)\cong SO(3)$ or, more generally, $PU(r)$. Let $V$ be the
$SU(r)$ twisted complex vector bundle associated to its fundamental representation; while it need not exist as a global untwisted bundle it does exist locally (and globally on the $\Z/r\Z$ gerbe of lifts, or as a twisted sheaf).

If $H_1(X,\Z)$ has no $r$-torsion (for instance if it is zero) then the class of $P$ in $H^2(X,\Z/r\Z)$ is the reduction mod $r$ of a class $-c_1(L)\in H^2(X,\Z)$. Then $E=V\otimes L^{1/r}$ is a global untwisted $U(r)$ bundle lifting the $PU(r)$ bundle $P$ (and we can recover the twisted bundle $V$ as $E\otimes\det(E)^{-1/r}$). 

Let $A$ be a connection on $E$ with curvature
$F_{\mu\nu}=\partial_\mu A_\nu-\partial_\nu A_\mu+[A_\mu,A_\nu]\in
\Omega^2(X,\op{ad} E)$. 
We expand $A_\mu$ and $F_{\mu\nu}$ in
terms of generators ${\bf T}^a$, $a=1,\dots, r^2-1$ of the action of $\g$ on its $r$-dimensional representation,
\begin{equation}
A_\mu\=A^a_\mu \, {\bf T}^a,\qquad  F_{\mu\nu}\=F^{a}_{\mu\nu}\, {\bf T}^a.
\end{equation}

We introduce furthermore a bosonic, two-component spinor field $M_{\dot \alpha}\in
\Gamma(S^+\otimes V)$, which is the image of the scalar fields of the hypermultiplet under the Donaldson-Witten twist. While $S^+$ and $V$ may not globally exist separately, we require that $S^+\otimes V$ does exist as a global rank $2r$ bundle. The nonabelian monopole equations for the fundamental representation \cite{HPP1, HPP2, LM1, LM2, LM3} then read,
\begin{equation}
\label{eq:MonEqs}  
\begin{split}
&F^{a+}_{\mu\nu} - \frac{i}{2} (\bar \sigma_{\mu\nu})^{\dot \alpha \dot \beta} \bar
M_{\dot \alpha}\, {\bf T}^a M_{\dot \beta}\=0,\\
&\slashed{D}_{\!A\,}M\=0,
\end{split}  
\end{equation}
where $\bar \sigma_{\mu\nu}$ is a combination of the Pauli matrices $\sigma_\mu$, and $D$ is a covariant derivative for $S^+\otimes V$,
$$
D_{\!A}\=\nabla+A.
$$
The equations \eqref{eq:MonEqs} are invariant under the action of the $U(1)$ flavour symmetry, $M\mapsto e^{i\varphi} M$. The path integral reduces to an equivariant integral over the space of solutions to (\ref{eq:MonEqs}) with the mass $m$ as equivariant parameter\footnote{In the maths language of Section \ref{intro} this is the generator $t\in H^2(B\C^*)$.} for this $U(1)$ action \cite{LM3, LNS}. We can furthermore consider a non-trivial line bundle $\mathcal{L}$ for the flavor symmetry such that $M_{\dot \alpha}\in \Gamma(S^+\otimes V \otimes \mathcal{L}^{1/r})$ for $r$ even, and $\Gamma(S^+\otimes V \otimes \mathcal{L}^{1/2r})$ for $r$ odd. This leads to the bundle $E'$ \eqref{twist}, respectively \eqref{twist2}. \medskip

We will return to the partition function of this theory in Section \ref{pathint}. For now we concentrate on interpreting the equations \eqref{eq:MonEqs} in the case that the four-manifold $X$ is a K\"ahler surface $(S,\omega)$.

\subsection{K\"ahler description}
So fix a K\"ahler surface $(S,\omega)$ with a $C^\infty$ hermitian $U(r)$ vector bundle $E$. Choose the Spin$^c$ structure\footnote{Different choices of Spin$^c$ structure correspond to different twists (\ref{twist}, \ref{twist2}) of $E$.} on $S$ for which the even spinors are $\cO_S\oplus\Omega^{0,2}_S$.
Then the spinor is
\begin{equation}
M\=\left(\begin{array}{c} \alpha \\ \!\!-i\bar\beta\!\! \end{array} \right)\,\in\ \Omega^0(E)\oplus\Omega^{0,2}(E).
\end{equation}
Here $\beta\in \Omega^{2,0}(E^*)$, from which we form $\bar\beta\in\Omega^{0,2}(E)$ by complex conjugation on forms and the hermitian metric on $E$. The other field is
$$
\text{a unitary connection $A$ on $E$ such that}\,\det A\,=\,a,
$$
where $a$ is a \emph{fixed integrable connection} on $L:=\det E$. (That is, $F_a^{0,2}=0$ and $a$ gives $L$ a holomorphic structure.) Thus the $PU(r)$ connection $A_0$ on $\PP(E)$ induced by $A$ on $E$ is the real dynamical field; together with the fixed $a$ this determines $A$.

In this notation the $PU(r)$ monopole equations \eqref{eq:MonEqs} become
\beq{origi}
\begin{aligned}
F_{A_0}^{0,2} &\= (\bar\beta\circ\bar\alpha)\_0, \\
i\omega\cdot F_{A_0} &\= \tfrac18\(\bar\beta\beta-\alpha\bar\alpha\)_0\;, \\
\dbar\_{\!A\;}\alpha + \dbar^*_{\!A\;}\bar\beta &\= 0,
\end{aligned}
\eeq
as studied in \cite{LM1, OkTe, T} for example. Here $(\ )\_0$ denotes the trace-free part; notice $F_{\!A_0}$ also takes values in the trace-free skew  endomorphisms of $E$. We divide the space of solutions by determinant 1 unitary gauge transformations. So $PU(r)$ is a misnomer\,---\,clearly $E$ itself does not arise from a $PU(r)$ representation and the last equation of \eqref{origi} would make no sense if we only knew $A_0$\,---\,but the $SU(r)$ monopole equation is something different so we stick with the standard name. We will see below in \eqref{PUeqns} that the equations decouple to give $F_{A_0}^{0,2}=0$, so $A_0$ defines a holomorphic structure on $\PP(E)$ which, combined with the holomorphic structure $a$ on $L=\det E$, gives a connection $A$ defining a holomorphic structure on $E$.

We express the first and third equations of \eqref{origi} as the vanishing of
\beq{4}
\(F_{A_0}^{0,2},\dbar\_{\!A\;}\alpha\)+\(-(\bar\beta\circ\bar\alpha)\_0,\dbar^*_{\!A\;}\bar\beta\;\)\ \in\ \Omega^{0,2}(\End E)\oplus\Omega^{0,1}(E),
\eeq
which we write as 
\beq{w1w2}
\hspace{14mm}\mathsf{w}_1+\mathsf{w}_2\ \in\ W.
\eeq
We use the natural $L^2$ hermitian metric which $W:=\Omega^{0,2}(\End E)\oplus\Omega^{0,1}(E)$ inherits from the K\"ahler metric on $S$ and the hermitian metric on $E$.

\begin{prop}
The vectors $\mathsf w_1,\,\mathsf w_2$ are orthogonal: $\<\mathsf{w}_1,\mathsf{w}_2\>_{L^2}=0$.
\end{prop}

\begin{proof}
Since $F_{A_0}^{0,2}$ is both trace-free and equal to $F_A^{0,2}$, 
the hermitian inner product $\<\mathsf{w}_1,\mathsf{w}_2\>=0$ is
\[
-\big\<F_{A_0}^{0,2},\,\bar\beta\circ\bar\alpha\big\>+\big\<\;\dbar\_{\!A\;}\alpha,\dbar^*_{\!A\;}\bar\beta\;\big\>
\=-\big\<\;\dbar^2_{\!A}\alpha,\bar\beta\;\big\>+\big\<\;\dbar_{\!A\;}^2\alpha,\bar\beta\;\big\>\=0. \qedhere
\]
\end{proof}

Therefore the $PU(r)$ monopole equation $\mathsf w_1+\mathsf w_2=0$ is equivalent to $\mathsf w_1=0=\mathsf w_2$, giving the vanishing of all 4 components of \eqref{4}.

\subsection{Overdetermined holomorphic description}
Thus $F_A^{0,2}=0$, meaning $\dbar\_{\!A\;}$ defines a holomorphic structure on $E$. We may therefore apply the Hitchin-Kobayashi correspondence of Section \ref{HKc} below to replace the second equation of 
\eqref{origi} by stability\,---\,on enlarging the group that we divide by (from the determinant 1 unitary gauge transformations to those which are special linear). Furthermore, using the complex conjugated Hodge star $\bar*$ we have $\dbar^*_{\!A\;}\bar\beta=\dbar^*_{\!A\;}\bar*\beta=\bar*\dbar_{\!A\;}\beta$ so we end up with the following decoupling into equations in $W$ and $W^*$,
\beq{PUeqns}
\cd[column sep=-1mm, row sep=-2mm]
F_{A_0}^{0,2} &=\ 0\ \in & \Omega^{0,2}(\End E) \\
(\alpha\circ\beta)\_0 &=\ 0\ \in & \Omega^{2,0}(\End E) &\qquad& W \arrow[ull, no head,shorten >=32pt,to path={(\tikztostart) -- (\tikztotarget.north) \tikztonodes}]\arrow[dll, no head,shorten >=0pt,to path={(\tikztostart) -- (\tikztotarget.east) \tikztonodes}] \\
\dbar\_{\!A\;}\alpha &=\ 0\ \in & \Omega^{0,1}(E) &\qquad& W^* \arrow[ull, no head,shorten >=32pt,crossing over,to path={(\tikztostart) -- (\tikztotarget.north) \tikztonodes}]\arrow[dll, no head,shorten >=0pt,to path={(\tikztostart) -- (\tikztotarget.east) \tikztonodes}]\\
\dbar\_{\!A\;}\beta &=\ 0\ \in & \Omega^{2,1}(E^*).
\ecd
\eeq
Hence we now have a purely holomorphic description\,---\,and so the hope of an algebro-geometric theory\,---\,at the expense of the equations lying in $W\oplus W^*$ instead of just $W$ as in \eqref{4}. Thus \eqref{PUeqns} is hopelessly overdetermined, with twice as many equations as unknowns in an infinite dimensional sense. We could fix this by considering the equations as lying in $\ker\dbar_A$, but this can jump as $A$ varies.\footnote{The finite dimensional algebro-geometric view of this is the jumping of the difference
$\(h^0(E)+h^0(E^*\otimes K_S)\)-\(h^1(E)+h^1(E^*\otimes K_S)\)$
in the dimensions of the deformation and obstruction spaces of $(\alpha,\beta)$, due to the presence of the higher obstruction space
$H^2(E)\oplus H^2(E^*\otimes K_S).$}
  
\subsection{Halving the equations: Borisov-Joyce} So we can think of the K\"ahler equations \eqref{origi} as \emph{halving} the holomorphic equations \eqref{PUeqns}.  In the notation \eqref{w1w2},
$$
\mathsf{w}_1+\mathsf{w}_2\,\stackrel{\eqref{origi}}=\,0\,\in\,W\,\text{ halves the equation }\,(\mathsf{w}_1,\tilde{\mathsf w}_2)\,\stackrel{\eqref{PUeqns}}=\,0\,\in\,W\oplus W^*,
$$
where $\tilde{\mathsf w}_2:=\<\ \cdot\ ,\mathsf w_2\>\in W^*$ is the linear functional defined by $w_2$ and the hermitian metric.

We claim this is an example of the halving of equations used in \cite{BJ}. In their language the orthogonality of $\mathsf w_1,\mathsf{w}_2$ means that $(\mathsf w_1,\tilde{\mathsf w}_2)$ is an \emph{isotropic vector} in $W\oplus W^*$ with its obvious symmetric bilinear form. That is, its pairing with itself is zero. To halve isotropic equations they project to a maximal positive definite real subspace;\footnote{The result is zero if and only if the original isotropic vector is zero.} in our case an example is
$$
(W\oplus W^*)\_\R\ :=\ \big\{(w,\tilde w)\big\}_{w\in W}\ \subset\ W\oplus W^*,
$$
on which the quadratic form is real and positive.
This projects $(\mathsf w_1,\tilde{\mathsf w}_2)$ to $\frac12\(\mathsf{w}_1+\mathsf{w}_2,\tilde{\mathsf w}_1+\tilde{\mathsf w}_2\)$. But further using the $\R$-linear isomorphism
$$
(W\oplus W^*)\_\R\ \cong\_\R\ W,\qquad (w,\tilde w)\ \longleftrightarrow\ w,
$$
it projects to $\frac12\(\mathsf{w}_1+\mathsf{w}_2)$. Thus the halving of the equation $(\mathsf{w}_1,\tilde{\mathsf w}_2)=0$ in $W\oplus W^*$ becomes
$$
\mathsf{w}_1+\mathsf{w}_2\=0\ \in\ W,
$$
the original K\"ahler $PU(r)$ monopole equation (\ref{origi}, \ref{w1w2}), as claimed. 
  
\subsection{Halving the equations: algebraic geometry} 
Thus the ``correct" (elliptic) equations \eqref{origi} come naturally from halving the purely holomorphic (overdetermined) equations \eqref{PUeqns}. Unfortunately this halving uses complex conjugation, but there is another, purely holomorphic, way of halving isotropic equations \cite{OT1}. In place of maximal positive definite real subspaces this uses all maximal complex isotropic subspaces. To employ this theory we need a slight enhancement of the natural duality we have been using between the spaces $\Omega^{0,i}(\End E)\oplus\Omega^{0,j}(E)$ and $\Omega^{2,2-i}(\End E)\oplus\Omega^{2,2-j}(E^*)$, called a \emph{$(-2)$-shifted symplectic structure}.\footnote{This means ``\emph{the moduli space looks like a moduli space of sheaves on a Calabi-Yau 4-fold}". We give a direct interpretation of our moduli space in CY$^4$ terms in Appendix \ref{CY4}.} For this we need to assume $S$ is algebraic, so from now on we assume the K\"ahler form $\omega$ represents the class $h:=c_1(\cO_S(1))$ of a polarisation $\cO_S(1)$.

In particular, the upshot of this Section is that whenever the $PU(r)$ Seiberg-Witten invariants of $S$ can be defined using the Fredholm analysis of the elliptic equations \eqref{origi}, the equality \cite{OT2} of the invariants of \cite{BJ,OT1} means they should coincide with the ones defined here using \cite{OT1}. The remaining issue is how the compactifications are handled in analysis and in algebraic geometry; this is discussed at the end of the next Section \ref{HKc}.

\subsection{Hitchin-Kobayashi correspondence}\label{HKc}
It remains for us to deal with middle equation of \eqref{origi} by the Hitchin-Kobayashi correspondence for these equations. See \cite{OkTe, T} in rank $r=2$; for $PU(r)$ we apply
\cite[Theorems 3.3 and 4.2]{LT} to
\begin{itemize}
\item the $SL(r)\times\{1\}\triangleleft GL(r)\times\C^*$ representation $\C^r\oplus(\C^r)^*$, where $(A,z)$ acts by $(A,\,z\cdot(A^*)^{-1})$,
\item the principal $GL(r)\times\C^*$ bundle given by the product of the frame bundles of $E$ and $K_S$.
\end{itemize}
The associated bundle is therefore $E\,\oplus\,E^*\!\otimes\!K_S$ with holomorphic sections $(\alpha,\beta)$. For $PU(2)$ the explicit reduction is given in \cite[Theorems~5.31, 5.33, 5.34]{LT}. The upshot is that solutions modulo gauge are in 1-1 correspondence with 
$$
\text{slope polystable quadruples }(E,\alpha,\beta,\eps)\text{ with }(\alpha\circ\beta)\_0\,=\,0.
$$
Here slope (semi)stability of $(E,\alpha,\beta,\eps)$ means\footnote{The slope of a sheaf $F$ is $\mu(F):=\deg F/\!\rk F=c_1(F).\omega/\!\rk F$. A subsheaf $F\subseteq E$ of a sheaf $E$ is called \emph{saturated} if $E/F$ is torsion free. Any subsheaf $F$ is contained inside its \emph{saturation} $\widehat F\subseteq E$, defined as the kernel of the projection of $E$ to $(E/F)/$torsion.}
\beq{slopes}
\mu(G)\ <\ \mu(E/F)\qquad \(\text{respectively }\ \mu(G)\ \le\ \mu(E/F)\)
\eeq
for every choice of saturated subsheaves
$$
0\,\ne\,G\,\subseteq\,F\,\subsetneq\,E\ \text{ with }\ G\,\subseteq\,\ker\beta\ \text{ and }\ \im\alpha\,\subseteq\,F.
$$
A semistable quadruple is polystable if, whenever $\mu(G)=\mu(E/F)$ above, the inclusions $G\subseteq F\subseteq E$ both split
$$
E\=G\,\oplus\,F/G\,\oplus\,E/F, \ \text{ and }\,\alpha\,=\,(0,\alpha',0),\ \beta\,=\,(0,\beta',0);
$$
see \cite[Definition 2.18]{LT}. 
In order to get a good compactification of the moduli space with a virtual cycle, we will replace bundles  by coherent sheaves and the slope-type stability of \eqref{slopes} with the Gieseker-type stability of Definition \ref{stble} below. The former is a good (in fact the leading) approximation to the latter because the slope $\mu(F)$ of a sheaf is the subleading coefficient of its reduced Hilbert polynomial $p\_F$ (up to an additive constant). Thus
$$
\text{slope stability}\so\text{stability}\so\text{semistability}\so\text{slope semistability}
$$
and, in good conditions like rank 2 and odd degree, they are all the same. In general the Gieseker-type sheaf theory approach seems to give the right answers, just as it did in Vafa-Witten theory \cite{TT1}. This suggests the same principle should work more generally, for any gauge theory on an algebraic surface with a holomorphic interpretation via a Hitchin-Kobayashi correspondence. Namely, on the Uhlenbeck compactification of the moduli space of solutions used by physicists, the correct virtual cycle should be given by pushing forward from the Gieseker compactification the virtual cycle defined via algebraic deformation-obstruction theory.

\section{Stability and the moduli space}\label{stabmod}
Fix a smooth polarised algebraic surface $(S,\cO_S(1))$. The Hilbert polynomial and reduced Hilbert polynomial of a coherent sheaf $F$ on $S$ are
$$
 P_F(n)\ :=\ \chi(S,F(n)),\qquad p\_F\ :=\ \begin{cases} P_F/\rk F, & \rk F>0, \\
 +\infty, & \rk F=0. \end{cases}
$$
We say that polynomials $p\le q$ if and only if $p(n)\le q(n)$ for $n\gg0$. Similarly for $p<q$, and we use the convention that $p<+\infty$.

\begin{defn}\label{stble}
A quadruple $(E,\alpha,\beta,\eps)$ \eqref{abe} is \emph{(semi)stable} if
\beq{stayble}
p\_G\ <\ p\_{E/F} \qquad\(\text{respectively }\ p\_G\ \le\ p\_{E/F}\)
\eeq
for every choice of saturated subsheaves
$$
0\,\ne\,G\,\subseteq\,F\,\subsetneq\,E\ \text{ with }\ G\,\subseteq\,\ker\beta\ \text{ and }\ \im\alpha\,\subseteq\,F.
$$
\end{defn}

We give a number of equivalent formulations of this stability condition in Appendix \ref{app2}. Over the instanton locus $\alpha=0=\beta$ it reduces to the usual Gieseker (semi)stability condition for $E$, but in general the condition is weaker since $\alpha,\beta$ restrict which subsheaves of $E$ we test. So (semi)stable quadruples can have strictly unstable $E$, though it must at least be torsion free: otherwise we could take $G$ to be its torsion subsheaf (and $F=G+\im\alpha$) to destabilise with $p\_G=+\infty$.

A family $(E,\alpha,\beta,\epsilon)$ of (semi)stable quadruples over a base $B$ is a sheaf $E$ on $S\times B$, flat over $B$, with $\alpha\in H^0(E),\,\beta\in\Hom(E,\pi_S^*K_S)$ and $\epsilon\colon \pi_S^*L\rt\sim\det E$, whose restriction to any closed fibre $S_b:=S\times\{b\}$ is a (semi)stable quadruple.

Two quadruples $(E,\alpha,\beta,\epsilon),\,(E',\alpha',\beta',\epsilon')$ are isomorphic if there is a map $f:E\rt\sim E'$ satisfying $f\circ\alpha=\alpha',\,\beta'\circ f=\beta$ and $(\det f)\circ\epsilon=\epsilon'$.

Thus we get a functor mapping schemes $B$ to the groupoid of stable quadruples over $B$. In Appendix \ref{app1} we construct the corresponding moduli space and show it is projective (and so compact) when stable\,=\,semistable. Set $h:=c_1(\cO_S(1))$.

\begin{thm} \label{msp}
The stable quadruples moduli functor is represented by a separated Deligne-Mumford stack $\cM^s=\cM_h^s(r,L,c_2)$ whose coarse moduli space $M^s=M_h^s(r,L,c_2)$ is a quasi-projective scheme.

There is also a good moduli scheme $M=M_h(r,L,c_2)$ of S-equivalence classes of semistable quadruples $(E,\alpha,\beta,\eps)$. It is projective, containing $M^s$ as an open subset.
\end{thm}

\section{$\C^*$ action, instanton and monopole loci}
Scaling the sections $\alpha,\beta$ defines a nontrivial $\C^*$ action on $\cM^s$,
\beq{C*}
(E,\alpha,\beta,\eps)\ \Mapsto\ (E,\lambda\alpha,\lambda^{-1}\beta,\eps) \quad\text{ for }\lambda\,\in\,\C^*.
\eeq
When $\lambda$ is an $r$th root of unity $\lambda\cdot\id_E$ gives an isomorphism $(E,\alpha,\beta,\eps)\rt\sim(E,\lambda\alpha,\lambda^{-1}\beta,\eps)$. Thus  \eqref{C*} really defines an action of $\C^*/(\Z/r\Z)$ on $\cM^s$.

There are $\C^*$ fixed points $(E,\alpha,\beta,\eps)$ of three types in $\cM^s$, living in 3 closed, non-intersecting loci,
\begin{itemize}
\item The \emph{instanton locus} $\cM^L_{\op{inst}}$ of stable sheaves $(E,0,0,\eps)$,
\item The \emph{$\alpha$-monopole locus} $\cM^\alpha_{\op{mono}}$ of quadruples $\(A\oplus B,(\alpha',0),0,\eps\)$ split into two weight spaces for the $\C^*$ action, with $p\_A<p\_B$ and $\alpha'\ne0$,
\item The \emph{$\beta$-monopole locus} $\cM^\beta_{\op{mono}}$ of quadruples $\(A\oplus B,0,(0,\beta'),\eps\)$ split into two weight spaces for the $\C^*$ action, with $p\_A<p\_B$ and $\beta'\ne0$.
\end{itemize}
In $\cM^\alpha_{\op{mono}}$ the stability condition is that $B$ is a Gieseker stable sheaf whose reduced Hilbert polynomial $p\_B$ is greater than that of any subsheaf of $A$ and smaller than that of any quotient sheaf of $A/\!\im\alpha'$. That is, in the notation of \eqref{maxmin}, $p_{\max}(A)<p\_B<p_{\min}(A/\!\im\alpha')$. In particular in rank $r=2$ this just means that $A,\,B$ should be torsion free with $p\_A<p\_B$.

Similarly in $\cM^\beta_{\op{mono}}$ the stability condition is that $A$ is a Gieseker stable sheaf with $p_{\max}(\ker\beta')<p\_A<p_{\min}(B)$, which in rank 2 again says that $A,\,B$ should be torsion free with $p\_A<p\_B$.

Note that $\alpha$ and $\beta$ are only defined up to scale on the monopole loci, because we divide by automorphisms of $(E,\eps)$ of the form $\lambda^b\id_A\oplus\lambda^{-a}\id_B$ where $a=\rk A,\,b=\rk B$ and $\lambda\in\C^*$. For the same reason
the above three Deligne-Mumford stacks have generic stabilisers $(\Z/r\Z)\id_E,(\Z/b\Z)\id_B$ and $(\Z/a\Z)\id_A$ respectively. (In particular in rank $r=2$, the two monopole loci $\cM^\alpha_{\op{mono}}$ and $\cM^\beta_{\op{mono}}$ are \emph{schemes}.)

\subsection*{$\alpha$-monopole locus in rank 2} In rank 2 we can decribe the monopole loci in terms of Hilbert schemes. Since $A$ and $B$ have rank 1 and are torsion free, they are ideal sheaves of points tensored by line bundles,
\beq{ABI}
A\=A^{**}\otimes\cI_{Z_1},\quad B\=L\otimes(A^{**})^{-1}\otimes\cI_{Z_2}.
\eeq
Consider the $\alpha$-branch $\cM^\alpha_{\op{mono}}$ first. Pushing $\alpha'$ forwards via $A\into A^{**}$ it defines a section vanishing on a divisor $D\in|A^{**}|$. Therefore
$$
(A,\alpha')\=(\cI_{Z_1}(D),s\_{\!D})\ \text{ where }\ Z_1\,\subset\,D
$$
because $s_D$ vanishes on $Z_1$. So we get a point $(Z_1\subset D\subset S)$ of the nested Hilbert scheme $S_{\d}^{[n_1]}$ of points and curves, and a point of the punctual Hilbert scheme $Z_2\in S^{[n_2]}$. Here $\d=[D]=c_1(A^{**})\in H^2(S,\Z),\ n_i=\op{length}(Z_i)$ and
$$
n_1+n_2\=c_2(E)-c_1(A)c_1(B)\=c_2(E)-\d.(L-\d).
$$
Therefore the $\alpha$-monopole locus is the disjoint union of components
\beq{amono}
\cM^\alpha_{\op{mono}}\=\mathop{\coprod\nolimits_{\d\in H^2(S,\Z)\text{ satisfying \eqref{conds},}}}_{n_1,n_2\ge0,\ n_1+n_2\;=\;c_2(E)-\d.(L-\d)}S_{\d}^{[n_1]}\times S^{[n_2]},
\eeq
with the point $\((Z_1\subset D),Z_2\)$ of \eqref{amono} parameterising the triple $(E,\alpha,\eps)$,
\beq{amonopole}
E\=\cI_{Z_1}(D)\ \oplus\ \cI_{Z_2}\!\otimes\!L(-D), \qquad \alpha\=(s\_{\!D},0),
\eeq
where $\eps$ is the obvious isomorphism $\eps\colon L\to\det E$.
Here the charges $\d,n_1,n_2$ satisfy the stability condition $P_A<P_B$, which is either $\d.h<(L-\d).h$ or $\d.h=(L-\d).h$ and $\chi(A)<\chi(B)$. That is, either
\beq{conds}
\begin{aligned}
2\d.h\ &<\ L.h,\,\text{ or} \\
2\d.h\ &=\ L.h\ \text{ and }\ n_1-n_2\ >\ \chi(\cO(D))-\chi(L(-D)),
\end{aligned}
\eeq
where the last expression can be written $\frac12\(2\d-L\).(L-K_S\)$.

\subsection*{$\beta$-monopole locus in rank 2} The $\beta$ analysis is simpler as a map $\beta'\in\Hom(B,K_S)$, with $B$ given by \eqref{ABI}, is just a section of $A^{**}\otimes L^{-1}\otimes K_S$ with no conditions on $Z_2$. Thus we get the disjoint union of components
\beq{bmono}
\cM^\beta_{\op{mono}}\=\mathop{\coprod\nolimits_{\d\in H^2(S,\Z)\text{ satisfying \eqref{conds},}}}_{n_1,n_2\ge0,\ n_1+n_2\;=\;c_2(E)-\d.(L-\d)}S^{[n_1]}\times S^{[n_2]}\times S_{\d'}^{[0]},
\eeq
where $\d':=\d+K_S-L$. The last factor is a Hilbert scheme of pure curves of class $\d'$\,---\,so just the linear system $|A^{**}\otimes L^{-1}\otimes K_S|$ if $H^1(\cO_S)=0$. (More generally it fibres over $\Pic_{\d'}(S)$ with fibres which are linear systems of possibly jumping dimensions.) A point $(Z_1,Z_2,D')$ of \eqref{bmono} represents the triple $(E,\beta,\eps)$ with
\beq{bmonopole}
E\=\cI_{Z_1}LK_S^{-1}(D')\ \oplus\ \cI_{Z_2}K_S(-D'), \qquad \beta\=(0,s\_{\!D'}),
\eeq
and $\eps$ is the obvious isomorphism $\eps \colon L\to\det E$.

Notice the contrast with the $\alpha$-monopole locus \eqref{amono} where the curves in class $\d\in H^2(S,\Z)$ satisfy an incidence condition with the points $Z_1\in S^{[n_1]}$, giving the nested Hilbert scheme $S_{\d}^{[n_1]}$. Their different obstruction theories will lead to the symmetry being restored by the virtual cycle in \eqref{b} below.

\section{Deformation theory}
There is a natural deformation-obstruction theory for $\cM^s$ with virtual tangent bundle
\beq{Tsym}
R\Hom(E,E)\_0\xrightarrow{(\alpha,\beta)}R\Gamma(E)\oplus R\Hom(E,K_S)\xrightarrow{(-\beta,\alpha)}R\Hom(E,E\otimes K_S)\_0.
\eeq
The first term governs the deformation-obstruction theory of $(E,\eps)$ and the next two summands govern that of the fields $(\alpha,\beta)$. The last arrow is the derivative of the relation $(\alpha\circ\beta)\_0=0$.

In general this has cohomology in degrees $0,1$ and $2$ (or ``amplitude $[0,2]$") so the usual virtual cycle technology of \cite{BF} does not apply. But it is \emph{symmetric}: the $i$th term above is Serre dual to the $(4-i)$th with the arrows also dual to each other, making the whole complex isomorphic to its dual$\;[-2]$. This suggests enhancing this duality to a $(-2)$-shifted symplectic structure and using the virtual cycles of \cite{BJ,OT1}.

When $\beta=0$ note \eqref{Tsym} splits as $T_\alpha\oplus T_\alpha^\vee[-2]$, where
\beq{Told}
T_\alpha\ :=\ \op{Cone}\Big(R\Hom(E,E)\_0\rt{\ \circ\alpha}R\Gamma(E)\Big)
\eeq
is the virtual tangent bundle at $(E,\alpha,\eps)$ of the \emph{standard} deformation-obs\-truction theory of the $\alpha$-branch $\cM^s_\alpha$. This suggests that a way to realise \eqref{Tsym} as a virtual tangent bundle is by starting with\footnote{This construction is symmetric\,---\,starting with the moduli stack of triples $(E,\beta,\eps)$ and taking $(-2)$-shifted cotangent bundle gives the same result, as we will see in \eqref{T*b}.} moduli of triples $(E,\alpha,\eps)$ and taking their ``\emph{$(-2)$-shifted cotangent bundle}" \cite{Ca}. We do this in the next Section to endow $\cM^s$ with a $(-2)$-shifted symplectic structure \cite{PTVV}. In down-to-earth terms this means $\cM^s$ ``\emph{looks like a moduli space of sheaves on a Calabi-Yau fourfold}" and we discuss such a CY$^4$ description in Appendix \ref{CY4}. But in the next Section we use the cheaper shifted cotangent bundle construction.\medskip

\begin{rmk} The standard obstruction theory on $\cM^s_\alpha$ associated to \eqref{Told} is perfect of amplitude [0,1] if $\alpha\ne0$. In fact since stability implies finite automorphisms, we get the exact sequence
\begin{align}
0\To\frac{H^0(E)}{H^0(\cE nd_0E)\cdot\alpha}\To &\ T_{(E,\alpha,\eps)}M_\alpha^s\To\Ext^1(E,E)\_0\rt\alpha H^1(E) \nonumber \\[-0.5em]
&\To\op{Ob}_{(E,\alpha,\eps)}\To\Ext^2(E,E)\_0\rt\alpha H^2(E),
\label{aLES}
\end{align}
and we just need to show the last arrow is \emph{onto}. It is Serre dual to
\beq{SDi}
\Hom(E,K_S)\ \rt\alpha\ \Hom(E,E\otimes K_S)/H^0(K_S)\cdot\id,
\eeq
which takes $f\in\Hom(E,K_S)$ to $f\otimes\alpha$, which is never a multiple of the identity because it has rank 1. Thus \eqref{SDi} is an injection as claimed and \eqref{Told} has cohomology only in degrees 0,\,1 when $\alpha\ne0$. But when $\alpha=0$ and $H^2(E)\ne0$ it has amplitude [0,2].
\end{rmk}


\section{$(-2)$-shifted symplectic structure and virtual cycle}\label{-2sss}
As motivated in the last Section the easiest way to put a $(-2)$-shifted symplectic structure on our moduli space $\cM^s$ of stable quadruples $(E,\alpha,\beta,\eps)$ is to
take the $(-2)$-shifted cotangent bundle of the moduli \emph{stack}\footnote{If we take the moduli space of stable triples, we will miss those stable quadruples $(E,0,\beta,\eps)$ for which the underlying triple $(E,0,\eps)$ is unstable.} of triples $(E,\alpha,\eps)$, identify the closed points with quadruples $(E,\alpha,\beta,\eps)$, then restrict to the open subset of \emph{stable} quadruples in the sense of Definition \ref{stble}.

While this breaks the symmetry between $\alpha$ and $\beta$, the result is the same if we swap their roles.

So let $\curly M$ denote the derived stack \cite{TVa} of coherent sheaves $E$ on $S$ with Chern classes $(r,c_1,c_2)$, and let $\curly M^L$ denotes its fibre over the derived Picard stack $\cP ic(S)$ via $\det\colon \curly M\to\cP ic(S)$ \cite{STV}. This is the derived stack of pairs $(E,\eps)$ where $\eps\colon L\rt\sim\det E$. Let $\cE$ denote the universal sheaf over $p\colon S\times\curly M^L\to\curly M^L$ and let
\beq{p_*}
\curly M^L_\alpha\ :=\ \op{Tot}Rp_*\;\cE\=\Spec\Sym(Rp_*\;\cE)^\vee
\eeq
be the derived stack of triples $(E,\alpha,\eps)$. Then set
\beq{T*a}
\curly M_{\alpha\beta}^L\ :=\ T^*[-2]\curly M^L_\alpha\=\Spec\Sym\!\(\LL^\vee_{\curly M^L_\alpha}[2]\).
\eeq
This is a cone over $\curly M^L_\alpha$ whose fibre over $(E,\alpha,\eps)$ has underlying scheme $h^0\(\LL_{\curly M^L_\alpha}[-2]\big|_{(E,\alpha,\eps)}\)$, which is
$$
\(H^2(E)/\Ext^2(E,E)\_0\)^*\ \cong\ \ker\!\;\(\!\;\Hom(E,K_S)\rt{(\alpha\circ\ )\_0}\Hom(E,E\otimes K_S)\_0\).
$$
Or symmetrically, defining
\beq{p*2}
\curly M^L_\beta\ :=\ \op{Tot}Rp_*R\hom(\cE,K_S)\=\Spec\Sym\!\(Rp_*\;\cE[2]\)
\eeq
to be the derived stack of triples $(E,\beta,\eps)$, we have\footnote{More generally, if $E$ denotes both a perfect complex on a derived stack $M$ and its total space, then $T^*[-2](E[-1])\cong T^*[-2](E^\vee[-1])$. This is \cite[Corollary 5.3]{KP2} applied to $B=\Spec\C$, the section $s:=0$ of $E$ and the $(-1)$-shifted function $f:=0$ on $M$. So their $X=s^{-1}(0)$ is $E[-1]$ while their space of multipliers $F:=E^\vee[-1]$ inherits the dual $(-1)$-shifted function $\phi=s^\vee[-1]=0$. Thus their $T^*_{X/B}[-2]\cong\op{Crit}_{F/B}(\phi)$ becomes the isomorphism $T^*[-2](E[-1])\cong T^*[-2](E^\vee[-1])$. It preserves the symplectic structure but changes the orientation by $(-1)^{\rk E}$ \cite[Theorem 5.2]{KP2}.\label{fnKP}}
\beq{T*b}
\curly M_{\alpha\beta}^L\=T^*[-2]\curly M^L_\beta\=\Spec\Sym\!\(\LL^\vee_{\curly M^L_\beta}[2]\).
\eeq
Imposing the (open) stability condition of Definition \ref{stble} we get a derived Deligne-Mumford stack $\curly M_{\alpha\beta}^s$ whose underived truncation we claim is $\cM^s$.

\begin{prop}
The classical truncation of $\curly M_{\alpha\beta}^s$ is $\cM^s$.
\end{prop}

\begin{proof}
The restriction of the tangent complex $\LL^\vee_{\curly M^L_\alpha}$ to the classical truncation $\cM^L_\alpha$ is the virtual tangent bundle $T_\alpha$ of \eqref{Told}. Dualising shows that, at the closed point $(E,\alpha,\eps)$, the shifted cotangent complex $\LL_{\curly M^L_\alpha}[-2]\big|_{\cM^L_\alpha}$ is
$$
\op{Cone}\Big(R\Hom(E,K_S)\rt{(\alpha\circ\ )_0}R\Hom(E,E\otimes K_S)\_0\Big)[-1].
$$
Thus closed points of the total space $T^*[-2]\curly M^L_\alpha$ lying over $(E,\alpha,\eps)$ are elements of the kernel of the above map on degree 0 cohomology, i.e. $\beta\in\Hom(E,K_S)$ with $(\alpha\circ\beta)\_0=0$.

To get the correct scheme structure we must identify maps from a classical test scheme $B$ to the truncation of $T^*[-2]\curly M^L_\alpha$. As in \cite[Section 2.1]{Ca} for instance, these are maps $f\colon B\to\curly M^L_\alpha$ to the base plus a section of $f^*\LL_{\curly M_\alpha^L}[-2]$. Therefore $f$ factors through the truncation via $f\colon B\to\cM^L_\alpha$, defining a triple $(\cE,\alpha,\eps)$ on $S\times B$, flat over $B$. Then $f^*\big(\LL_{\curly M_\alpha^L}[-2]\big|_{\cM^L_\alpha}\big)$ is
$$
\op{Cone}\Big(R\pi_{B*}R\hom(\cE,K_S)\rt{(\alpha\circ\ )\_0} R\pi_{B*}R\hom(\cE,\cE\otimes K_S)\_0\Big)[-1]
$$
with sections $\HH^0$ given by
$$
\ker\!\Big(\!\Hom_{S\times B}(\cE,K_S)\rt{(\alpha\circ\ )\_0}
\Hom_{S\times B}(\cE,\cE\otimes K_S)\_0\Big).
$$
An element is a morphism $\beta\colon \cE\to K_S$ satisfying $(\alpha\circ\beta)\_0=0$, and thus an element of our moduli functor applied to $B$.
\end{proof}

\subsection*{Orientation}
This therefore endows $\cM^s$ with a $(-2)$-shifted symplectic structure. To get a virtual cycle we need to choose one of the two \emph{orientations} on this, in the sense of \cite[Equation 59]{OT1}. Write the virtual tangent bundle $\LL^\vee_{\curly M^L_{\alpha\beta}}\big|_{\cM^s}$ of \eqref{Tsym} as
\beq{orT}
R\Hom(E,E)\_0[1]\oplus R\Gamma(E)\oplus R\Hom(E,K_S)\oplus R\Hom(E,E\otimes K_S)\_0[-1],
\eeq
with its obvious Serre duality pairing. We have omitted the arrows because they do not affect the determinant or orientation (all we need of them is that they respect the pairing). Any way of expressing this as $V\oplus V^\vee[-2]$, respecting the obvious pairing, gives rise to an orientation $o\_V$.

(We recall from \cite[Section 8]{OT1}\,---\,see for instance the proof of \cite[Proposition 4.2]{OT1}\,---\,that writing $V$ as a difference of two vector bundles $A-B$ in $K$-theory, an orientation on $V\oplus V^\vee[-2]$ is the same as one on the orthogonal bundle $(A\oplus B^*)\oplus(A^*\oplus B)$; then $o\_V$ is the one which makes the first summand $A\oplus B^*$ a \emph{positive} maximal isotropic subspace in the sense of \cite[Definition 2.2]{OT1}. Swapping the summands gives $o\_{V^\vee}=(-1)^{\rk V}o\_V$.)

Therefore the two different expressions (\ref{T*a},\,\ref{T*b}) of $\curly M^L_{\alpha\beta}$ as a $(-2)$-shifted cotangent bundle give rise to two orientations. The first is
\beq{oa}
o\_\alpha\ \text{ induced by }\ T_\alpha\=R\Hom(E,E)\_0[1]\oplus R\Gamma(E)
\eeq
inside \eqref{orT}$\,\cong T_\alpha\oplus(T_\alpha)^\vee[-2]$, while the second is
$$
o\_\beta\ \text{ induced by }\ T_\beta\=R\Hom(E,E)\_0[1]\oplus R\Hom(E,K_S)
$$
inside \eqref{orT}$\,\cong T_\beta\oplus(T_\beta)^\vee[-2]$. As in Footnote \ref{fnKP} they differ by the sign
\beq{-1}
o\_\beta\=(-1)^{\chi(E)}o\_\alpha.
\eeq

\subsection*{Virtual cycle}
Throughout this paper we choose $o\_\alpha$ to orient the above $(-2)$-shifted symplectic structure. Then by \cite{BJ, OT1}, extended to Deligne-Mumford stacks in \cite{KP1}, we get a virtual cycle
$$
[\cM^s]^{\vir}\ \in\ A_{\vd}(\cM^s), \qquad \vd\,=\,\chi(\cO_S)-\chi(E,E)+\chi(E),
$$
of dimension \emph{half} the rank $2\!\vd$ of the virtual tangent bundle.

Moreover, this can all be done $\C^*$ equivariantly. The $\C^*$ action on $\curly M^L_\alpha$ which scales the fibres of \eqref{p_*} with weight one induces one on its $(-2)$-shifted cotangent bundle $\curly M^L_{\alpha\beta}$ preserving its $(-2)$-shifted symplectic structure. (Symmetrically we can take the weight $-1$ action on the fibres of \eqref{p*2} to get the same $\C^*$ action on $\curly M^L_{\alpha\beta}$.) Thus the virtual cycle lifts to 
\beq{vc}
[\cM^s]^{\vir}\ \in\ A_{\vd}^{\C^*}(\cM^s), \qquad \vd\,=\,\chi(\cO_S)-\chi(E,E)+\chi(E).
\eeq

\section{Invariants}\label{invariants}
As in \eqref{mod} we fix a line bundle $\cL$ and a choice of $r$th root of $L^{-1}\otimes K_S^s\otimes\cL$ if $r=2s$ is even, or a $(2r)$th root of $L^{-2}\otimes K_S^r\otimes\cL$ if $r$ is odd. Then we replace sheaves $E$ by their twists (\ref{twist}, \ref{twist2}),
$$
E'\ :=\ \left\{\!\!\begin{array}{ll} E\otimes(\det E)^{-\frac1r}\otimes K_S^{\frac12}\otimes\cL^{\frac1r} & r\text{ even,} \\
E\otimes(\det E)^{-\frac1r}\otimes K_S^{\frac12}\otimes\cL^{\frac1{2r}} & r\text{ odd,} \end{array}\right.
$$
and form the moduli space $\cM^s$ of quadruples $(E',\alpha,\beta,\eps)$, where $\alpha \colon \cO_S \to E'$, $\beta \colon E' \to K_S$ and $\epsilon \colon L \rt\sim \det E$. It has virtual cycle \eqref{vc},
$$
[\cM^s]^{\vir}\ \in\ A^{\C^*}_{\vd}(\cM^s)
$$
where $\vd=\chi(\cO_S)-\chi(E',E')+\chi(E')$ can be expressed in terms of the topological Euler characteristic $e(S)$ and signature $\sigma(S)$ of $S$ as
\beq{eqn:vdformula}
(2r-1) \Big(c_2 - \tfrac{r-1}{2r}L^2 \Big) + \tfrac{1}{2r} \cL^2 - \tfrac{1}{4}(r^2-1) e(S) - \tfrac{1}{8}(2r^2+r-2)\sigma(S)
\eeq
for $r$ even. For $r$ odd, the $\frac{1}{2r} \cL^2$ term should be replaced by $\frac{1}{8r} \cL^2$.  For later reference we also record the virtual dimension of $\cM^L_{\mathrm{inst}}$ as
\beq{eqn:vformula}
v\ :=\ 2r \Big(c_2 - \tfrac{r-1}{2r}L^2 \Big) - \tfrac{1}{4}(r^2-1)\(e(S)+\sigma(S)\).
\eeq
When we want to stress the dependence of the moduli space on $h,r,L,\cL,c_2$, we denote it by 
$\cM^s:=\cM^s_{h,\cL}(r,L,c_2)$, where $c_2(E) = c_2$ is the fixed second Chern class, and for trivial twist we write $\cM^s_{h}(r,L,c_2)$ as before. Its instanton locus is denoted by $\cM^L_{\mathrm{inst}}:=\cM^s_{h,\cL}(r,L,c_2)_{\mathrm{inst}}$ which only (mildly) depends on $\cL$ through the stability of $E'$. (In particular, when Gieseker and slope stability coincide, such as when $\gcd(r,h\cdot L)=1$, $E$ is stable if and only if $E'$ is stable so that the instanton locus does not depend on $\cL$ at all.)

Since the twist is always easily incorporated, in Sections \ref{sec:inst}--\ref{sec:sum}, where we calculate our invariants for $r=2$, we will always first state the results in the untwisted case where $E = E'$ and then discuss how to modify the formulae in the twisted case at the end of the Section.

Integrating the equivariant class $1\in H^0_{\C^*}(\cM^s)$ over $[\cM^s]^{\vir}$ gives the equivariant nonabelian Seiberg-Witten invariant
\beq{invariant}
\int_{[\cM^s]^{\vir}}1\ \in\ t^{-\vd}\cdot\Q.
\eeq
\begin{itemize}
\item If $\vd=0$ the invariant \eqref{invariant} is just a number\,---\,the degree of the 0-dimensional virtual class.
\item If $\vd>0$ then for dimension reasons the pushdown of 1 to $B\C^*$ is zero and so \eqref{invariant}\,=\,0.
\item If $\vd<0$ the \emph{equivariant} virtual class \eqref{vc} need not be zero even though its classical $t=0$ counterpart is. Therefore \eqref{invariant} can be a nonzero rational number times by $t^{|\!\vd\!|}$.
\end{itemize}
Thus the equivariance (and choice of insertion 1) puts us in the counterintuitive situation that our invariants can be nonzero when $\vd<0$ but vanish for $\vd>0$.

Applying the virtual $\C^*$ localisation formula \cite[Section 7]{OT1} to \eqref{invariant}, all this changes! The contributions of fixed loci need not be zero when $\vd>0$\,---\,they merely have to cancel when summed over all components. We turn to these in the next Sections, after a brief discussion of the physical interpretation of \eqref{invariant}.

\subsection{Relationship to the path integral of SQCD}\label{pathint}

We claim that invariants \eqref{invariant} are mathematical incarnations of coefficients appearing in the path integral of topologically twisted Yang-Mills theory on $S$ with a hypermultiplet in the fundamental representation. The mass $m$ of the hypermultiplet is the physical counterpart of the equivariant parameter $t$ in \eqref{invariant}.

A physical approach to the evaluation of the path integral of SQCD on a smooth oriented four-manifold $X$ uses low energy effective field theory. It reduces in this context to a finite dimensional integral over the family of Seiberg-Witten curves \cite{MW}, known as the
$u$-plane integral, together with contributions with $\delta$-function support on the singularities of the Seiberg-Witten curve $\Sigma_u$. Focusing here
on the case of $N_f=1$ fundamental hypermultiplet, the curve is given by \cite{SW}
\begin{equation}
\Sigma_u\=\Big\{(x,y)\in \mathbb{P}^2 \,: \, y^2=x^2(x+T)+z^2\,x-\tfrac14z^4\Big\}
\end{equation}
in inhomogeneous coordinates $(x,y)$ for $\mathbb{P}^2$. Here $T$ is the dimensionless parameter $-u/m^2$ with $u$ the physical order parameter and $z$ is the dimensionless parameter $\frac{1}{2}\left( \frac{\Lambda}{m}\right)^{3/2}$ with $\Lambda$ the dynamical scale and $m$ the mass of the hypermultiplet \cite{AFM2}. With this identification $z$ is the variable of the generating functions for Segre invariants in \cite{GK3}, while it is related to the variables $q$ and $t$ of Corollary \ref{cor:K3} as $z^2=q^3/t^3$. The singularities of the curve are given by the roots of its discriminant,
\begin{equation}
\label{eq:discriminant}
T^3+T^2-\frac{9}{2}z^2\,T-4z^2-\frac{27}{16}z^4\=0.
\end{equation}
 The physical perspective identifies the sum of contributions from two roots $T_1=2z + O(z^2)$ and $T_2=-2z + O(z^2)$ with the instanton locus while the contribution from the third root $T_3=-1+O(z^2)$ is
identified with the contribution from the monopole loci. For $b_2^+(X)>1$, the $u$-plane integral vanishes, so the partition function is given by the sum over the three solutions to (\ref{eq:discriminant}),
\begin{equation}
\mathsf{Z}_X\={\sum}_{j=1}^3 \mathsf{Z}_{X,j}.
\end{equation}
For the instanton and monopole locus separately, we then obtain \cite{AFM2, FM, FMM}\footnote{This is parallel to the discussion in \cite{MM} for the partition function of the
$\cN=2^*$ theory, i.e. the theory with an adjoint hypermultiplet which
exhibits $S$-duality. The sum of the three contributions then combines to a partition function
with the proper $S$-duality transformations.}
\begin{equation}
\begin{split}
\mathsf{Z}^{\rm inst}_X&\=\mathsf{Z}_{X,1}+\mathsf{Z}_{X,2},\\
\mathsf{Z}^{\rm mono}_X&\=\mathsf{Z}_{X,3},
\end{split}
\end{equation}
with $\mathsf{Z}^{\rm mono}_X$ the sum of the $\alpha$- and $\beta$-monopole loci. 
Each contribution $\mathsf{Z}_{X,j}$ takes the form of a product of universal functions multiplied by the Seiberg-Witten invariant $\mathsf{SW}_{\d}(X)$ \cite{MW, AFM2} analogously to the structure of the generating functions derived in algebraic geometry \cite{GK3}. 

There is ample evidence that the invariant \eqref{invariant} gives the coefficients of the physical partition function when $X$ is a K\"ahler surface $S$; at least if $h^{2,0}(S)>0$.\footnote{We note that the $u$-plane contribution to the physical partition function for $X=\mathbb{P}^2$ with $c_1(\mathcal{L})\neq 0$ does include contributions with $\vd >0$ \cite[Table 10 and 11]{AFM2}. Since $h^{2,0}(\mathbb{P}^2)=0$ it has a different flavour from the surfaces with $h^{2,0}>0$ for which we do calculations in this paper. We leave a detailed analysis for future work.} In agreement with the comments below \eqref{invariant}, \cite{AFM2} showed for $X=K3$ that the full partition function reduces to only finitely many terms with $\vd \leq 0$, despite the separate contributions from the instanton locus, $\mathsf{Z}^{\rm inst}_X$, and monopole locus, $\mathsf{Z}^{\rm mono}_{X}$, being infinite series. This property has been established more widely for other four-manifolds with $b_2^+(X)>1$ and including background fluxes in \cite{FMM}. Moreover, \cite{AFM2, FM, FS} demonstrated that the physical universal functions for the instanton locus agree with the algebro-geometric universal functions in \cite{GK3}. Similarly, we find that the physically derived universal functions for the monopole locus agree with the universal functions determined in Section \ref{sec:univSegre}.

A physical consequence of the cancellation for $\vd>0$ of the contributions from the instanton and monopole locus is that singularities as function of the mass are removed. In particular, the universal function $A$ in Corollary \ref{cor:K3} is singular as $p\to -1/6$. This corresponds to one of the Argyres-Douglas masses $m_{\rm AD}$, satisfying $m_{\rm AD}^3=\frac{27}{64}\Lambda^3$. While these masses are distinguished as they correspond to a superconformal field theory, physical reasons suggest that the total partition function is not singular at this point in mass space \cite{MMP}. This is indeed confirmed by vanishing of (\ref{invariant}) for $\vd>0$, which makes the partition function a polynomial function of the mass.

\section{Instanton contribution} \label{sec:inst}
In this Section we calculate the contribution of the instanton locus to the localisation formula for the integral \eqref{invariant}. 
Writing the virtual tangent bundle $\LL^\vee_{\curly M^L_{\alpha\beta}}\big|\_{\cM^s}$ of \eqref{Tsym} equivariantly at $(E,0,0,\eps)$ gives
\beq{equiv}
\begin{aligned}
\Big(R\Hom(E,E)\_0[1]\ \oplus\ R\Hom(E,E\otimes K_S)\_0[-1]\Big) & \hspace{13mm} T^{\op{fix}}\\[-.6em]
\oplus\hspace{4cm} &\quad= \quad\oplus \\[-.7em]
\Big(R\Gamma(E)\cdot\t\ \oplus\ R\Hom(E,K_S)\cdot\t^{-1}\Big)
& \hspace{12mm} N^{\vir}.
\end{aligned}
\eeq
In fact the instanton part of the derived fixed locus is $T^*[-2]\cM^L_{\op{inst}}$
with virtual tangent bundle
$$
T^{\op{fix}}\=T^{\op{inst}}\oplus(T^{\op{inst}})^\vee[-2]
$$
where $T^{\op{inst}}_{(E,\eps)}=R\Hom(E,E)\_0[1]$
is the virtual tangent bundle of the standard perfect obstruction theory of $\cM^L_{\op{inst}}$ at $(E,\eps)$. It has virtual dimension
$$
v\ :=\ \rk T^{\op{inst}}\=\chi(\cO_S)-\chi(E,E).
$$
By \cite[Section 8]{OT1} this means the fixed virtual cycle equals the standard Behrend-Fantechi virtual cycle of $\cM^L_{\op{inst}}$ up to a sign. In turn the $\Z/r\Z$-stabilisers of \eqref{C*} make this $1/r$ times by the standard virtual cycle of its coarse moduli space $M^L_{\op{inst}}$. Thus\,---\,up to the sign determined below\,---\,the localisation formula \cite[Theorem 7.1]{OT1} has instanton contribution\footnote{Here $e$ is the \emph{$\C^*$-equivariant} Euler class defined on $\C^*$-equivariant $K$-theory classes $V = V_0 - V_1$ \emph{with no weight $0$ pieces} on the $\C^*$ fixed scheme $\cM^L_{\op{inst}}$ by $e(V)=e^{\C^*}(V_0)/e^{\C^*}(V_1)$. And $\sqrt e$ is its square rooted analogue of \cite[Equation 115]{OT1}.}
\beq{calc}
\pm\int_{[\cM^L_{\op{inst}}]^{\vir}}\frac1{\sqrt e(N^{\vir})} \=\pm\; \int_{[\cM^L_{\op{inst}}]^{\vir}}\frac1{e(R\pi_*\;\cE\otimes\t)}\,.
\eeq
Here $\cE$ is the universal sheaf on $\pi\colon \cM^L_{\op{inst}}\times S\to \cM^L_{\op{inst}}$ and $R\pi_*\;\cE\otimes\t$ is the (family version of) the positive weight summand of $N^{\vir}$ in \eqref{equiv},
$$
N^{\vir}\=\(R\pi_*\;\cE\otimes\t\)\oplus\(R\pi_*\;\cE\otimes\t\)^\vee[-2].
$$
To fix the sign we use the convention in the localisation formula of \cite[Section 7]{OT1} (see especially Footnote 27) to orient $N^{\vir}$ by choosing its positive weight part $R\Gamma(E)\cdot\t$. In turn if we orient $T^{\op{fix}}$ by choosing the first summand $T^{\op{inst}}=R\Hom(E,E)\_0[1]$ of \eqref{equiv} then the combined orientation comes from choosing their sum in the virtual tangent bundle; i.e.~the two left hand summands $R\Hom(E,E)\_0[1]\oplus R\Gamma(E)\cdot\t$ of \eqref{equiv}. But this is $T_\alpha$ \eqref{Told} in $T_\alpha\oplus(T_\alpha)^\vee[-2]=\eqref{equiv}$, so we get precisely $o\_\alpha$ of \eqref{oa}, as desired.
 
This choice of $T^{\op{inst}}$ means the first sign $\pm$ in \eqref{calc} is $+$; the choice of $R\pi_*\;\cE\cdot\t$ means that $\sqrt e(N^{\vir})=e\(R\pi_*\;\cE\cdot\t\)$ so the second is $+$ too.

In terms of the virtual dimension $v=\chi(\cO_S)-\chi(E,E)$ of $\cM^L_{\op{inst}}$, we evaluate \eqref{calc} as
$$
t^{-v-\rk R\pi_*\;\cE} \!\int_{[\cM^L_{\op{inst}}]^{\vir}}s_v\(R\pi_*\;\cE\)
\=t^{-\vd}\!\int_{[\cM^L_{\op{inst}}]^{\vir}}c_v\(-R\pi_*\;\cE\).
$$
Thus the instanton contribution is the Segre integral studied in \cite{GK3}. 

\begin{rmk}
Suppose there is a universal sheaf on $S\times M^L_{\op{inst}}$ with determinant $L\boxtimes\cO_{\!M^L_{\op{inst}}}$. Then its pull back to $S\times\cM^L_{\op{inst}}$ is isomorphic to $\cE$ (after tensoring by the weight 1 irreducible representation of $\Z/r\Z$) and we can write \eqref{calc} on $M^L_{\op{inst}}$ as
$$
\frac1r\int_{[M^L_{\op{inst}}]^{\vir}}\frac1{e(R\pi_*\;\cE\otimes\t)}\ \in\ \frac1r\;\Z[t,t^{-1}].
$$
(A universal sheaf on $S\times M^L_{\op{inst}}$ with determinant $L\boxtimes\mathsf L$ can be twisted to remove the $\mathsf L$ if and only if $\mathsf L$ has an $r$th root on $M^L_{\op{inst}}$.)

In Section \ref{sec:univSegre} we find many invariants with denominator $2^n,\ n\ge2$, from which we conclude $\cE$ and $R\pi_*\;\cE$ do not descend to the coarse moduli space in these examples. 
\end{rmk}

\section{Contribution of the $\alpha$-monopole locus in rank 2}\label{amonoloc} 
We work over one fixed component $H:=S_{\d}^{[n_1]}\times S^{[n_2]}$ of the $\alpha$-monopole locus $\cM^\alpha_{\op{mono}}$ \eqref{amono}.
While it has been safe until now to work at a single point of moduli space\,---\,all constructions globalise to families in a straightforward way\,---\,in this Section and the next we make the family dependence explicit because the twisting of $\cO(\cD)$ over $S\times H$, where $\cD$ is the universal divisor, is crucial to the calculation. (E.g. see the proof of Proposition \ref{b1>0}.)

We start by writing down\,---\,globally, in the family over $H$\,---\,the virtual tangent bundle $T_\alpha$ \eqref{Told} of the standard obstruction theory of triples $(E,\alpha,\eps)$. Since $\beta=0$ this determines the full virtual tangent bundle $T^{\vir}_{\cM^s}\big|_H$ of \eqref{Tsym} by the splitting of \eqref{Told},
\beq{asplit}
T^{\vir}_{\cM^s}\=T_\alpha\oplus T_\alpha^\vee[-2]\ \text{ over }\,H.
\eeq

Over $H$ we have universal families of subschemes $\cZ_1\subset\cD$ and $\cZ_2$ of $S$,
$$
\cZ_1\,\subset\,\cD\,\subset\,S\times H \quad\text{and}\quad \cZ_2\,\subset\,S\times H,
$$
all three flat over $H$. Thus the section $s_\cD\in H^0(\cO_{H\times S}(\cD))$ cutting out $\cD$ factors through $\cI_{\cZ_1}(\cD)$, defining the universal stable pair
\beq{univs}
\cO_{S\times H}\otimes\t^{-1}\ \rt{(s\_\cD,\;0)}\ \cE\ :=\ \cI_{\cZ_1}(\cD)\!\otimes\!\t^{-1}\,\ \oplus\ \,\cI_{\cZ_2}\otimes L(-\cD)\!\otimes\!\t.
\eeq
This is the family version of \eqref{amonopole}. The twisting of the first summand of $\cE$ by the weight $-1$ irreducible representation $\t^{-1}$ of $\C^*$ cancels the weight one scaling of the section to make it invariant. The $\t$ twist then ensures the action on $\cE$ fixes the obvious trivialisation $\eps \colon L\boxtimes\cO_H\to\det\cE$.

Using $\pi_H \colon H\times S\to H$ we apply $R\pi_{H*}\hom(\ \cdot\ ,\cE)$ to \eqref{univs} to get $T_\alpha$, sitting in the family version of \eqref{aLES}, i.e.~the exact triangle
\beq{SES2}
R\pi_{H*}\;\cE\t\!\To\!R\hom_{\pi_H}\!\(\{\cO\t^{-1}\rt s\cE\},\cE\)_0\!\To\!R\hom_{\pi_H\!}(\cE,\cE)\_0[1],
\eeq
where $s=(s_{\cD},0)$. The first term is
\beq{fst}
R\pi_{H*}\;\cE\t\=R\pi_{H*}\(\cI_{Z_1}(\cD)\)\ \oplus\ R\pi_{H*}\(\cI_{\cZ_2}\otimes L(-\cD)\)\t^{2}
\eeq
while the last is the shift by $[1]$ of
\begin{align}
\Big[R\hom_{\pi_H}(\cI_{\cZ_1},\cI_{\cZ_1})\oplus R\hom_{\pi_H}(\cI_{\cZ_2},&\,\cI_{\cZ_2})\Big]_0\ \oplus \nonumber \\
R\hom_{\pi_H}(\cI_{\cZ_1},\cI_{\cZ_2}L(-2\cD))\t^{2}
\,\oplus\,&R\hom_{\pi_H}(\cI_{\cZ_2},\cI_{\cZ_1}L^{-1}(2\cD))\t^{-2}.
\label{lots}
\end{align}
We next divide the outer two terms of \eqref{SES2} by $R\pi_{H*}\;\cO_{S\times H}=H^*(\cO_S)\otimes\cO_H$. We map this to the third term of \eqref{SES2} by $(\id,-\id)$, thus replacing the first line of \eqref{lots} by the cone
$$
R\hom_{\pi_H}(\cI_{\cZ_1},\cI_{\cZ_1})\_0\oplus R\hom_{\pi_H}(\cI_{\cZ_2},\cI_{\cZ_2})\_0\=T_{S^{[n_1]}\times S^{[n_2]}}[-1].
$$
Similarly, composing $(\id,-\id)$ with the connecting homomorphism of \eqref{SES2} maps $R\pi_{H*}\;\cO_{S\times H}$ to the first term of \eqref{SES2}. Taking the cone replaces the first term $R\pi_{H*}\(\cI_{Z_1}(\cD)\)$ of \eqref{fst} by
$$
\op{Cone}\!\(\!\;R\pi_{H*\;}\cO\!\;\xrightarrow{s_\cD}\!\;R\pi_{H*\;}\cI_{Z_1}(\cD)\)
\,=\,\op{Cone}\!\(\!\;R\pi_{H*\;}\cO_{\cD}(\cD)\!\;\to\!\;\pi_{H*\;}\cO_{\cZ_1\!}(\cD)\!\;\)[-1].
$$
Now $\pi_{H*\;}\cO_{\cZ_1}(\cD)$ is the tautological bundle $\cO(\cD)^{[n_1]}$. Therefore replacing the outer two terms of \eqref{SES2} with these cones and taking fixed parts leaves the exact triangle
\beq{vtan}
\op{Cone}\(R\pi_{H*}\cO_{\cD}(\cD)\to\cO(\cD)^{[n_1]}\)[-1]\To T_\alpha^{\op{fix}}\To T_{S^{[n_1]}\times S^{[n_2]}}
\eeq
while taking moving parts gives
\begin{align}
R\pi_{H*}\(\cI_{\cZ_2}L(-\cD)\)\t^{2}\To N^{\vir}_\alpha\To\,&
R\hom_{\pi_H}(\cI_{\cZ_1},\cI_{\cZ_2}L(-2\cD))\t^{2}[1]  \nonumber \\
\oplus&\,R\hom_{\pi_H}(\cI_{\cZ_2},\cI_{\cZ_1}L^{-1}(2\cD))\t^{-2}[1]. \label{nvira}
\end{align}
We will now adopt some notation from \cite{GT2}; in particular their nested Hilbert schemes
$$
S^{[n_1,n_2]}_{\d}\ :=\ \big\{I_1(-D)\,\subseteq\,I_2\,\subseteq\,\cO_S\,:\,[D]\,=\,\d,\
\op{length}(\cO_S/I_i)\,=\,n_i\big\}
$$
of points $Z_1,\,Z_2$ and curves $D$ such that $Z_2\subseteq Z_1\cup D$. Not all these schemes are distinct, but \cite[Theorem 4]{GT2} endows them with distinct perfect obstruction theories. For instance the nested Hilbert schemes we will use are
$$
S^{[0,n]}_{\d}\=S^{[n]}_{\d} \qquad\text{and}\qquad S^{[n,0]}_{\d}\ \cong\ S^{[n]}\times S^{[0]}_{\d},
$$
while being careful that on the right hand side we have an isomorphism of schemes but \emph{not} of schemes with perfect obstruction theories\,---\,the two have different virtual tangent bundles \cite[Equation 4.35]{GT2}.

In this framework, comparing \eqref{vtan} with \cite[Equation 4.35]{GT2} shows\footnote{At least in $K$-theory, which is enough to determine the virtual cycle. If $H^{\ge1}(\cO_S)=0=H^1(\cO_S(D))$ then $R\pi_{H*}\cO_{\cD}(\cD)$ is the tangent bundle of the linear system $S_{\d}^{[0]}=|A^{**}|$ and by \eqref{vtan} $T_\alpha^{\op{fix}}$ is the virtual tangent bundle resulting from cutting out
$S_{\d}^{[n_1]}\subset S_{\d}^{[0]}\times S^{[n_1]}$ by the tautological section $s_\cD^{[n_1]}$ of the vector bundle $\cO(\cD)^{[n_1]}$. More generally \cite{GT2} proves that integrals against the virtual cycle behave as if this always holds; cf. \eqref{eqn:GT}.}
$$
T_\alpha^{\op{fix}}\=T^{\vir}_{S^{[0,n_1]}_{\d}}\oplus T_{S^{[n_2]}} \quad\text{and}\quad [H]^{\vir}\=\pm\big[S_{\d}^{[0,n_1]}\big]^{\vir}\times\big[S^{[n_2]}\big],
$$
with the sign determined below by the orientation $o_\alpha$ of \eqref{oa}.
By \cite[Section 8]{OT1} and \eqref{asplit}, combined with the localisation formula \cite[Theorem 7.1]{OT1}, the contribution of $H\subset\cM^\alpha_{\op{mono}}$ is therefore
\beq{a}
\int_{[H]^{\vir}}\frac1{\sqrt e(N^{\vir})}\=\int_{[S_{\d}^{[0,n_1]}]^{\vir}\times[S^{[n_2]}]}\ \frac1{e(N^{\vir}_\alpha)}\,,
\eeq
where $N^{\vir}_\alpha$ is the summand \eqref{nvira} of $N^{\vir}=N^{\vir}_\alpha\oplus\(N^{\vir}_\alpha\)^\vee[-2]$, and the lack of a sign on the right hand side will be justified next.


To fix the sign we choose to orient $N^{\vir}=N^{\vir}_\alpha\oplus\(N^{\vir}_\alpha\)^\vee[-2]$ by picking the summand $N^{\vir}_\alpha$; 
in turn this orients $T^{\op{fix}}=T^{\op{fix}}_\alpha\oplus(T^{\op{fix}}_{\alpha})^\vee[-2]$ by again picking the first summand $T^{\op{fix}}_\alpha$. In total this gives the correct orientation $o\_{\alpha}$ on $T_\alpha\oplus(T_\alpha)^\vee[-2]$ defined by the summand $T_\alpha=T^{\op{fix}}_\alpha\oplus N^{\vir}_\alpha$ as in \eqref{oa}.

This choice of orientation on $N^{\vir}$ ensures $\sqrt e(N^{\vir})=+\;e(N_\alpha^{\vir})$; the resulting orientation on $T^{\op{fix}}$ ensures $[H]^{\vir}$ is the virtual cycle defined by $T_\alpha$, i.e.~$[H]^{\vir}=+\big[S_{\d}^{[0,n_1]}\big]^{\vir}\times\big[S^{[n_2]}\big]$. Thus there is indeed no sign in \eqref{a}.

(Notice here we did \emph{not} use the conventions of \cite[Section 7]{OT1} such as Footnote 27. These would change both $\sqrt e(N^{\vir})$ and $[H]^{\vir}$, but by a common sign which cancels out in the final formula \eqref{a}.)

Integrals like \eqref{a} were evaluated in \cite[Theorems 6 and 7]{GT2} by first pushing down to $S^{[n_1]}\times S^{[n_2]}\times\Pic_{\d}(S)$.
The result is simplest if $h^{2,0}(S)>0$, in which case all the integrals were shown to be divisible by the Seiberg-Witten invariant of the class $\d\in H^2(S,\Z)$,
$$
\mathsf{SW}_{\d}(S)\=\int_{[S_{\d}^{[0]}]^{\vir}}1.
$$
The finitely many $\mathsf d$ for which $\mathsf{SW}_{\d}(S)\ne0$ are called the \emph{basic classes} of $S$. They satisfy $\d(\d - K_S) = 0$ \cite[Proposition 3.20]{DKO}.


\begin{cor} \label{cor:amonovanishing}
If $h^{2,0}(S)>0$ the component $S_{\d}^{[n_1]}\times S^{[n_2]}$ of $\cM^\alpha_{\op{mono}}$ \eqref{amono} contributes $0$ to the invariant \eqref{invariant} unless $\d$ is a basic class of $S.\hfill\square$
\end{cor}

For the remainder of the Section, we calculate \eqref{a} assuming $h^{2,0}(S)>0$. Using the projection $\pi \colon S^{[n_1]} \times S^{[n_2]} \times S \to S^{[n_1]} \times S^{[n_2]}$ we set
\beq{def:Q}
Q( \cI_{\cZ_1}(\d) \mathfrak{t}^{-1}, \cI_{\cZ_2} L(-\d)  \mathfrak{t})
\eeq
to be the equivariant Euler class of the $K$-theory class
$$
-R\hom_{\pi}(\cI_{\cZ_1}(\d)  \mathfrak{t}^{-1}, \cI_{\cZ_2}  L(-\d)  \mathfrak{t}) -R\hom_{\pi}(\cI_{\cZ_2}  L(-\d) \mathfrak{t}, \cI_{\cZ_1}(\d) \mathfrak{t}^{-1}).
$$
Let $\rho$ denote the composition of the inclusion and Abel-Jacobi map,
$$
S_{\d}^{[0,n_1]}\ \Into\ S^{[n_1]} \times S_{\d}\ \rt{\id\times\op{AJ}}\  S^{[n_1]} \times \Pic_{\d}(S).
$$
Then by \cite[Theorem 6]{GT2}, in homology,
\begin{align} 
\begin{split} \label{eqn:GT}
\rho_* [S_{\d}^{[0,n_1]}]^{\vir} \ &=\ \mathsf{SW}_{\d}(S) \cdot c_{n_1}(-R\pi_*\, \cI_{\cZ_1}(\d)) \cap \big[S^{[n_1]} \times \{\pt\}\big], \\
\rho_*\(h^i \cap [S_{\d}^{[0,n_1]}]^{\vir}\) \ &=\ 0, \quad i\ >\ 0,
\end{split}
\end{align}
where $h$ on the left hand side is minus the first Chern class of the tautological line bundle $\cO(-1)$ on $S_{\d}$. On the right hand side we have picked any line bundle $\cO_S(\d)\in\Pic_\d(S)$ and call the corresponding point $\pt=[\cO_S(\d)]$.

We first consider the case $b_1(S) = 0$. After pushing forward to $S^{[n_1]} \times S^{[n_2]} \times S_{\d}$ and using \eqref{a}, \eqref{eqn:GT}, \eqref{nvira} we deduce that the contribution of the $\alpha$-monopole locus is given by 
\beq{eqn:amoncontr}
\sum\,(2t)^{-\chi(L(-\d))}\,\mathsf{SW}_{\d}(S)\int_{S^{[n_1]} \times S^{[n_2]}} \frac{e(\cO(\d)^{[n_1]}) e(L(-\d)^{[n_2]}  \t^{2})}{Q( \cI_{\cZ_1}(\d)  \mathfrak{t}^{-1}, \cI_{\cZ_2}  L(-\d)  \mathfrak{t} )}\,,
\eeq
where the sum is over all $\d\in H^2(S,\Z)$ and $n_1, n_2 \geq 0$ with $n_1+n_2 = c_2 - \d(L-\d)$ satisfying the stability inequalities \eqref{conds}.

\begin{prop} \label{b1>0} When $h^{2,0}(S)>0$ the same formula \eqref{eqn:amoncontr} holds 
for the $\alpha$-monopole contribution \eqref{a} for any $b_1(S)$.
\end{prop}

\begin{proof}
On $S\times S_{\d}$ the line bundle $\cO(\cD)$ is $\cP(1)$, where $\cP$ is the pullback of a Poincar\'e line bundle from $S\times\Pic_\d(S)$ and $\cO(1)$ is the dual of the tautological bundle pulled back from $S_\d$. Therefore by \eqref{nvira} $1/e(N^{\vir})$ may be written as a product of terms 
$$
e\(W(i) \t^{j}\)\ =\ \frac{\sum_{i = 0}^{w_0} (jt + ih)^{w_0-i} c_i(W_0)}{\sum_{i = 0}^{w_1} (jt +ih)^{w_1-i} c_i(W_1)}\,, \quad j\,\ne\,0,
$$
with $W=W_0-W_1$ a $K$-theory class pulled back from $S^{[n_1]}\times S^{[n_2]}\times\Pic_\d(S)$ and $W_i$ locally free of rank $w_i$. Expanding in powers of $h=c_1(\cO(1))$, applying $\rho_*$ and using \eqref{eqn:GT}
removes all powers of $h$ and base changes to $\pt\in\Pic_\d(S)$ over which $\cP$ restricts to $\cO_S(\d)$. Thus we get the same $e(W\t^j)$ as in the $b_1(S)=0$ calculation.
\end{proof}

\begin{rmk} \label{rmk:addtwist} 
We now discuss how to implement the twist of Section \eqref{Twist} into the contribution of the $\alpha$-monopole branch. Suppose $\mathcal{L}$ is a line bundle on $S$ such that 
$$
\widetilde{K}\ :=\ L^{-1} \otimes K_S  \otimes \cL
$$
has a square root.
Then the twist is efficiently implemented by replacing $\mathfrak{t}$ by $\widetilde{K}^{\frac{1}{2}} \mathfrak{t}$. The result of this is that we need to replace
$L$ in the previous expressions (including stability!) by
$$
L \otimes \widetilde{K}\ =\ K_S \otimes \cL
$$
and replace the equation $n_1+n_2 = c_2 - \d (L - \d)$ by 
$$
n_1+n_2\ =\ c_2 - (\d - \widetilde{K}/2) (L - \d+\widetilde{K}/2).
$$
Note that the resulting expression is independent of the existence of a square root of $\widetilde{K}$, so when this square root does not exist, we can still define the $\alpha$-monopole contribution by \eqref{eqn:amoncontr} (with the above-mentioned replacements). 
\end{rmk}

\section{Contribution of the $\beta$-monopole locus in rank 2}\label{bmonoloc} 

We can do a similar (but simpler) analysis over any fixed component $H=S^{[n_1]}\times S^{[n_2]}\times S_{\d'}^{[0]}$ of $\cM_\beta^{\op{mono}}$ \eqref{bmono}. Recall $\d':=\d+K_S-L$. The universal pair \eqref{univs} becomes
\beq{p}
\cE\ :=\ \cI_{\cZ_1}LK_S^{-1}(\cD')\t\,\ \oplus\ \,\cI_{\cZ_2}K_S(-\cD')\t^{-1} \rt{(0,s_{\cD'})}\ K_S\;\t^{-1}.
\eeq
From this we can calculate the standard virtual tangent bundle
$$
T_\beta\=\op{Cone}\Big(R\hom_{\pi_H}(\cE,\cE)\_0\rt\beta R\hom_{\pi_H}(\cE,K_S\t^{-1})\Big)
$$
of the $\beta$-branch such that $T^{\vir}_{\cM^s}\big|_H=T_\beta\oplus T_\beta^\vee[-2]$. Much as before this quickly gives the analogue of the exact triangle \eqref{vtan},
\begin{align*}
&\op{Cone}\(R\pi_{H*}\;\cO_{S\times H}\rt{s_{\cD'}}R\hom_{\pi_H}(\cI_{\cZ_2},\cO(\cD'))\)\To T_\beta^{\op{fix}}\To T_{S^{[n_1]}\times S^{[n_2]}\,}. \\[-.3em]
&\hspace{4cm}\rotatebox[origin=c]{-90}{$\cong$} \\[-.3em]
&\op{Cone}\(R\hom_{\pi_H}(\cO_{\cZ_2},\cO(\cD'))\To R\pi_{H*}\;\cO_{\cD'}(\cD')\)
\end{align*}
Comparing with \cite[Equation 4.35]{GT2} gives, in the notation of \cite{GT2},
$$
T_\beta^{\op{fix}}\=T_{S^{[n_1]}}\oplus T^{\vir}_{S_{\d'}^{[n_2,0]}} \quad\text{so}\quad [H]^{\vir}\=(-1)^{\chi(E)}\big[S^{[n_1]}\big]\times\big[S_{\d'}^{[n_2,0]}\big]^{\vir},
$$
the sign $(-1)^{\chi(E)}$ being \eqref{-1} coming from the fact that we used the orientation $o\_\alpha$, \emph{not} $o\_\beta$, in the definition \eqref{vc} of the virtual cycle.
Similarly the analogue of \eqref{nvira} is that the $K$-theory class of $N_{\beta}^{\vir}$ is
\begin{align}
R\hom_{\pi_H}\(\cI_{\cZ_1}L(\cD'),K_S^2\) \t^{-2}-R&\hom_{\pi_H}(\cI_{\cZ_1},\cI_{\cZ_2}L^{-1}K_S^2(-2\cD')) \t^{-2} \nonumber \\
&-R\hom_{\pi_H}(\cI_{\cZ_2},\cI_{\cZ_1}LK_S^{-2}(2\cD'))\t^2, \label{bN+}
\end{align}
so the same reasoning makes the contribution of $H$ equal to
\beq{b}
(-1)^{\chi(E)}\int_{[S^{[n_1]}]\times[S_{\d'}^{[n_2,0]}]^{\vir}}\ \frac1{e(N_{\beta}^{\vir})}\,.
\eeq
Again this vanishes by \cite[Theorems 6 and 7]{GT2} unless $\d'$ is a Seiberg-Witten basic class. 

As in Section \ref{amonoloc}, the expression is simplest on surfaces with $h^{2,0}(S) > 0$. We push down by the composition $\rho$ of
$$
S_{\d'}^{[n_2,0]}\ \Into\ S^{[n_2]} \times S_{\d'}\ \rt{\id\times\op{AJ}}\  S^{[n_2]} \times \Pic_{\d'}(S).
$$
By \cite[Theorem 6]{GT2}, in homology,
\begin{eqnarray} \label{eqn:GT2}
\rho_* [S_{\d'}^{[n_2,0]}]^{\vir} &=& \mathsf{SW}_{\d'}(S) \cdot c_{n_2}\(-R\pi_*\(\cI_{\cZ_2}\)^\vee(\d')\) \cap \big[S^{[n_2]} \times \{\pt\}\big], \\
\rho_* \(h^i \cap [S_{\d'}^{[n_2,0]}]^{\vir}\) &=& 0, \quad i\ >\ 0,\nonumber
\end{eqnarray}
where $\pt \in \Pic_{\d'}(S)$ is the point corresponding to a fixed line bundle $[\cO_S(\d')]$.

We first assume $b_1(S) = 0$.
Pushing forward to $S^{[n_1]} \times S^{[n_2]} \times S_{\d'}$ and using \eqref{bN+}, \eqref{b}, \eqref{eqn:GT2}, we deduce that the contribution of the $\beta$-monopole locus is
\begin{align*}
&(-1)^{\chi(E)} \sum
(-2t)^{-\chi(L^{-1} K_S^2(-\d'))} \,\mathsf{SW}_{\d'}(S)\cdot \\ &\int_{S^{[n_1]} \times S^{[n_2]}}\!\!
\frac{e(R\hom_{\pi}(\cO_{\cZ_2}(-\d'),\cO)) \, e(R\hom_{\pi}(\cO_{\cZ_1},L^{-1} K_S^2(-\d')) \t^{-2} )}{Q( \cI_{\cZ_1}(\d') \mathfrak{t}, \cI_{\cZ_2} L^{-1} K_S^2(-\d')  \mathfrak{t}^{-1} )}\,,
\end{align*}
where the sum is over all basic class $\d' \in H^2(S,\Z)$ and $n_1,\,n_2$ satisfying $n_1+n_2 = c_2 - (L-K_S+\d')(K_S-\d')$ and the stability condition
\begin{align*}
&2(L-K_S+\d').h\ <\ L.h,\,\text{ or} \\
&2(L-K_S+\d').h\ =\ L.h\ \text{ and }\ n_1-n_2\ >\ \chi(L K_S^{-1}(\d'))-\chi(K_S(-\d')).
\end{align*}

In order to make this expression look like the contribution from the $\alpha$-monopole branch, we use the duality relation \cite[Proposition 6.3.4]{M2},
\begin{align} \label{eqn:dualities1}
\mathsf{SW}_{\d'}(S)\ =\ (-1)^{\chi(\cO_S)}\;\mathsf{SW}_{\d^\vee}(S), \quad \d^{\vee}\ :=\ K_S - \d',
\end{align}
(see also Remark 4.2 in the arXiv version of \cite{DKO}) and 
\begin{align}\label{eqn:dualities2}
e\(R\hom_{\pi}(\cO_{\cZ_2}(-\d'),\cO)\) \ &=\ (-1)^{n_2} e\(\cO(\d^{\vee})^{[n_2]}\), \\ \nonumber
e\(R\hom_{\pi}(\cO_{\cZ_1},L^{-1} K_S^2(-\d')) \t^{-2} \) \ &=\ e\( (L(-\d^{\vee})^{[n_1]})^{\vee}  \t^{-2} \) \\ \nonumber
\ &=\ (-1)^{n_1} e\( L(-\d^{\vee})^{[n_1]}  \t^{2} \), \\ \nonumber
(-2t)^{-\chi(L^{-1} K_S^2(-\d'))} \ &=\ (-1)^{\chi(L(-\d^{\vee}))} (2t)^{-\chi(L(-\d^{\vee}))}, \\ \nonumber
(-1)^{\chi(E)} \ &=\ (-1)^{\chi(L(-\d^\vee)) + \chi(\cO(\d^{\vee})) + n_1 + n_2}. 
\end{align}
Now $\mathsf{SW}_{\d^{\vee}}(S)$ is only non-zero when $\d^{\vee}$ is a Seiberg-Witten basic class, in which case we have $\d^\vee(\d^\vee - K_S) = 0$ so $\chi(\cO(\d^{\vee})) = \chi(\cO_S)$. Thus, we find that all the signs in \eqref{eqn:dualities1} and \eqref{eqn:dualities2} cancel! So relabelling $\d^\vee \leftrightarrow \d$ and $\cZ_1 \leftrightarrow \cZ_2$, the monopole $\beta$-contribution now becomes
\beq{ansb}
\sum\,(2t)^{-\chi(L(-\d))} \,\mathsf{SW}_{\d}(S)\int_{S^{[n_1]} \times S^{[n_2]}} \frac{e(\cO(\d)^{[n_1]}) \, e(L(-\d)^{[n_2]}  \t^{2})}{Q( \cI_{\cZ_1}(\d)  \mathfrak{t}^{-1}, \cI_{\cZ_2} L(-\d)  \mathfrak{t} )}\,,
\eeq
where the sum is over all $\d \in H^2(S,\Z)$ and $n_1, n_2\ge0$ satisfying $n_1+n_2 = c_2 - \d(L-\d)$ and the stability inequalities
\begin{align*}
2\d.h\ &>\ L.h,\,\text{ or} \\
2\d.h\ &=\ L.h\ \text{ and }\ n_1-n_2\ <\ \chi(\cO(\d))-\chi(L(-\d));
\end{align*}
note these are the opposite of \eqref{conds}.
So, astonishingly, we get the same formula as for $\alpha$-monopole contribution \eqref{eqn:amoncontr} but \emph{with the stability inequalities swapped}. And when $b_1(S) > 0$ the same formula \eqref{ansb} holds by precisely the same argument as in Proposition \ref{b1>0}.\footnote{For arbitrary surfaces $S$ satisfying $h^{2,0}(S) > 0$, it is still true that for all basic classes $\d$ we have $\mathsf{SW}_{\d}(S) = (-1)^{\chi(\cO_S)} \mathsf{SW}_{K_S-\d}(S)$. As discussed in the proof of \cite[Theorem 6.6]{GT2}, this identity follows from \cite{DKO} combined with \cite{CK}.}

\begin{rmk}
As in Remark \ref{rmk:addtwist}, we can include the twist by 
replacing $L$ by $L \otimes \widetilde{K} = K_S \otimes \mathcal{L}$ and $n_1+n_2 = c_2 - \d (L - \d)$ by 
$n_1+n_2 = c_2 - (\d - \widetilde{K}/2) (L - \d+\widetilde{K}/2)$ in the above formulae.
\end{rmk}

\section{Sum of the monopole contributions} \label{sec:sum}

We now add the contributions of Sections \ref{amonoloc} and \ref{bmonoloc}.  Note that the simultaneous equalities $2\d.h\ =\ L.h$ and $\ n_1-n_2\ = \chi(\cO(\d))-\chi(L(-\d))$ cannot occur because we chose our Chern classes to ensure that semistability\,=\,stability. Summing the $\alpha$-monopole contribution \eqref{eqn:amoncontr} and the $\beta$-monopole contribution \eqref{ansb} gives the following, for any $b_1(S)$.

\begin{thm} \label{thm:added}
If $h^{2,0}(S)>0$ the total monopole contribution is
\begin{align*}
\sum_{\d \in H^2(S,\Z), n_1, n_2 \geq 0 \atop n_1+n_2 = c_2 - \d(L-\d)} \!\!(2t)^{-\chi(L(-\d))} \,\mathsf{SW}_{\d}(S) \int_{S^{[n_1]} \times S^{[n_2]}} \frac{e(\cO(\d)^{[n_1]}) \, e(L(-\d)^{[n_2]}  \t^{2})}{Q( \cI_{\cZ_1}(\d)  \mathfrak{t}^{-1}, \cI_{\cZ_2} L(-\d)  \mathfrak{t} )}\,.
\end{align*}
\end{thm}

\begin{rmk} \label{rmk:twisttotalmono}
As in Remark \ref{rmk:addtwist}, we can incorporate the twist by replacing $L$ by $L \otimes \widetilde{K} = K_S \otimes \mathcal{L}$ and $n_1+n_2 = c_2 - \d (L - \d)$ by 
$n_1+n_2 = c_2 - (\d - \widetilde{K}/2) (L - \d+\widetilde{K}/2)$ in the above formulae. Then the resulting expression in the previous proposition is also defined when $\widetilde{K}$ does not have a square root. Note that adding the twist makes the summands independent of $L$.
\end{rmk}

Based on the previous remark we define the generating series of the monopole branches (with twist) by
\begin{align}\nonumber
\mathsf{Z}^{\mathrm{mono}}_{S,h,\cL}(q) \ =\ \sum_{n_1,n_2 \geq 0\,} &\sum_{\,\d \in H^2(S,\Z)} q^{\vd}  (2t)^{-\chi(K_S \cL (-\d))} \,\mathsf{SW}_{\d}(S) \cdot \\
&\int_{S^{[n_1]} \times S^{[n_2]}} \frac{e(\cO(\d)^{[n_1]}) e((K_S \cL (-\d))^{[n_2]}  \t^{2})}{Q( \cI_{\cZ_1}(\d)  \mathfrak{t}^{-1}, \cI_{\cZ_2} K_S \cL (-\d)  \mathfrak{t} )}\,, \label{monoZ}
\end{align}
where the virtual dimension $\vd$, given in \eqref{eqn:vdformula}, is
$$
\vd\=3n_1+3n_2 + 3\d \cL - \tfrac{1}{2} \cL^2 - K_S^2 - \tfrac{3}{2} K_S \cL - \chi(\cO_S).
$$

We see that, due to the twist, this series is independent of $\det(E) \cong L$. It is also independent of $h=c_1(\cO_S(1))$. Using the vanishing of Section \ref{invariants} when $\vd>0$, we deduce the same independence from $h$ for the Segre integrals.
\begin{cor}
For surfaces with $h^{2,0}(S)>0$, for $\cL$ chosen so that $\vd > 0$ the Segre number 
$\int_{[\cM^L_{\op{inst}}]^{\vir}}s_v\(R\pi_*\;\cE'\)$
is independent of $h$.
\end{cor}

The fact that the stability inequalities have disappeared after adding up both monopole contributions is crucial for deriving universal series for our invariants in Section \ref{sec:univ}. This phenomenon, that stability inequalities drop out when $h^{2,0}(S) > 0$, arises in different but related geometric settings:
\begin{itemize}
\item In Vafa-Witten theory, using \cite{GT1, GT2}, Laarakker proved that the stability inequalities on the monopole branch can be omitted by showing that loci parametrizing unstable Higgs pairs have zero virtual cycle \cite{Laa1, Laa2}.
\item G\"ottsche-Nakajima-Yoshioka conjectured in \cite{GNY3} that the stability inequalities in Mochizuki's formula \cite[Theorem 1.4.6]{M2} can be dropped. The resulting formula is known as ``the strong form of Mochizuki's formula'' (e.g., see also \cite[Remark 2.6]{GK1}). We will prove such a strong form of Mochizuki's formula in Section \ref{sec:univinst}.
\end{itemize}

\noindent \textbf{$K3$ surfaces.} Since there is only one basic class $\d=0$ on a $K3$ surface the working of the last three Sections becomes particularly simple and illustrative. On the $\alpha$-monopole branch $Z_1\subset D=\varnothing$ so we also have $n_1=0$. Thus $H=S^{[n_2]}$ over which the universal stable pair \eqref{univs} is 
$$
\cO_S\;\t^{-1}\ \rt{\alpha=(1,0)}\ \cO_S\;\t^{-1}\ \oplus\ \cI_{Z_2}\!\otimes\!L\;\t.
$$
By \eqref{nvira},
\beqa
N_{\alpha}^{\vir} \ &=\ & R\pi_{H*}\(\cI_{\cZ_2}L\) \t^2- R\pi_{H*}\(\cI_{\cZ_2}L\) \t^2- R\hom_{\pi_H}(\cI_{\cZ_2},L^{-1}) \t^{-2} \\
\ &=\ & - \big[R\pi_{H*}\(\cI_{\cZ_2}L\)\big]^{\vee} \t^{-2}\,\=\, (L^{[n_2]})^{\vee} \t^{-2}-H^*(L)^{\vee} \t^{-2}
\eeqa
so the contribution \eqref{a} is
$$
(-1)^{\chi(L)+n_2}(2t)^{\chi(L)}\!\!\int_{S^{[n_2]}}\frac1{e\(L^{[n_2]}\t^{2}\)}\=
(-2t)^{\chi(L)-3n_2}\!\int_{S^{[n_2]}}s\_{2n_2}\!\(L^{[n_2]}\).
$$
We sum this over all $n_2$ for fixed $L$ satisfying the stability condition \eqref{conds}, which becomes
\beq{LH<0}
\begin{aligned}
0\ &<\ L.h,\,\text{ or} \\
0\ &=\ L.h\ \text{ and }\ 0\ >\ n_2-\tfrac12 L^2.
\end{aligned}
\eeq
Notice the second case is empty due to the Hodge index theorem.
We evaluate the $\beta$-monopole branch similarly because \eqref{b} can be nonzero only when $\d'=\d-L=0$ is a basic class. Then by \eqref{eqn:GT2} the pushdown of the virtual cycle vanishes if $n_2>0$ (because $\cO^{[n_2]}$ has a nowhere vanishing section $1$, so $c_{n_2}(\cO^{[n_2]})=0$). So we set $n_2=0$ and, by \eqref{bN+},
$$
N_{\beta}^{\vir}\=-R \pi_{H*} (\cI_{\cZ_1}L) \t^{2}\=L^{[n_1]} \t^{2}-H^*(L) \t^{2}.
$$
Therefore the $\beta$-monopole contribution \eqref{b} is
\beqa
(-1)^{\chi(E)} \int_{S^{[n_1]}}\frac1{e(N_{\beta}^{\vir})} \ &=\ &
(-1)^{\chi(E)} (2t)^{\chi(L)}\int_{S^{[n_1]}}\frac1{e\(L^{[n_1]}\t^2\)} \\
\ &=\ & (-2t)^{\chi(L)-3n_1}\!\!\int_{S^{[n_1]}}s\_{2n_1}\!\(L^{[n_1]}\),
\eeqa
using the sign $(-1)^{\chi(E)} = (-1)^{\chi(L) + n_1}$.

We sum over all $n_1$ for fixed $L$ satisfying the stability condition \eqref{conds},
\beq{LH>0}
\begin{aligned}
0\ &>\ L.h,\,\text{ or} \\
0\ &=\ L.h\ \text{ and }\ n_1\ >\ \tfrac12 L^2.
\end{aligned}
\eeq
Again \eqref{LH<0} and \eqref{LH>0} perfectly partition the space of all $L$ and $n$ once we notice the case $L.h=0,\,n=\frac12 L^2$ does not occur when stable\,=\,semistable. 
Therefore summing the $\alpha$- and $\beta$- contributions gives the total monopole contribution
$$
(-2t)^{\chi(L)-3n}\!\int_{S^{[n]}}s\_{2n}\!\(L^{[n]}\)
$$
\emph{for any} $L=\det E$ and $n=c_2(E)$.

By Remark \ref{rmk:addtwist}, including the twist amounts to replacing $L$ by $\cL$. 
A formula for the Segre numbers of Hilbert schemes of points on any surface was conjectured by Lehn \cite{Leh} (and ultimately proved by Marian-Oprea-Pandharipande \cite{MOP2} using work of Voisin \cite{Voi}). Earlier, the case of $K3$ surfaces was established by Marian-Oprea-Pandharipande via virtual localization on Quot schemes \cite{MOP1}. Their result is as follows:
\begin{thm}[Marian-Oprea-Pandharipande] \label{thm:MOP}
On a $K3$ surface $S$ with line bundle $\cL$, using the variable substitution
$Q=p(1+2p)^2$, we have 
$$
\sum_{n \geq 0} Q^n \int_{S^{[n]}}s\_{2n}\!\(\cL^{[n]}\)\ =\ (1+2p)^{\frac{1}{2} \cL^2} (1+2p)^{3}(1+6p)^{-1}.
$$
\end{thm}

\section{Applications} \label{sec:univ}

\subsection{Hilbert schemes of points} \label{sec:Hilb}

We recall the well-known universality result of \cite{EGL} for integrals on Hilbert schemes of points on a smooth projective surface $S$. It is important that $S$ is allowed to be disconnected. 

\begin{thm}[Ellingsrud-G\"ottsche-Lehn] \label{thm:EGL}
Fix vector bundles $E_1, \ldots, E_{\ell}$ of ranks $r_1, \ldots, r_{\ell}$ on $S$, and $n\ge1$. Let $\mathsf{P}$ be a polynomial expression\footnote{We suppress the ring of coefficients of this polynomial. It is often $\Q$ but in our applications later it will be $\Q[t,t^{-1}]$.} in the Chern classes of $E_i^{[n]}$ and $T_{S^{[n]}}$. Then there exists a polynomial expression $\widetilde{\mathsf{P}}$ in the ranks $r_i$ and Chern number of $E_i$ and $T_S$ such that
\[
\int_{S^{[n]}} \mathsf{P}\ =\ \widetilde{\mathsf{P}}.
\]
The polynomial expression $\widetilde{\mathsf{P}}$ \emph{only} depends on $\mathsf{P}$.
\end{thm}

This result is particularly powerful when applied at the level of formal power series, summed over all $n \geq 1$, and when the insertions $\mathsf{P}$ are ``suitably multiplicative'' as we now discuss. Suppose we have a polynomial expression $\mathsf{P}_n$ in the Chern classes of $E_1, \ldots ,E_{\ell}$ and $T_{S^{[n]}}$ on $S^{[n]}$ for all $n \geq 1$. Then we can form the generating series
\[
\mathsf{G}_{S,E_1, \ldots, E_{\ell}}(q)\ =\ 1 + \sum_{n=1}^{\infty} q^n \int_{S^{[n]}} \mathsf{P}_n.
\]
We suppose that the collection $\{\mathsf{P}_n\}_{n=1}^{\infty}$ satisfies the following multiplicative property: for any smooth projective, possibly disconnected, surfaces $S', S''$ with vector bundles $E_1', \ldots, E_\ell'$ of ranks $r_1, \ldots, r_{\ell}$ on $S'$, and vector bundles $E_1'', \ldots, E_\ell''$ of ranks $r_1, \ldots, r_{\ell}$ on $S''$, we have
\begin{equation} \label{eqn:multprop}
\mathsf{G}_{S' \sqcup S'',\,E_1' \sqcup E_1'', \ldots, E_{\ell}' \sqcup E_{\ell}''}(q)\ =\ \mathsf{G}_{S',E_1', \ldots, E_{\ell}'}(q) \cdot \mathsf{G}_{S'',E_1'', \ldots, E_{\ell}''}(q).
\end{equation}
\begin{cor} \label{cor:univ}
If \eqref{eqn:multprop} holds then there exist formal power series 
\[
A(q),\,B(q),\,\{ C_i(q) \}_{i=1}^{\ell},\,\{D_i(q)\}_{i=1}^{\ell},\,\{E_{ij}(q)\}_{1 \leq i \leq j \leq \ell} \quad \mathrm{in} \quad 1+q\Q[\![q]\!] 
\]
depending \emph{only} on the choice of insertions $\{\mathsf{P}_n\}_{n=1}^{\infty}$ and $r_1, \ldots, r_{\ell}$, with the following property. For any smooth projective, possibly disconnected, surface $S$ and vector bundles $E_1, \ldots, E_{\ell}$ on $S$ of ranks $r_1, \ldots, r_{\ell}$, the series $\mathsf{G}_{S,E_1, \ldots, E_{\ell}}(q)$ is given by \footnote{For a formal power series $A(q) \in 1+ q\Q[\![q]\!]$ and $N \in \Z$, we define $A(q)^N := \exp(N \log(A(q)))$.}
\[
 A(q)^{c_1(S)^2} B(q)^{c_2(S)} \prod_i C_i(q)^{c_1(E_i) c_1(S)} \prod_i D_i(q)^{c_2(E_i)} \prod_{i \leq j} E_{ij}(q)^{c_1(E_i)c_1(E_j)}. 
\]
\end{cor}

Thus we ``only'' need to determine $\mathsf{G}_{S,E_1, \ldots, E_{\ell}}(q)$ on a finite collection of tuples $(S,E_1, \ldots, E_{\ell})$ for which the corresponding vectors of Chern numbers
\begin{equation*} \label{eqn:Chernvector}
\Big( c_1(S)^2,\,c_2(S),\,\{c_1(E_i)c_1(S)\}\_{i},\,\{c_2(E_i)\}\_{i},\,\{c_1(E_i)c_1(E_j)\}\_{i \leq j} \Big)
\end{equation*}
form a $\Q$-basis. Then taking $\log$ and applying Gaussian elimination gives $A(q)$, $B(q)$, $C_i(q)$, $D_i(q)$, $E_{ij}(q)$. 

\subsection{Universality for Segre integrals} \label{sec:univSegre}

Suppose $L, \cL$ are line bundles on $(S,h)$ such that
\beq{gcd1}
\gcd(2,L.h)\ =\ 1.
\eeq
Then Gieseker and slope stability and semistability all coincide for rank 2 sheaves $E$ on $S$ with $\det(E) \cong L$. In this case, the instanton locus $\cM^s_{h,\cL}(2,L,c_2)_{\mathrm{inst}} = \cM^s_h(2,L,c_2)_{\mathrm{inst}}$ is independent of $\cL$. Its coarse moduli space $M^s_h(2,L,c_2)_{\mathrm{inst}}$ is the usual Gieseker-Maruyama-Simpson moduli space of stable sheaves. We suppose furthermore that $L^{-1} \otimes K_S \otimes \cL$ has a square root as a line bundle and form the generating series
\begin{align}
\begin{split} \label{eqn:ZSegre}
\mathsf{Z}_{S,h,L,\cL}^{\mathrm{inst}}(q) &\ :=\ \sum_{c_2} (t^{-1} q)^{\vd} \int_{[\cM^s_h(2,L,c_2)_{\mathrm{inst}}]^{\vir}} s_v(R\pi_*(\cE')),
\end{split}
\end{align}
where $\cE' := \cE \otimes \widetilde{K}^{\frac{1}{2}}$ with $\widetilde{K} := L^{-1} \otimes K_S \otimes \cL$ and $v, \vd$ are given in \eqref{eqn:vdformula}. We defined the monopole generating series in \eqref{monoZ}. Therefore, the total SQCD generating series is given by
$$
\mathsf{Z}_{S,h,L,\cL}^{\mathrm{SQCD}}(q) \= \sum_{c_2} q^{\vd} \int_{[\cM_{h,\cL}^s(2,L,c_2)]^{\vir}} 1 \= \mathsf{Z}_{S,h,L,\cL}^{\mathrm{inst}}(q) + \mathsf{Z}_{S,h,\cL}^{\mathrm{mono}}(q).
$$
It is actually \emph{polynomial} in $q^{-1}$, lying in $\Q[t q^{-1}]$, by the $\vd>0$ vanishing result of Section \ref{invariants}.

The monopole contribution is governed by universal series as follows.
\begin{prop} \label{prop:univmono}
There are universal series $A(q)$, $B(q)$, $C(q)$, $D(q)$, $E(q)$, $F(q)$ such that\,---\,for any line bundle $\cL$ on a smooth polarized surface $(S,h)$ with $h^{2,0}(S) > 0$\,---\,the generating series $\mathsf{Z}_{S,h,\cL}^{\mathrm{mono}}(q)$ equals 
\begin{multline*}
A(q)^{\chi(\cO_S)} B(q)^{K_S^2} C(q)^{\cL^2} D(q)^{K_S \cL} \sum_{\d \in H^2(S,\Z)} \mathsf{SW}_{\d}(S) E(q)^{\cL \d} F(q)^{\d^2}.
\end{multline*}
\end{prop}
\begin{proof}
The proof is essentially the same as for \cite[Proposition 3.3]{GK1}. We include it for completeness. Roughly speaking, the idea is to first isolate the part of $\mathsf{Z}_{S,h,\cL}^{\mathrm{mono}}(q)$ involving integrals over Hilbert schemes and apply Corollary \ref{cor:univ} to it. Define
$$
\mathsf{G}_{S,\cL,\d}(q) \ :=\ \frac{1}{\mathsf{C}_{S,\cL,\d}} \sum_{n_1,n_2 \geq 0} q^{\vd}\int_{S^{[n_1]} \times S^{[n_2]}} \frac{e(\cO(\d)^{[n_1]}) \, e((K_S \cL (-\d))^{[n_2]}  \t^{2})}{Q( \cI_{\cZ_1}(\d)  \mathfrak{t}^{-1}, \cI_{\cZ_2} K_S \cL (-\d)  \mathfrak{t} )}\,,
$$
where $\vd$ and the normalization term $\mathsf{C}_{S,\cL,\d}$ (called perturbative term in physics) are defined by
\begin{eqnarray}
\vd &=& 3n_1+3n_2 + \vd', \nonumber \\
\vd' &=& 3\d \cL - \frac{1}{2} \cL^2 - K_S^2 - \frac{3}{2} K_S \cL - \chi(\cO_S), \nonumber \\ \label{Cdef}
\mathsf{C}_{S,\cL,\d} &=& \frac{ (2t)^{-\chi(K_S \cL (-\d))} q^{\vd'}    }{ e\(\!-\chi(K_S \cL (-2\d)  \mathfrak{t}^2) - \chi(K_S^{-1} \cL^{-1} (2\d)\mathfrak{t}^{-2})\)}\,.
\end{eqnarray}
Note that 
$$
\mathsf{G}_{S,\cL,\d}(q)\ \in\ 1 + q^{\frac{1}{2}}\Q[t,t^{-1}][\![q^{\frac{1}{2}}]\!]
$$
is an expression that is well-defined for \emph{any} smooth projective surface $S$, possibly disconnected and possibly with $h^{2,0}(S) = 0$, any line bundle $\cL$ on $S$, and any algebraic class $\d \in H^2(S,\Z)$. Then for surfaces satisfying $h^{2,0}(S)>0$, we have
$$
\mathsf{Z}_{S,h,\cL}^{\mathrm{mono}}(q)\ =\ \sum_{\d \in H^2(S,\Z)} \mathsf{SW}_{\d}(S) \mathsf{C}_{S,\cL,\d} \mathsf{G}_{S,\cL,\d}(q).
$$
However, $\mathsf{G}_{S,\cL,\d}(q)$ involves integrals over \emph{products} of Hilbert schemes so it is not manifestly of the form of Section \ref{sec:Hilb}. This can be solved by the following trick used in \cite[Section 5]{GNY1}. Define $S_2 := S \sqcup S$, then the Hilbert scheme of $n$ points on $S_2$ satisfies
\beq{SSS}
S_2^{[n]}\ =\ \bigsqcup_{n_1+n_2=n} S^{[n_1]} \times S^{[n_2]}.
\eeq
We endow $S_2^{[n]}$ with the trivial $\C^*$-action. Let $\cI_{\cZ_1}$, $\cI_{\cZ_2}$ denote the ideal sheaves on $S_2^{[n]} \times S$ whose restrictions to $S^{[n_1]} \times S^{[n_2]} \times S$ are the obvious universal ideal sheaves there. (In other words $\cZ_i$ is entirely supported on the $i$th factor of the products \eqref{SSS}.) Let $V_{\cL,\d}$ be the vector bundle on $S_2^{[n]}$ such that
$$
V_{\cL,\d}\big|_{S^{[n_1]} \times S^{[n_2]}}\ =\ \cO(\d)^{[n_1]} \boxplus (K_S\cL(-\d))^{[n_2]} \t^2.
$$ 
Then we can rewrite
\begin{align*}
\mathsf{G}_{S,\cL,\d}(q) \ &=\ \frac{1}{\mathsf{C}_{S,\cL,\d}} \sum_{n \geq 0} q^{\vd}  \int_{S_2^{[n]} } \frac{e(V_{\cL,\d})}{Q( \cI_{\cZ_1}(\d)  \mathfrak{t}^{-1}, \cI_{\cZ_2} K_S \cL (-\d)  \mathfrak{t} )}\,, \\
\vd \ &=\ 3n + 3\d \cL - \frac{1}{2} \cL^2 - K_S^2 - \frac{3}{2} K_S \cL - \chi(\cO_S),
\end{align*}
where $Q$ is defined as in \eqref{def:Q} now using $\cI_{\cZ_i}$ defined as above and for the projection $\pi \colon S_2^{[n]} \times S \to S_2^{[n]}$. 

Now $\mathsf{G}_{S,\cL,\d}(q)$ is essentially written in the form of Theorem \ref{thm:EGL}.\footnote{Though not literally, since the current version involves ideal sheaves $\cI_{\cZ_1}$, $\cI_{\cZ_2}$ on $S_2^{[n]} \times S$.} A small variation on Theorem \ref{thm:EGL}, stated and proved in \cite[Lemma 5.5]{GNY1}, then shows that for each $n$ there exist universal polynomials $\widetilde{\mathsf{P}}_n$ with coefficients in $\Q[t,t^{-1}]$ in the Chern numbers
$$
\chi(\cO_S), \,K_S^2, \,\cL^2, \,K_S \cL, \, \cL \d, \,\d^2, \,\d K_S
$$
such that 
$$
\int_{S_2^{[n]} }  \frac{e(V_{\cL,\d})}{Q( \cI_{\cZ_1}(\d)  \mathfrak{t}^{-1}, \cI_{\cZ_2} K_S \cL (-\d)  \mathfrak{t} )}\ =\ \widetilde{\mathsf{P}}_n.
$$

Finally, we claim $\mathsf{G}_{S,\cL,\d}(q)$ satisfies the multiplicative property \eqref{eqn:multprop}. Suppose $S = S' \sqcup S''$, let $\cL$ be a line bundle on $S$ and $\d \in H^2(S,\Z)$ an algebraic class, for which we write
$$
\cL|_{S'}\ =\ \cL',\quad \cL|_{S''}\ =\ \cL'',\quad \d|_{S'}\ =\ \d',\quad \d|_{S''}\ =\ \d''.
$$
Then it suffices to show
$$
\mathsf{G}_{S,\cL,\d}(q)\ =\ \mathsf{G}_{S',\cL',\d'}(q) \cdot \mathsf{G}_{S'',\cL'',\d''}(q).
$$
We note that
$$
S_{2}^{[n]}\ =\ \bigsqcup_{n_1+n_2 = n} S_{2}^{\prime [n_1]} \times S_{2}^{\prime \prime [n_2]}.
$$
Since $\cI_{\cZ_i} = \cI_{\cZ_i}' \boxplus \cI_{\cZ_i}''$, we have
\begin{align*}
&R \hom_\pi (\cI_{\cZ_1}(\d), \cI_{\cZ_2}K_S\cL(-\d))|_{S_{2}^{\prime [n_1]} \times S_{2}^{\prime \prime [n_2]}}\ =\ \\
&R \hom_\pi (\cI_{\cZ_1}'(\d'), \cI_{\cZ_2}'K_{S'}\cL'(-\d')) \boxplus R \hom_\pi (\cI_{\cZ_1}''(\d''), \cI_{\cZ_2}''K_{S''}\cL''(-\d''))
\end{align*}
and similarly with $\cI_{\cZ_1}$ and $\cI_{\cZ_2}K_S \cL(-\d)$ interchanged. We also have
\begin{align*}
T_{S_{2}^{[n]}}\big|_{S_{2}^{\prime [n_1]} \times S_{2}^{\prime \prime [n_2]}} \ &=\ T_{S_{2}^{\prime [n_1]}} \boxplus T_{S_{2}^{\prime \prime [n_2]}}, \\
V_{\cL,\d}\big|_{S_{2}^{\prime [n_1]} \times S_{2}^{\prime \prime [n_2]}} \ &=\ V_{\cL',\d'} \boxplus V_{\cL'',\d''}.
\end{align*}
The multiplicativity of $\mathsf{C}_{S,\cL,\d} = \mathsf{C}_{S',\cL',\d'} \mathsf{C}_{S'',\cL'',\d''}$ \eqref{Cdef} and $e(A \oplus B) = e(A) e(B)$ for $\C^*$-equivariant complexes $A,B$ now implies the required multiplicative property. 
\end{proof}

\begin{rmk}
We can be more precise about the universal series. It follows from the proof that there are 
$$
\overline{A}(q),\,\overline{B}(q),\,\overline{C}(q),\,\overline{D}(q),\,\overline{E}(q),\,\overline{F}(q)\ \in\ 1 + q \Q[\![q]\!]
$$
such that
\begin{align*}
\frac{A(q)}{(-2t) q^{-1}} \ &=\ \overline{A}((t^{-1}q)^3), \quad \frac{B(q)}{(-2t) q^{-1}} \ =\ \overline{B}((t^{-1}q)^3), \\
\frac{C(q)}{ ((-2 t)q^{-1})^{\frac{1}{2}}} \ &=\ \overline{C}((t^{-1}q)^3), \quad \frac{D(q)}{((-2t) q^{-1})^{\frac{3}{2}}} \ =\ \overline{D}((t^{-1}q)^3), \\
\frac{E(q)}{(2t)^{-3}q^{3}} \ &=\ \overline{E}((t^{-1}q)^3), \quad -F(q) \ =\ \overline{F}((t^{-1}q)^3).
\end{align*}
\end{rmk}

The series $A(q)$, $C(q)$ are determined by the calculation on $K3$ surfaces in Section \ref{sec:sum} and Marian-Oprea-Pandharipande's result of Theorem \ref{thm:MOP}.
\begin{cor} \label{cor:K3}
Under the variable substitution $\left(\frac{q}{-2t}\right)^3=p(1+2p)^2$,
\begin{align*}
\frac{A(q)}{(-2t) q^{-1}} \ =\ (1+2p)^{\frac{3}{2}}(1+6p)^{-\frac{1}{2}}, \quad \frac{C(q)}{ ((-2 t)q^{-1})^{\frac{1}{2}}}  \ =\ (1+2p)^{\frac{1}{2}}.
\end{align*}
\end{cor}

Direct calculations on products of Hilbert schemes of points (using standard universality and localization methods as, for instance, described in \cite[Chapter V]{GKMT}), give the following.
\begin{align*}
\overline{A}(q) \ &=\ 1+{\frac {3}{32}}\,{q}^{2}+{\frac {5}{32}}\,{q}^{3}+{\frac {495}{2048}
}\,{q}^{4}
 + O(q^{5}), \\
\overline{B}(q)  \ &=\ 1-\frac{1}{2} \,{q}-{\frac {9}{32}}\,{q}^{2}-{\frac {17}{64}}\,{q}^{3}-{
\frac {617}{2048}}\,{q}^{4}
 + O(q^{5}), \\
\overline{C}(q)  \ &=\ 1-\frac{1}{8} \,{q}-{\frac {9}{128}}\,{q}^{2}-{\frac {65}{1024}}\,{q}^{3}-{
\frac {2261}{32768}}\,{q}^{4}
 + O(q^{5}), \\
\overline{D}(q)  \ &=\ 1-\frac{1}{2} \,{q}-{\frac {29}{128}}\,{q}^{2}-{\frac {51}{256}}\,{q}^{3}-{
\frac {7101}{32768}}\,{q}^{4}
 + O(q^{5}), \\
\overline{E}(q)  \ &=\ 1+{q}+{\frac {77}{64}}\,{q}^{2}+{\frac {101}{64}}\,{q}^{3}+{\frac 
{4459}{2048}}\,{q}^{4}
 + O(q^{5}), \\
\overline{F}(q)   \ &=\ 1 + O(q^{5}).
\end{align*}

For $A(q), C(q)$, which we know to all orders, these are merely consistency checks. These expressions suggest the following conjecture: 
\begin{conj}
We have $F(q) = -1$ and $D(q)^{-2} = - E(q)$.
\end{conj}

There are two interesting ranges to discuss: (1) $\vd \leq 0$ with physics implications and (2) $\vd > 0$ with mathematical implications for virtual Segre numbers. \\

\noindent $\boldsymbol{\vd \leq 0.}$ In the range ``$\vd \leq 0$ and $v<0$'', where $v, \vd$ are given in \eqref{eqn:vdformula}, we have $\mathsf{Z}_{S,h,\cL}^{\mathrm{SQCD}}(q) = \mathsf{Z}_{S,h,\cL}^{\mathrm{mono}}(q)$ (so we have dropped $L$ from the notation). We list three examples as an illustration (though we checked many more). For notational simplicity, we set $t=1$ without loss of generality.
\begin{itemize}
\item For $S=K3$ we have 
\beqa
\cL^2=2: && \left\{\!\!\begin{array}{l}\mathsf{Z}_{K3,h,\cL}^{\mathrm{mono}}(q)\,=\,-\frac{8}{q^3}+2 -\frac{1}{2}q^3-\frac{5}{4}\,q^6 - \frac{35}{16}\,q^9+ \ldots, \\[.5em]
 \mathsf{Z}_{K3,h,\cL}^{\mathrm{SQCD}}(q)\,=\,-\frac{8}{q^3}+2.
\end{array}\right. \\
\cL^2=6: && \left\{\!\!\begin{array}{l}\mathsf{Z}_{K3,h,\cL}^{\mathrm{mono}}(q)\,=\,-\frac{32}{q^5}+\frac{24}{q^2} -\frac{1}{2}q^4-\frac{15}{8}\,q^7 + \ldots, \\[.5em]
 \mathsf{Z}_{K3,h,\cL}^{\mathrm{SQCD}}(q)\,=\,-\frac{32}{q^5}+\frac{24}{q^2}.
\end{array}\right.
\eeqa
\item For a minimal surface $S$ of general type with $\chi(\cO_S)=3$, $K_S^2=1$ there are two Seiberg-Witten basic classes $\d=0,\,K_S$ with $\mathsf{SW}_0(S) = 1$ and $\mathsf{SW}_{K_S}(S) = (-1)^{\chi(\cO_S)} = -1$ \cite{DKO, CK}. For $\cL=\cO_S$,
\beqa
\mathsf{Z}^{\mathrm{mono}}_{S,h,\cL}(q) &=& \frac{32}{q^4}-\frac{16}{q}+2q^5+\frac{35}{8}q^8+\dots,\\
\mathsf{Z}_{S,h,\cL}^{\mathrm{SQCD}}(q) &=& \frac{32}{q^4}-\frac{16}{q}.
\eeqa

\end{itemize}
The $K3$ example is in agreement with the physical partition function evaluated in \cite{AFM2}, and we find agreement with the more general analysis of \cite{FMM}. As a consistency check, one can verify that the $q^{>0}$ terms are in perfect agreement with the numbers produced by the conjectures in \cite{GK3} (specifically, \cite[Conjecture 2.8]{GK3} combined with the universal series in \cite[Section 4.2]{GK3}).
\vspace{.3cm} \\
\noindent $\boldsymbol{\vd > 0.}$ Combining Proposition \ref{prop:univmono} with the vanishing result of Section \ref{invariants}, we obtain universality of virtual Segre numbers.
\begin{cor} \label{cor:Segre}
There are universal series $A(q),\,B(q), \dots ,F(q)$ with the following properties. For a polarized smooth surface $(S,h)$ with $h^{2,0}(S) > 0$ and  line bundles $L,\,\cL$ such that $L^{-1}K_S\cL$ has a square root, $\mathsf{Z}_{S,h,L,\cL}^{\mathrm{inst}}(q)$ and
$$
-A(q)^{\chi(\cO_S)} B(q)^{K_S^2} C(q)^{\cL^2} D(q)^{K_S \cL} \sum_{\d \in H^2(S,\Z)} \mathsf{SW}_{\d}(S) E(q)^{\cL \d} F(q)^{\d^2}
$$
have the same coefficients of all positive powers of $q$.
\end{cor}

This determines the virtual Segre numbers for instanton moduli spaces $M_h^s(2,L,c_2)_{\mathrm{inst}}$ for which $c_2$ satisfies
$$
3\Big(c_2 - \frac{1}{4}L^2\Big) \ >\ \frac{1}{4}(3e(S) + 4\sigma(S) - \cL^2).
$$
This proves part of \cite[Conjecture 2.8]{GK3} for $r=2$ and $\vd>0$. The conjecture was made for arbitrary rank $r>1$ and more general Segre insertions, but only for $h^{2,0}(S) >0$ and $b_1(S) = 0$. Our result works for any $b_1(S)$. 

\medskip

\begin{ex} \label{ex:Ab1}
For $S=A$ an abelian surface, the only Seiberg-Witten basic class is $\d=0$ with $\mathsf{SW}_0(A) = 1$, so $\mathsf{Z}_{A,h,\cL}^{\mathrm{mono}}(q) = C(q)^{\cL^2}$ where $C(q)$ is explicitly given in Corollary \ref{cor:K3}. In particular, in the range $12(c_2 - \frac{1}{4}L^2)>-\cL^2$ this expression computes the virtual Segre numbers. 
\end{ex}

For $S$ a $K3$ surface a conjectural closed formula for virtual Segre numbers for instanton moduli spaces of any rank $r>1$ was proposed in \cite{GK3}. This conjecture was proved by Oberdieck \cite{Obe} via a reduction to the rank 1 case using Markman's monodromy operators \cite{Mar}. For $r=2$ and in the above range, this paper provides an alternative such reduction to the rank 1 case via Corollaries \ref{cor:Segre} and \ref{cor:K3}.


\subsection{Arbitrary instanton integrals} \label{sec:univinst}

So far, we have only integrated the insertion 1 over the moduli space $\cM^s$ of quadruples and then applied the $\vd>0$ vanishing result of Section \ref{invariants}. In this Section, we consider more general insertions, which has a huge number of applications. In particular, we derive an improved version of Mochizuki's formula for rank 2 instanton invariants \cite[Theorem 1.4.6]{M2}.

As usual we fix $(S,h)$ with $h^{2,0}(S) > 0$, $\gcd(2,L.h)=1$, and choose $\cL$ so that $L^{-1} \otimes K_S \otimes \cL$ has a square root. 

Fix a finite number of algebraic cohomology classes $\theta_i \in H^*(S,\Q)$. Let $\mathsf{P}(\cE)$ be a polynomial expression in slant products
$$
\pi_{M*} \left( \pi_S^* \theta_i  \cdot \ch_a(\cE) \right), \quad a > 0
$$
and Chern classes of the virtual tangent bundle
$$
R\hom_{\pi}(\cE,\cE)_0[1].
$$
We require that $\mathsf{P}(\cE)$ is of pure degree $2d$, i.e.,
$$
\mathsf{P}(\cE)\ \in\ H^{2d}(\cM_{\mathrm{inst}}^L,\Q),\ \text{ where }\  0 \,\leq\,2d\,\leq 2v
$$
and $v$ is the virtual dimension \eqref{eqn:vformula} of $\cM^L_{\op{inst}}$.
Using the $\C^*$-equivariant universal sheaf $\cE$ on all of $\cM^s \times S$ lifts the insertion $\mathsf{P}(\cE)$ to an equivariant cohomology class on all of $\cM^s$.

A particularly interesting insertion is given by
$$
c_v\(R\hom_{\pi}(\cE,\cE)_0[1]\)
$$
which leads to the virtual Euler characteristics $e^{\vir}(M_{\mathrm{inst}}^L)$ studied in \cite{GK1}. The latter are part of the Vafa-Witten invariants of $S$ by \cite{VW, TT1, TT2}. 

\begin{thm} \label{thm:Mochistyle}
If $d=\deg(\mathsf{P}(\cE)) < \vd$ then 
\beq{locP}
t^{d-\vd} \int_{[\cM_{\mathrm{inst}}^L]^{\vir}} \frac{\mathsf{P}(\cE)}{c_{\bullet}\(R\pi_*(\cE \otimes L^{-\frac{1}{2}} \otimes K_S^{\frac{1}{2}} \otimes \cL^{\frac{1}{2}})\)}
\eeq
is given by\footnote{Here $\mathsf{P}(\cI_{\cZ_1} \widetilde{K}^{-\frac{1}{2}}(\d) \t^{-1} \oplus \cI_{\cZ_2} \widetilde{K}^{\frac{1}{2}} L (-\d) \t)$ is the expression obtained from $\mathsf{P}(\cE)$ by formally replacing $\cE$ by $\cI_{\cZ_1} \widetilde{K}^{-\frac{1}{2}}(\d) \t^{-1} \oplus \cI_{\cZ_2} \widetilde{K}^{\frac{1}{2}} L (-\d) \t$ and all Chern classes by $\C^*$-equivariant Chern classes with respect to the trivial $\C^*$-action on $S^{[n_1]} \times S^{[n_2]}$.}
\begin{align*}
&\sum_{n_1, n_2 \geq 0, \d \in H^2(S,\Z) \atop n_1+n_2 = c_2 - (\d - \widetilde{K}/2) (L - \d+\widetilde{K}/2)} -(2t)^{-\chi(K_S \cL (-\d))} \,\mathsf{SW}_{\d}(S) \cdot \\
&\int_{S^{[n_1]} \times S^{[n_2]}}\!\!\!\!\!\!\frac{\mathsf{P}(\cI_{\cZ_1} \widetilde{K}^{-\frac{1}{2}}(\d) \t^{-1} \oplus \cI_{\cZ_2} \widetilde{K}^{\frac{1}{2}} L (-\d) \t) \, e(\cO(\d)^{[n_1]}) \, e((K_S \cL (-\d))^{[n_2]}  \t^{2})}{Q( \cI_{\cZ_1}(\d)  \mathfrak{t}^{-1}, \cI_{\cZ_2} K_S \cL (-\d)  \mathfrak{t} )}
\end{align*}
with $\widetilde{K} := L^{-1} \otimes K_S  \otimes \cL$.
\end{thm}
\begin{proof}
For $d<\vd$ the $\C^*$-equivariant integral 
\beq{intP}
\int_{[\cM^s]^{\vir}} \mathsf{P}(\cE)\ \in\ t^{d-\vd} \cdot \Q
\eeq
vanishes for degree reasons. Thus its localisation \eqref{locP} to the instanton locus equals minus the sum of its localisations to the $\alpha$- and $\beta$- monopole loci. Carrying the extra insertion $\mathsf{P}(\cE)$ through the working of Sections \ref{amonoloc} and \ref{bmonoloc}\,---\,culminating in Theorem \ref{thm:added}\,---\,gives the result.
\end{proof}

This theorem reduces to the case of Segre integrals when we take $\mathsf{P}(\cE)=1$
and $d=0$. At the other extreme, we can take $d = v$. Then, for degree reasons, the denominator does not contribute in the instanton integral \eqref{intP}, which reduces to
$$
t^{v-\vd} \int_{[\cM_{\mathrm{inst}}^L]^{\vir}} \mathsf{P}(\cE)
$$
and is \emph{independent of $\cL$}! On the other hand, the $d<\vd$ condition becomes 
\begin{equation} \label{eqn:upperbound}
4c_2 - L^2 \ <\ \cL^2 - \sigma(S),
\end{equation}
and the right hand side of Theorem \ref{thm:Mochistyle} also depends on $\cL$. By taking $\cL^2 \gg 0$ we can always satisfy \eqref{eqn:upperbound} so that Theorem \ref{thm:Mochistyle} essentially computes \emph{any} virtual rank 2 instanton invariant. When $\mathsf{P}(\cE)$ is an integral polynomial expression of degree $v$ in the Chern classes of $R\hom_{\pi}(\cE,\cE)_0[1]$ it descends to an integral class on the coarse moduli space $M_{\mathrm{inst}}^s$ such that
$$
t^{v-\vd} \int_{[\cM_{\mathrm{inst}}^L]^{\vir}} \mathsf{P}(\cE) \= \frac{t^{v-\vd}}{2} \int_{[M_{\mathrm{inst}}^L]^{\vir}} \mathsf{P}(\cE)\ \in\ \frac{t^{v-\vd}}{2} \cdot \Z.
$$

\subsection{The strong form of Mochizuki's formula.}\label{strong} For $d=v$ and taking $\cL = L K_S^{-1}$ (thus $\widetilde{K} = \cO_S$ has a trivial square root) the formula of Theorem \ref{thm:Mochistyle} reduces verbatim to Mochizuki's formula \cite[Theorem 1.4.6]{M2} but 
\begin{itemize}
\item without assuming the reduced Hilbert polynomial satisfies $p\_E>p\_{K_S}$,
\item without restricting to the sum over $\d, n_1, n_2$ satisfying stability inequalities like \eqref{conds},
\item without the condition $b_1(S) = 0$.
\end{itemize}
Mochizuki's formula but without the first two restrictions above is known as ``the strong form of Mochizuki's formula" conjectured to hold in \cite{GNY3}. 

\begin{cor} \label{cor:strongMoc}
If $\gcd(2,L.h)=1$ the strong form of Mochizuki's formula conjectured in \cite{GNY3} holds, and  without the requirement $b_1(S) = 0$.
\end{cor}

The fact that we can drop the condition $p\_E>p\_{K_S}$ \emph{and} remove the stability inequalities is one of the advantages of including the $\beta$-branch and using a $(-2)$-shifted symplectic structure. That we can also drop the $b_1(S)=0$ condition is a consequence of \cite[Theorem 6]{GT2}.

In the language of Section \ref{moneqn}, Mochizuki halved the equations \eqref{PUeqns} in a different way by using the perfect obstruction theory $T_\alpha$ \eqref{Told} when there is no $\beta$-branch. To arrange this he is forced to impose the condition $p\_E>p\_{K_S}$ so that $\Hom(E,K_S)=H^2(E)^*=0$ \cite[Lemma 7.3.10]{M2} and he is forced to keep the stability inequalities \eqref{conds}. Under these constraints our \cite{OT1} virtual cycle agrees with his \cite{BF} virtual cycle by \cite[Section 8]{OT1}. But ours works more generally when the constraints do not hold and there is a nonempty $\beta$-branch, thus proving the strong form of Mochizuki's formula conjectured in \cite{GNY3}. 

A second way in which our treatment is much simpler than Mochizuki's is the following. Roughly speaking, he considers integrals over the different GIT quotients of our moduli space by its $\C^*$ action, parameterised by a linearisation or moment map level $\delta$. He then wall crosses repeatedly to pass from small to large $\delta$. We effectively cross all the walls simultaneously by integrating over our whole moduli space before quotienting. 

On the other hand, Mochizuki does not require $\gcd(2, L.h)=1$ and generalised his formula to arbitrary rank $r > 1$ \cite[Theorem 7.5.2]{M2}. We anticipate that Theorem \ref{thm:Mochistyle} can also be generalized to any rank $r>2$ by recursively applying vanishing when $d<\vd$ and using an extension of our theory to the strictly semistable case \cite{JS, KMT}.

Mochizuki's formula has been used extensively for studying integrals over $M_{\mathrm{inst}}^L$. In \cite{GNY3}, it was applied to prove the Donaldson/Seiberg-Witten correspondence. In \cite{GK1, GK2, GK3}, it was used to compute the instanton part of Vafa-Witten invariants, their $K$-theoretic and elliptic refinements, and virtual Segre and Verlinde numbers, which led to various conjectures about the structure of these invariants. These now all extend to $S$ with $b_1(S)>0$. As a consistency check, we provide the following example.


\begin{ex} \label{ex:Ab2}
Taking $S=A$ an abelian surface, the only Seiberg-Witten basic class is $\d = 0$ and $\mathsf{SW}_{0}(A) = 1$. The instanton part of the Vafa-Witten invariant is given by $e^{\vir}(M_{\mathrm{inst}}^L)$. Applying Theorem \ref{thm:Mochistyle}, we determined 
$$
e^{\vir}(M_{\mathrm{inst}}^L)\ =\ 4\ \text{ when }\, v\,=\,0.
$$
We also calculated $e^{\vir}(M_{\mathrm{inst}}^L) = 0$ for several examples with $v>0$. That these give the correct answers can be seen as follows. The (fixed determinant) instanton moduli space $M_{\mathrm{inst}}^L$ is smooth of expected dimension $v=4c_2 - L^2$ and admits a codeterminant map \cite{Yos}
$$
M_{\mathrm{inst}}^L \To A.
$$
Suppose our fixed Chern character is primitive. For $v=2$ this map is an isomorphism,
for $v=4$ its fibres are $K3$ surfaces, and for $v\ge 6$ its fibres are deformation equivalent to a generalized Kummer variety of dimension $v-2$ \cite[Theorem 0.2]{Yos}. Therefore the fibres have constant Euler characteristic \cite[Corollary 1]{GS} and, since $e(A)=0$, we conclude $e^{\vir}(M_{\mathrm{inst}}^L) = e(M_{\mathrm{inst}}^L) = 0$ whenever $v>0$. On the other hand, for $v=0$,
$M_{\mathrm{inst}}^L$ consists of four reduced points by \cite[Lemma 4.19]{Yos} (see also \cite[Section 9]{Nes}).
\end{ex}

\appendix
\section{Construction of the moduli space} \label{app1}

In this Section we sketch how to adapt work of Schmitt \cite{S1,S2} to prove Theorem \ref{msp}. (There are closely related, but different, constructions in \cite{M1,M2,OST} amongst other sources.) Throughout we use the convention that, for polynomials of one variable, $p\,(\le)\,q$ means $p(n)\le q(n)$ for all sufficiently large $n\gg0$ when discussing semistability and $p(n)<q(n)$ for $n\gg0$ when discussing stability.

We fix Chern classes $(r,c_1,c_2)$ and a line bundle $L$ on $S$ with $c_1(L)=c_1$. We will form a moduli space of quadruples $(E,\alpha,\beta,\eps)$ where $E$ is a torsion free sheaf with the given Chern classes, 
$$
\alpha\colon \cO_S\To E,\quad\beta\colon E\To\det E\otimes L^{-1}\otimes K_S,\quad\eps\colon L\To\det E
$$
satisfying
\beq{eq:relations}
(\alpha\circ\beta)\_0\,=\,0\,\in\,\Hom\(E,E\otimes\det E\otimes L^{-1}\otimes K_S\)\_0\,.
\eeq
In Section \ref{dete} we will show that semistability forces $\eps$ to be an isomorphism. At that point we can interpret $\beta$ as an element of $\Hom(E,K_S)$ as in the rest of the paper.
 
\subsection{A homogeneous tensor}
Schmitt \cite{S1,S2} gives a very general GIT construction of moduli of sheaves plus auxiliary fields. To fit our problem into his framework we have to encode our fields $(\alpha,\beta,\eps)$ in a single tensor which is  \emph{homogeneous} under the action of the scalar automorphisms $\C^*\cdot\id_E$ as in \cite[Section 1.1]{S1}. Notice that $\lambda\id_E$ acts by
\begin{equation}\label{eq:positiveweights}
 (\alpha,\beta,\eps)\ \Mapsto\ 
 (\lambda\alpha,\lambda^{r-1}\beta,\lambda^r\epsilon)
\end{equation}
with positive weights. Therefore the triple
\begin{equation}\label{eq:package}
 \big[\alpha^{\otimes d},\ \beta^{\otimes r}\,\epsilon^{\otimes(r-1)}\big]\ \text{ has homogeneous weight }d\,:=\,r(r-1),
\end{equation}
where, following \cite[Section 1.5]{S1}, the maps are the compositions
$$
\begin{aligned}
\alpha^{\otimes d} \colon&\ E^{\otimes(r-1)d}\To(\Wedge^{r-1}E)^{\otimes d}\To(\det E)^{\otimes d}, \\
\beta^{\otimes r} \colon&\ E^{\otimes(r-1)d}\To(\det E)^{\otimes(d-r)}\otimes E^{\otimes r}\To(\det E)^{\otimes d}\otimes K_S^r\otimes L^{-r}, \\
\epsilon^{\otimes(r-1)} \colon&\ E^{\otimes(r-1)d}\To(\det E)^{\otimes(r-1)^2}\To(\det E)^{\otimes d}\otimes L^{-(r-1)}.
\end{aligned}
$$
All the maps are the obvious ones on the locally free locus of $S$, extended to all of $S$ by Hartog's theorem as in \cite[Proposition
3.1.1]{S1}. Although the tensor products of sheaves involved are not generally flat over moduli space, they do basechange correctly, so everything we have done works in families.

Finally, fix $N'\gg0$ and sheaf injections from the three line bundles multiplying $(\det E)^{\otimes d}$ on the right hand sides into $\cO_S(N')$. The result is a single homogeneous tensor
\begin{equation}\label{eq:schmitt}
 T\colon (E^{\otimes (r-1)d})^{\oplus3}
       \To(\det E)^{\otimes d}\otimes\cO_S(N')
\end{equation}
which determines $(\alpha,\beta,\eps)$ up to the finite ambiguity of $d$th, $r$th and $(r-1)$st roots of unity respectively.

\subsection{Hilbert-Mumford criterion}
\label{sec:weight-comparison}
We use Schmitt's GIT framework \cite{S2} and his calculation of the Hilbert weight of 1-parameter subgroups. Consider a nontrivial saturated filtration
$$
0\,=\,E_0\,\subsetneq\,E_1\,\subsetneq\,\cdots\,\subsetneq\,E_\ell\,=\,E,
$$
and decreasing rational weights $w_1>\cdots>w_\ell$ satisfying
\begin{equation}\label{eq:balance}
 {\sum}_i w_i\rk(E_i/E_{i-1})\=0.
\end{equation}
(In the language of \cite[Section 1]{S2}, Schmitt's $\alpha_i$ is our $(w_i-w_{i+1})/r$, and his $M(\cE^\bullet,\underline\alpha)$ is our $-\sum_i w_iP_{E_i/E_{i-1}}$.) Given a polynomial $\delta\ge0$ (i.e. $\delta(n)\ge0$ for $n\gg0$), his $\delta$-(semi)stability is then
\beq{Ss}
 {\sum}_i w_iP_{E_i/E_{i-1}}-\delta\cdot\mu(T,E_\bullet,\underline w)\ \ (\le)\ \ 0,
\eeq
where the ``leading term" $\mu(T,E_\bullet,\underline w)\in\Q$ is defined in \cite[Section 1]{S2} and calculated in our case below.

We use Schmitt's \emph{asymptotic} (semi)stability of \cite[Section 3.2]{S2}. This takes $\delta$ ``large"\,---\,a linear polynomial $\delta(n)=Cn$ for $C\gg0$ sufficiently large to apply \cite[Theorem 3.3.1]{S2}\,---\,which turns \eqref{Ss} into
$$
\Big[\mu(T,E_\bullet,\underline w)\ >\ 0\Big]\ \text{ or }\ \Big[\mu(T,E_\bullet,\underline w)\=0\ \text{ and }\  {\sum}_i w_iP_{E_i/E_{i-1}}\ (\le)\ 0\Big].
$$
By \cite[Example 2.1.2(i)]{S2} $\mu(T,E_\bullet,\underline w)$ is the maximum occurring weight in the action of $SL(E_\eta)=SL(r)$ on the triple \eqref{eq:package} over the generic point $\eta\in S$. We evaluate this as follows.
\begin{itemize}
\item If $\alpha\ne0$, let $w_\alpha:=w_i$ for the smallest $i$ such that $\im\alpha\subseteq E_i$.
\item If $\beta\ne0$, let $w_\beta:=w_j$ for the smallest $j$ such that $\beta|_{E_j}\ne0$.
\item Assume $\eps\ne0$; this will be justified in Section \ref{dete}. Therefore  its component in \eqref{eq:package} is both nonzero and $SL(r)$-invariant.
\end{itemize}
Then considering the weights on the three components of \eqref{eq:schmitt} at the generic point $\eta\in S$ gives
\begin{equation}\label{eq:mu}
\mu(T,E_\bullet,\underline w)\={\max}'\(-dw_\alpha,rw_\beta,0\),
\end{equation}
where $\max'$ indicates that we omit $-dw_\alpha$ from the maximum if $\alpha=0$, and $rw_\beta$ if $\beta=0$; we never omit 0 because $\eps\ne0$.

Therefore $\mu(T,E_\bullet,\underline w)\ge0$ when $\eps\ne0$, simplifying the stability condition: we need only test
\begin{equation}\label{eq:stability}
{\sum}_i w_iP_{E_i/E_{i-1}}\ (\le)\ 0
\end{equation}
when $\mu(T,E_\bullet,\underline w)=0$. By \eqref{eq:mu} this is when $w_\alpha\ge0$ and $w_\beta\le0$, i.e.
\beq{eq:admissible}
\Big[w_i>0\so E_i\subseteq\ker\beta\Big]\ \text{ and }\ \Big[w_j<0\so\im\alpha\subseteq E_{j-1}\Big].
\eeq

\begin{prop}
For $\eps\ne0$ Schmitt's asymptotic (semi)stability \eqref{eq:stability} is
equivalent to the stability of Definition \ref{stble}.
\end{prop}

\begin{proof}
Given $G\subseteq F$ as in Definition \ref{stble} we use the filtration $0\ne G\subseteq F\subsetneq E$ with weights $\rk(E/F),\,0$ and $-\rk G$ on the graded pieces (omitting the middle piece if $G=F$). This satisfies \eqref{eq:admissible}. Then Schmitt's asymptotic (semi)stability \eqref{eq:stability} becomes
$$
 (\rk E/F)P_G-(\rk G)P_{E/F}\,=\,(\rk G)(\rk E/F)\(p\_G-p\_{E/F}\)\ (\le)\ 0.
$$
But this is the (semi)stability condition \eqref{stayble}.\medskip

So now assume \eqref{stayble} holds and we will prove Schmitt (semi)stability.
Take any nontrivial filtration satisfying \eqref{eq:balance} and \eqref{eq:admissible}. Writing
$x^+=\max(x,0)$ and $x^-=\min(x,0)$, define
\begin{equation}\label{AB}
 \begin{aligned}
 A_i &\=\rk(E_i)\bigl(w_i^+-w_{i+1}^+\bigr)\ \ge\ 0,\\
 B_j &\=\rk(E/E_j)\bigl(w_j^--w_{j+1}^-\bigr)\ \ge\ 0.
 \end{aligned}
\end{equation}
Rewriting \eqref{eq:balance} as $\sum w_i^+\rk(E_i/E_{i-1})=-\sum w_i^-\rk(E_i/E_{i-1})$ gives
\beqa
\sum A_i &=& \sum w_i^+(\rk E_i-\rk E_{i-1}) \\
&=& \sum w_i^-\big(\!\rk(E/E_i)-\rk(E/E_{i-1})\big)\=\sum B_i.
\eeqa
So let $A>0$ be this sum $\sum A_i=\sum B_i$. By a similar argument, replacing $\rk(E_i/E_{i-1})$ by $P_{E_i/E_{i-1}}$, 
\beq{wP}
\begin{aligned}
{\sum}_i w_iP_{E_i/E_{i-1}} &\= {\sum}_i w_i^+P_{E_i/E_{i-1}}+{\sum}_j w_j^-P_{E_j/E_{j-1}} \\
&\= {\sum}_i(w_i^+-w^+_{i+1})P_{E_i}+{\sum}_j(w_{j+1}^--w_j^-)P_{E/E_j} \\
&\= {\sum}_i A_i\;p\_{E_i}-{\sum}_j B_j\;p\_{E/E_j} \\
&\= \frac{{\sum}_jB_j}A{\sum}_i A_i\;p\_{E_i}-\frac{{\sum}_iA_i}A{\sum}_j B_j\;p\_{E/E_j} \\
&\= \frac1A\,{\sum}_{i,j}A_iB_j\big(p\_{E_i}-p\_{E/E_j}\big).
\end{aligned}
\eeq
If a coefficient $A_iB_j$ is nonzero it is strictly positive, so $w_i>0>w_{j+1}$ by \eqref{AB}. Therefore $i\le j$ so $E_i\subseteq E_j$ and, by \eqref{eq:admissible},
$$
0\,\ne\,E_i\,\subseteq\,\ker\beta\ \text{ and }\ \im\alpha\,\subseteq\,E_j\,\subsetneq\,E.
$$
Thus (semi)stability \eqref{stayble} gives $p\_{E_i}-p\_{E/E_j}\,(\le)\,0$ and so $\sum_i w_iP_{E_i/E_{i-1}}\,(\le)\,0$ by \eqref{wP}. But this is Schmitt's asymptotic (semi)stability \nolinebreak \eqref{eq:stability}.
\end{proof}

\subsection{Boundedness and the GIT problem}
By \cite[Proposition~3.2.2]{S2} the sheaves $E$ underlying asymptotically semistable tensors of the form \eqref{eq:schmitt} form a bounded family. So there exists a uniform $N\gg0$ such that the $E(N)$ are generated by their global sections and $H^{\ge1}(E(N))=0$. Fix $V:=\C^{P_E(N)}\cong H^0(E(N))$, so the sheaves $E$ are equivalent to $SL(V)$ orbits in the Quot scheme of quotients of $V\otimes\cO_S(-N)$ with the given Chern classes. Let $Q$ be the locus of \emph{torsion free} quotients $E$ with $V\rt\sim H^0(E(N))$.

Over $Q$ Schmitt constructs a projectivised parameter space $T_Q\to Q$ of tensors \eqref{eq:schmitt} \emph{up to scale}. He then takes the GIT quotient $T_Q/\!\!/\_{\!\!\;\delta\,}SL(V)$. Here, as before, we take $\delta(n)=Cn$ for $C\gg0$ sufficiently large to apply \cite[Theorem 3.3.1]{S2} so that his asymptotic (semi)stability coincides with $\delta$-(semi)stability.

By \cite[Theorem~1.5.1]{S1} (with one sheaf $E$, so $\sigma_v=1$ and
character parameter $\eta_v=0$) we get a projective moduli scheme of
$\delta$-semistable tensors $T$ of type \eqref{eq:schmitt}. Its
fixed-determinant locus $[\det E]=[L]$ is a closed fibre over $\Pic(S)$, so it is also projective.

\subsection{A finite map} We now basechange Schmitt's construction by the finite forgetful map $(\alpha,\beta,\eps)\mapsto T$ of \eqref{eq:schmitt}.
Over the Quot scheme $Q$ we form the relative Hom schemes for
\[
 \epsilon\colon L\To\det\cE,\quad
 \alpha\colon \cO\To\cE,\quad
 \beta\colon \cE\To\det\cE\otimes K_S\otimes L^{-1}.
\]
Imposing \eqref{eq:relations} (scheme-theoretically, in this family) gives an affine cone $F_Q\to Q$ of fields. Removing the zero section and dividing by the weighted $\C^*$ action \eqref{eq:positiveweights} induced by scalar automorphisms of the sheaves $E$ gives the weighted projective cone $\PP(F_Q)\to Q$. The family version of the map \eqref{eq:schmitt} defines a finite morphism
\beq{finite}
\PP(F_Q)\To T_Q, \qquad (\alpha,\beta,\eps)\,\Mapsto\,\big[\alpha^{\otimes d},\ \beta^{\otimes r}\,,\epsilon^{\otimes(r-1)}\big]
\eeq
of schemes which are projective over $Q$.

Pulling back Schmitt's $SL(V)$-linearisation along \eqref{finite} preserves (semi)\-stability and gives a
finite morphism of GIT quotients, as in the last step of
\cite[Section 2.2]{S1}. So we get a projective GIT quotient
$$
M^{ss}\ :=\ \PP(F_Q)\big/\!\!\big/_{\!\!\;\delta}\,SL(V)
$$
which is a finite cover of its image in his moduli space of tensors $T_Q/\!\!/\_{\!\!\;\delta\,}SL(V)$.

\subsection{The determinant marking}\label{dete}
We claim every (semistable) point of the quotient has $\eps\ne0$. Indeed we have already observed that the equation \eqref{eq:relations} forces a closed point $(E,\alpha,\beta,0)$ of $\PP(F_Q)$ to have at least one of $\alpha,\beta$ zero; therefore precisely one of them is nonzero. Thus there is a one-parameter subgroup of $SL(E_\eta)=SL(r)$ which sends it to zero, so the corresponding $\mu(T,E_\bullet,\underline w)$ is negative and $(E,\alpha,\beta,0)$ is strictly unstable.

Since $L$ and $\det E$ have the same first Chern class $\eps\ne0$ implies that $\eps$ is an isomorphism. Thus $M^{ss}$ sits over $[L]\in\Pic(S)$ and is a good moduli space of the quadruples of Section \ref{intro}.

The corresponding moduli stack is $\cM^{ss}=F_Q^{ss}/GL(V)$, whose product with $S$ carries a universal family. Its stable locus $\cM^s\subseteq\cM^{ss}$ is a separated Deligne-Mumford stack which represents the moduli functor of quadruples of Theorem \ref{msp}.

\section{Different forms of the stability condition} \label{app2}
In this Section we give a number of different formulations of the (semi)\-stability condition of Definition \ref{stble}, relating it to conditions already in the literature. (A further reformulation in terms of sheaves on Calabi-Yau fourfolds is discussed in Section \ref{CY4}.)

For now we deal only  with semistability; for the strict stability condition $p\_G<p\_{E/F}$ see Section \ref{stricts}. First recall from Definition \ref{stble} that
the semistability condition for $(E,\alpha,\beta,\eps)$ is
$$
p\_G\ \le\ p\_{E/F}
$$
for every choice of nonzero saturated proper\footnote{Proper means $F\subsetneq E$.} subsheaves of $E$,
$$
G\,\subseteq\,F\ \text{ with }\ G\,\subseteq\,\ker\beta\ \text{ and }\ \im\alpha\,\subseteq\,F.
$$
Also recall that the condition $(\alpha\circ\beta)_0=0$ forces one of $\alpha,\,\beta$ to vanish at any closed point $(E,\alpha,\beta,\eps)$ of moduli space.  If it is $\alpha=0$ we can obviously drop the $\im\alpha\subseteq F$ condition; if it is $\beta=0$ we can drop $G\subseteq\ker\beta$. We claim that in both cases we can also drop the $G\subseteq F$ and saturated conditions.

\begin{prop}\label{ssab}
The quadruple $(E,\alpha,\beta,\eps)$ is semistable if and only if
$$
p_G\ \le\ p_{E/F}
$$
for all nonzero proper subsheaves $F,G\subset E$ with $G\subseteq\ker\beta$ and 
$\im\alpha\subseteq F$.
\end{prop}

\begin{proof}
The given conditions clearly imply semistability.

Conversely suppose $(E,\alpha,\beta,\eps)$ is semistable, and choose nonzero proper subsheaves $F,G\subset E$ with $G\subseteq\ker\beta$ and $F\supseteq\im\alpha$. To prove $p\_G\le p\_{E/F}$ it is sufficient to prove $p\_{\widehat G}\le p\_{\widehat{E/F}}$\;, so we assume $F,G$ are saturated in $E$.

Applying semistability to
(a) $G\cap F\subseteq F\subseteq E$ and to (b) $G\subseteq\widehat{G+F}\subseteq E$, and using (c) the exact sequence $0\to G/(G\cap F)\to E/F\to E/(G+F)\to0$,
\beqa
\(\!\rk G+\rk E/\widehat{G+F}\)\,p\_G &\stackrel{\rm (b)}\le& P_G+P_{E/\widehat{G+F}} \\
&\le& P_G+P_{E/(G+F)} \\
&\stackrel{\rm (c)}=& P_{G\cap F}+P_{E/F} \\
&\stackrel{\rm (a)}\le& \(\!\rk(G\cap F)+\rk(E/F)\)\,p\_{E/F\,}.
\eeqa
But by (c) again the coefficients on both sides are the same, so $p\_G\le p\_{E/F}$, proving the condition holds.
\end{proof}

In particular, on the $\alpha$ branch, semistability of $(E,\alpha,0,\eps)$ can be rephrased as $p_G\le p_{E/F}$ for all nonzero proper subsheaves $F,G\subset E$ with $\im\alpha\subseteq F$.

And on the $\beta$ branch, semistability of $(E,0,\beta,\eps)$ is $p_G\le p_{E/F}$ for all nonzero proper subsheaves $F,G\subset E$ with $G\subseteq\ker\beta$.

We can rephrase this again using the standard notation
\beq{maxmin}
p_{\max}(F)\ :=\ \max_{0\ne F'\subseteq F}p\_{F'}, \qquad
p_{\min}(F)\ :=\ \min_{F\to\hspace{-2.5mm}\to Q'\ne0}p\_{Q'}
\eeq
which by convention are $-\infty$ and $+\infty$ respectively when $F=0$.

\begin{cor}
Semistability is equivalent to $p_{\max}\(\!\ker\beta\)\le p_{\min}\(E/\,\widehat{\im\alpha}\)$.
\end{cor}

\begin{proof}
Since $p_{\min}\(E/\im\alpha\)=p_{\min}\(E/\,\widehat{\im\alpha}\)$ the given condition clearly implies that $p\_G\le p\_{E/F}$ for all $G\subseteq\ker\beta$ and $F\supseteq\im\alpha$.

Conversely, if the latter condition holds then maximising over $G$ and minimising over $F$ gives
$p_{\max}\(\!\ker\beta\)\le p_{\min}\(E/\im\alpha\)$.
\end{proof}

Thus on the $\alpha$ branch semistability of $(E,\alpha,0,\eps)$ means 
\beq{ssa}
p_{\max}(E)\ \le\ p_{\min}\(E/\im\alpha\),
\eeq
while on the $\beta$ branch semistability of $(E,0,\beta,\eps)$ means 
\beq{ssb}
p_{\max}\(\!\ker\beta\)\ \le\ p_{\min}(E).
\eeq

\subsection*{Bradlow semistability of pairs}
There is a notion of ``$\delta$-Bradlow (semi)\-stability" for pairs like $(E,\alpha)$, as used in \cite{M1, M2} for instance. It depends on a choice of parameter\,---\,a polynomial $\delta\in\Q[n]$ which is $\ge0$.

Since this moduli problem has no $\eps$ marking the determinant, $\alpha$ is projectivised\,---\,it is only defined up to scale as explained in Footnote \ref{epsfootnote}. The moduli space of pairs can be thought of as the moduli space of triples $(E,\alpha,\eps)$ modulo the $\C^*$ action \eqref{acshun}; see also Section \ref{strong}. From this point of view $\delta$ is a choice of linearisation, stability condition or level of the moment map for this $\C^*$ action.

We next show that our notion of semistability \eqref{ssa} for triples is ``\emph{the union over all $\delta\ge0$ of $\delta$-Bradlow semistability for pairs}". That is, $(E,\alpha,\eps)$ is semistable if and only if $(E,\alpha)$ is $\delta$-Bradlow semi\-stable for \emph{some} $\delta\ge0$.

\begin{prop} \label{ssprop}
The semistability \eqref{ssa} of $(E,\alpha,0,\eps)$ is equivalent to the existence of a polynomial $\Q[n]\ni\delta\ge0$ such that $(E,\alpha)$ is Bradlow $\delta$-semistable, i.e.
\beq{ss2}
 \frac{P_F+\eta\_F\;\delta}{\rk F}
 \ \le\ \frac{P_E+\delta}{\rk E}\,,
 \qquad\text{where }
 \eta\_F\ :=\ \begin{cases}1,&F\supseteq\im\alpha,\\
 0,&F\not\supseteq\im\alpha,
 \end{cases}
\eeq
for every nonzero proper subsheaf $F\subset E$.
\end{prop}

\begin{proof}
First we deal with the case $\alpha=0$. Then $\eta\_F=1$ and \eqref{ss2} implies $p_F\le p_E$ and so $p_{\max}(E)\le p\_E$, which is Gieseker semistability for $E$. Conversely Gieseker semistability implies \eqref{ss2} for $\delta=0$. So we may now assume $\alpha\ne0$.

Inserting something in the middle of the semistability inequality \eqref{ssa} $p_{\max}(E)\le p_{\min}(E/\im\alpha)$ shows it is equivalent to the existence of a polynomial $\delta\ge0$ such that
$$
p_{\max}(E)\ \le\ p_E+\delta/r\ \le\ p_{\min}(E/\im\alpha).
$$
(Here $\delta\ge0$ because $p_{\max}(E)\ge p_E$.) The first inequality is equivalent to 
\beq{etaF0}
p(F)\ \le\ p(E)+\delta/r \quad\text{for all }F\,\subseteq\,E.
\eeq
The second inequality is equivalent to
\begin{alignat}{3} \label{etaF1}
&& p\_E+\delta/r\ &\le\ p(Q) && \quad\text{for all }E/\im\alpha\onto Q, \\
&\iff\quad & (P_E+\delta)\rk Q\ &\le\ P_Q\rk E \nonumber \\
&\iff\quad & \!\!(P_E-P_Q+\delta)\rk E\ &\le\ (P_E+\delta)\rk F \notag \\
&\iff\quad & \frac{P_F+\delta}{\rk F}\ &\le\ \frac{P_E+\delta}{\rk E}
&& \quad\text{for all }\im\alpha\subseteq F\subseteq E. \nonumber
\end{alignat}
Here $Q$ and $F$ are equivalent by setting $F$ to be the kernel of the composition $E\to E/\im\alpha\to Q$ and $Q$ to be the cokernel of $F\to E\to E/\im\alpha$. The rest is just manipulation using $P_F=P_E-P_Q$ and $\rk F=\rk E-\rk Q$.

So $(E,\alpha,\eps)$ is semistable if and only if \eqref{etaF1} holds for $F\supseteq\im\alpha$ \emph{and} the weaker condition \eqref{etaF0} holds when $F\not\supseteq\im\alpha$. But this is \eqref{ss2}.
\end{proof}

\begin{rmk} To calculate $p_{\max}(F)$ and $p_{\min}(F)$ \eqref{maxmin} we may restrict to saturated subsheaves $F'\subset F$ and torsion free quotients $F\onto Q'$. This is because replacing $F'$ by its saturation $\widehat{F'}$ and $Q'$ by $Q'/\!\op{torsion}$ increases $p(F')$ and decreases $p(Q')$. The torsion free quotients of $E/\im\alpha$ are the same as those of $E/\,\widehat{\im\alpha}$, so semistability \eqref{ssa} is equivalent to
$$
p_{\max}(E)\ \le\ p_{\min}\(E/\,\widehat{\im\alpha}\).
$$
Then repeating the proof of Proposition \ref{ssprop} with only saturated subsheaves $F$ and torsion free quotients $Q$ gives another equivalent formulation of semistability as the existence of some polynomial $\Q[n]\ni\delta\ge0$ such that
$$
 \frac{P_F+\eta\_F\delta}{\rk F}
 \ \le\ \frac{P_E+\delta}{\rk E}\,,
 \qquad\text{where }
 \eta\_F\ :=\ \begin{cases}1,&F\supseteq\widehat{\im\alpha},\\
 0,&F\not\supseteq\widehat{\im\alpha},
 \end{cases}
$$
for every nonzero proper saturated subsheaf $F\subset E$.
\end{rmk}

On the $\beta$ branch there is a very similar version of Bradlow semistability for the pairs $(E,\beta)$. The analogue of Proposition \ref{ssprop} is the following.

\begin{prop}
The semistability \eqref{ssb} of $(E,0,\beta,\eps)$ is equivalent to the existence of a polynomial $\Q[n]\ni\delta\ge0$ such that
\beq{del}
 \frac{P_G-\eps\_G\;\delta}{\rk G}
 \ \le\ \frac{P_E-\delta}{\rk E}\,,
 \qquad\text{where }
 \eps\_G\ :=\ \begin{cases}0,&G\subseteq\ker\beta,\\
 1,&G\not\subseteq\ker\beta,
 \end{cases}
\eeq
for every nonzero proper saturated subsheaf $G\subset E.\hfill\square$
\end{prop}

\subsection{Strict stability}\label{stricts}
We can replace some $\le$\;s by $<$\;s in the proof of Proposition \ref{ssab}, except when $G\cap F=0=E/(G+F)$; then each $\le$ is an equality. The upshot is that $(E,\alpha,\beta,\eps)$ is stable if and only if, for all nonzero proper subsheaves $F,G\subset E$ with $G\subseteq\ker\beta$ and $F\supseteq\im\alpha$, 
\begin{align*}
p\_G\ \le\ p\_{E/F} &\quad \text{if the composition $G\,\into\,E\,\onto\,E/F$ is an isomorphism,} \\
p\_G\ <\ p\_{E/F} &\quad \text{otherwise.}
\end{align*}

\subsection*{The $\alpha$ branch}
So we have to treat the case $E=F\oplus G$ differently.
Analysing what the first condition above implies when applied to subsheaves of $E$ other than $F,G$, we find an equivalent way of expressing stability.
Namely, $(E,\alpha,0,\eps)$ is stable if and only if either
$$
p\_G\ <\ p\_{E/F}\,\text{ for all nonzero proper subsheaves $F,G\subset E$ with }F\supseteq\im\alpha
$$
or $E=F\oplus G$ (with $F\ne0\ne G$) and $\alpha=(\alpha_1,0)\ne0$ with 
$$
G\,\text{ Gieseker stable and }\,p_{\max}(F)\ <\ p\_G\ <\ p_{\min}(F/\,\widehat{\im\alpha_1}\;).
$$
Similarly there is a stable version of Proposition \ref{ssprop}. Defining $\delta$-Bradlow stability by using $<$ in the inequality \eqref{ss2}, we find $(E,\alpha,0,\eps)$ is stable if and only if either
$$
(E,\alpha)\,\text{ is $\delta$-Bradlow stable for some }\delta\,\ge\,0,
$$
or $E=F\oplus G$ and $\alpha=(\alpha_1,0)$ with
\begin{multline*}
\delta\,:=\,\rk(F)(p_G-p_F)\,>0\,\text{ and }\\
(F,\alpha_1)\text{ is $\delta$-Bradlow stable and $G$ is Gieseker stable}.
\end{multline*}

\subsection*{The $\beta$ branch}
Similarly $(E,0,\beta,\eps)$ is stable if and only if either
$$
p\_G\ <\ p\_{E/F}\,\text{ for all nonzero proper subsheaves $F,G\subset E$ with }G\subseteq\ker\beta
$$
or $E=F\oplus G$ (with $F\ne0\ne G$) and $\beta=(\beta_1,0)\ne0$ with 
$$
G\,\text{ Gieseker stable and }\,p_{\max}(\ker\beta_1)\ <\ p\_G\ <\ p_{\min}(F).
$$
And if we define strict $\delta$-stability of a pair $(E,\beta)$ by the strict version of the inequality \eqref{del}, with $<$ replacing $\le$, then we find that $(E,0,\beta,\eps)$ is stable if and only if either
$$
(E,\beta)\,\text{ is $\delta$-Bradlow stable for some }\delta\,\ge\,0,
$$
or $E=F\oplus G$ and $\beta=(\beta_1,0)$ with
\begin{multline*}
\delta\,:=\,\rk(F)(p_F-p_G)\,>0\,\text{ and }\\
(F,\beta_1)\text{ is $\delta$-Bradlow stable and $G$ is Gieseker stable}.
\end{multline*}

\subsection*{Rank 2}
In this paper our main interest is in Chern classes for which  stable\,=\,semistable, so that $\cM^s$ is a \emph{projective} Deligne-Mumford stack.

\begin{lem} If $r=2$ and $\gcd\(2,\,c_1(L) \cdot H,\,\chi(E)\) = 1$ then semistable triples are stable, so $\cM^s$ is projective.
\end{lem}

\begin{proof}
If $(E,\alpha,\beta,\eps)$ is strictly semistable there is a pair of nonzero proper saturated subsheaves $G\subseteq F\subsetneq E$ with $G\subseteq\ker\beta,\,F\supseteq\im\alpha$ and
$$
p\_G\=p\_{E/F}.
$$
Both subsheaves have rank one, so saturation forces $G=F$. Therefore
$P_E=2P_F$ so taking linear and constant coefficients shows $c_1(L).H$ and $\chi(E)$  are even.
\end{proof}

\enlargethispage{\baselineskip}
\section{Calabi-Yau fourfold description}\label{CY4}
The $(-2)$-shifted symplectic structure on $\cM^s$ of Section \ref{-2sss} suggests describing it as a moduli space of (decorated) sheaves on a Calabi-Yau fourfold. The obvious thing to try is a spectral construction, which produces eigensheaves of endomorphisms on a bigger space. Since $\alpha,\beta$ are not endomorphisms of $E$, our construction is somewhat forced (and indeed ultimately only works for the $U(r)$ monopole moduli space, narrowly failing for $PU(r)$ as we explain below). We instead consider $\alpha,\,\beta$ as endomorphisms of $F:=\cO_S\oplus E$ by setting
\beqa
A &=& \mat{0&0\\ \alpha&0}\colon \ \cO_S\oplus E\To\cO_S\oplus E, \\
B &=& \mat{0&\beta\\0&0}\colon \ \cO_S\oplus E\To(\cO_S\oplus E)\otimes K_S.
\eeqa
The first makes the $\cO_S$-module $F$ into a $\Sym\udot\cO_S\cong\cO_S[x]$ module, with $x$ acting as $A$. The second makes $F$ into a $\Sym\udot K_S^{-1}=\cO_S\oplus K_S^{-1}\oplus K_S^{-2}\oplus\dots$-module. The two actions commute when $\alpha\circ\beta=0=\beta\circ\alpha$, so together they define an action of $\Sym\udot\(\cO_S\oplus K_S^{-1}\)$ on $F$. Taking Spec, this is equivalent to an (eigen-)sheaf $\cF$ on the local Calabi-Yau fourfold
$$
X\ :=\ \Spec\Sym\udot\(\cO_S\oplus K_S^{-1}\)\=\op{Tot}(\cO_S\oplus K_S)\=\C\times\op{Tot}K_S\rt\pi S
$$
such that $\pi_*\;\cF=F=\cO_S\oplus E$.

Now let $\C^*$ act on $X$ (preserving its holomorphic 4-form) by weights $(-1,1)$ on $\cO_S\oplus K_S$ and on $F=\cO_S\oplus E$ by weights $(0,1)$. Then $F$ is a graded sheaf from which we can recover $E$ by taking weight 1 parts. Thus $(\alpha,\beta)$ are $\C^*$-invariant and $\cF$ becomes a $\C^*$-equivariant sheaf on $X$. In fact this gives an equivalence between
\begin{enumerate}
\item triples $(E,\alpha,\beta)$ on $S$ satisfying $\alpha\circ\beta=0$
\end{enumerate}
and pairs $(\cF,\tau)$ on $X$, where
\begin{enumerate}
\item[(2)] $\cF$ is a $\C^*$-equivariant sheaf on $X$ and
\item[(3)] $\tau\colon \cO_S\rt\sim(\pi_*\;\cF)^{\C^*}$ is an isomorphism to the weight $0$ part of $\pi_*\;\cF$.
\end{enumerate}
The correspondence extends to subtriples of $(E,\alpha,\beta)$\,---\,or equivalently subsheaves of $F$ preserved by $A$ and $B$\,---\,and equivariant subsheaves of $\cF$, so any stability condition on $(E,\alpha,\beta)$ is easily translated to one on $\cF$.

Thus we get a description of the $U(r)$ moduli space of triples (1) on $S$ as a moduli space of $\C^*$-equivariant pairs $(\cF,\tau)$ (2,\,3) on the Calabi-Yau fourfold $X$.

Including also a framing $\eps\colon L\to\det(\pi_*\;\cF)$ in the latter moduli space makes the result \emph{very} close to our $PU(r)$ moduli space $\cM^s$. Its underlying classical scheme has the same closed points but is slightly smaller than $\cM^s$ since the condition $\alpha\circ\beta=0$ is strictly stronger than the one $(\alpha\circ\beta)\_0=0$ which holds in $\cM^s$, as observed in Footnote \ref{fn1}. It would be interesting to understand or resolve this discrepancy.\medskip

We can understand the Calabi-Yau fourfold perspective from a physics point of view from engineering $\mathcal{N}=2$ supersymmetric Yang-Mills in 10-dimensional string theory using $r$ 4-dimensional D3-branes intersecting with an 8-dimensional 7-brane, explored first by \cite{Se, BDS, BDFLM}. The four hypermultiplet scalars parametrize the position of the D3-brane within the 7-brane, while the mass $m$ corresponds to the separation between the D3- and 7-branes in the remaining two directions. In the context of this paper, the Euclidean D3-brane is supported on the surface $S$, while the 7-brane extends on the local Calabi-Yau fourfold $\cO_S \oplus K_S\to S$. Brane systems on Calabi-Yau fourfolds are widely studied, see for example \cite{BFT, NP}. An alternative setting is the two-dimensional $\cN=(0,2)$ quiver theory of D1-branes placed at a Calabi--Yau fourfold singularity. The quiver gauge theory includes Fermi multiplets and their conjugates, which correspond to $\operatorname{Ext}^2$ modes paired by Serre duality \cite[(2.17)--(2.19)]{CGS}, giving a physical interpretation of the
symmetric pairing on the obstruction space induced by the
$(-2)$-shifted symplectic form.

\enlargethispage{\baselineskip}

\bigskip
\noindent \begin{tabular}{ll}
{\tt{m.kool1@uu.nl}} & {\tt{jan.manschot@tcd.ie}} \smallskip \\
Department of Mathematics & School of Mathematics \\
Utrecht University & \& Hamilton Mathematical Institute \\
PO Box 80010 & Trinity College Dublin \\
3508 TA Utrecht & College Green, Dublin \\
The Netherlands & Ireland \\ \\
{\tt{richard.thomas@imperial.ac.uk}}\smallskip \\
Department of Mathematics \\
Imperial College London \\
London SW7 2AZ \\
United Kingdom
\end{tabular}


\begin{thebibliography}{PTVV}


\bibitem[AFM1]{AFM1} J.~Aspman, E.~Furrer and J.~Manschot, \emph{Topological twists of massive SQCD, Part I}, Lett. Math. Phys. \textbf{114} (2024), 62. \arXiv{2206.08943}.

\bibitem[AFM2]{AFM2} J.~Aspman, E.~Furrer and J.~Manschot, \emph{Topological twists of massive SQCD, Part II}, Lett. Math. Phys. \textbf{114} (2024), 98. \arXiv{2312.11616}.

\bibitem[BDS]{BDS}
T.~Banks, M.~R.~Douglas and N.~Seiberg,
\emph{Probing F theory with branes},
Phys. Lett. B \textbf{387} (1996), 278--281. \hepth{9605199}.

\bibitem[BF]{BF}
K.~Behrend and B.~Fantechi, \emph{The intrinsic normal cone}, Invent. Math. \textbf{128} (1997), 45--88. \href{https://arxiv.org/abs/alg-geom/9601010}{alg-geom/9601010}.

\bibitem[B$^+$]{BDFLM}
M.~Bertolini, P.~Di Vecchia, M.~Frau, A.~Lerda and R.~Marotta,
\emph{N=2 gauge theories on systems of fractional D3/D7 branes},
Nucl. Phys. B \textbf{621} (2002), 157--178. \hepth{0107057}.

\bibitem[Boj]{Boj} A. Bojko, \emph{Hilbert schemes of points on Calabi–Yau 4-folds via wall-crossing}, Adv. Math. \textbf{448} (2024), 109715. \arXiv{2102.01056}.

\bibitem[BKLT]{BKLT} A. Bojko, N. Kuhn, H. Liu and F. Thimm, \emph{Wall-crossing for equivariant DT4 invariants}, \arXiv{2608.23515}.

\bibitem[BFT]{BFT}
G.~Bonelli, N.~Fasola and A.~Tanzini,
\emph{Defects, nested instantons and comet-shaped quivers},
Lett. Math. Phys. \textbf{111} (2021), 34.
\arXiv{1907.02771}.

\bibitem[BJ]{BJ} D.~Borisov and D.~Joyce, \emph{Virtual fundamental classes for moduli spaces of sheaves on Calabi-Yau four-folds}, Geom. Topol. \textbf{21} (2017), 3231--3311. \arXiv{1504.00690}.


\bibitem[BW]{BW}
J.~A. Bryan and R.~Wentworth,
\emph{The multi-monopole equations for K\"{a}hler surfaces},
Turkish J. Math. \textbf{20} (1996), 119--128.

\bibitem[Ca]{Ca} D.~Calaque, \emph{Shifted cotangent stacks are shifted symplectic}, Ann. Fac. Sci. Toulouse Math. \textbf{28} (2019), 67--90. \arXiv{1612.08101}.

\bibitem[CK]{CK} H.-l.~Chang and Y.-H.~Kiem, \textit{Poincar\'e invariants are Seiberg-Witten invariants}, Geom.~Topol.~\textbf{17} (2013), 1149--1163. \arXiv{1205.0848}.

\bibitem[CGS]{CGS}
C.~Closset, J.~Guo and E.~Sharpe,
\emph{B-branes and supersymmetric quivers in 2d},
JHEP \textbf{02} (2018), 051.
\arXiv{1711.10195}.

\bibitem[DGP]{DGP}
M.~Dedushenko, S.~Gukov and P.~Putrov,
\emph{Vertex algebras and 4-manifold invariants},
\arXiv{1705.01645}.

\bibitem[DKO]{DKO} M.~D\"urr, A.~Kabanov, and C. Okonek, \textit{Poincar\'e invariants}, Topol.~\textbf{46} (2007) 225--294. \mathAG{0408131}.

\bibitem[EGL]{EGL} G.~Ellingsrud, L.~G\"ottsche and M.~Lehn, \emph{On the cobordism class of the Hilbert scheme of a surface}, J. Algebraic Geom. \textbf{10} (2001), 81--100. \mathAG{9904095}.

\bibitem[FL1]{FL1} P.~Feehan and T.~Leness, \emph{PU(2) Monopoles, I: Regularity, Uhlenbeck Compactness, and Transversality}, JDG \textbf{49} (1998), 265--410. \href{http://arxiv.org/abs/dg-ga/9710032}{dg-ga/9710032}.

\bibitem[FL2]{FL2}
P.~Feehan and T.~Leness, \emph{An $SO(3)$-monopole cobordism formula relating
  Donaldson and Seiberg–Witten invariants}, Mem. AMS \textbf{256} (2018). \mathDG{0203047}.

\bibitem[FM]{FM} E.~Furrer and J.~Manschot, \emph{Universal Functions for Topological Correlators}, Annales Henri Poincar\'e (2026), 1--72. \arXiv{2602.20279}.

\bibitem[FS]{FS}
E.~Furrer and R.~K.~Singh,
\emph{SU($N$) QCD, four-manifolds and Segre numbers},
\arXiv{2610.03874}.

\bibitem[FMM]{FMM} E.~Furrer, J.~Manschot and G.~W.~Moore, \emph{Singularities of topologically twisted partition functions}. To appear (2026).

\bibitem[GKMT]{GKMT} N.~Garner, M.~Kool, J.~Manschot and Y.~Tanaka, \emph{Quantum field theory and four-manifolds: Perspectives from physics and geometry}, \arXiv{2610.30288}.

\bibitem[GT1]{GT1} A.~Gholampour and R.~P.~Thomas, \emph{Degeneracy loci, virtual cycles and nested Hilbert schemes I}, Tunis. J. Math. \textbf{2} (2020), 633--665. \arXiv{1709.06105}.

\bibitem[GT2]{GT2} A.~Gholampour and R.~P.~Thomas, \emph{Degeneracy loci, virtual cycles and nested Hilbert schemes II}, Compositio \textbf{156} (2020), 1623--1663. \arXiv{1902.04128}.

\bibitem[GK1]{GK1} L.~G\"ottsche and M.~Kool, \emph{Virtual refinements of the Vafa-Witten formula}, Comm. Math. Phys. \textbf{376} (2020), 1--49. \arXiv{1703.07196}.

\bibitem[GK2]{GK2} L.~G\"ottsche and M.~Kool, \emph{A rank 2 Dijkgraaf-Moore-Verlinde-Verlinde formula}, Commun. Number Theory Phys. \textbf{13} (2019), 165--201. \arXiv{1801.01878}.


\bibitem[GK3]{GK3} L.~G\"ottsche and M.~Kool, \emph{Virtual Segre and Verlinde numbers of projective surfaces}, J. Lond. Math. Soc. \textbf{106} (2022), 2562--2608. \arXiv{2007.11631}.

\bibitem[GNY1]{GNY1} L.~G\"ottsche, H.~Nakajima and K.~Yoshioka, \emph{Instanton counting and Donaldson invariants}, J. Differential Geom. \textbf{80} (2008), 343--390. \mathAG{0606180}.

\bibitem[GNY3]{GNY3} L.~G\"ottsche, H.~Nakajima and K.~Yoshioka, \emph{Donaldson = Seiberg-Witten from Mochizuki's formula and instanton counting}, Publ. Res. Inst. Math. Sci. \textbf{47} (2011), 307--359. \arXiv{1001.5024}.

\bibitem[GS]{GS} L.~G\"ottsche and W.~S\"orgel, \emph{Perverse sheaves and the cohomology of Hilbert schemes of smooth algebraic surfaces}, Math.~Ann.~\textbf{296} (1993), 235--245.





\bibitem[HPP1]{HPP1} S.~Hyun, J.~Park and J.-S.~Park, \emph{Spin-c Topological QCD}, Nucl. Phys. B \textbf{453} (1995), 199--224. \hepth{9503201}.

\bibitem[HPP2]{HPP2} S.~Hyun, J.~Park and J.-S.~Park, \emph{$N=2$ supersymmetric QCD and four manifolds: 1. The Donaldson and Seiberg-Witten invariants}, \hepth{9508162}.

\bibitem[JS]{JS} D.~Joyce and Y.~Song, \emph{A theory of generalized Donaldson-Thomas invariants}, Mem. Amer. Math. Soc. \textbf{217} (2012). \arXiv{0810.5645}.

\bibitem[KP1]{KP1} Y.-H.~Kiem and H.~Park, \emph{Localizing virtual cycles for Donaldson-Thomas invariants of Calabi-Yau 4-folds}, \arXiv{2012.13167}.

\bibitem[KP2]{KP2} Y.-H.~Kiem and H.~Park, \emph{Cosection localization via shifted symplectic geometry}, \arXiv{2504.19542}.


\bibitem[KMT]{KMT} M.~Kool, J.~Manschot and R.~P.~Thomas, \emph{The $PU(r)$ monopole equations on algebraic surfaces II}, in preparation.


\bibitem[Laa1]{Laa1} T.~Laarakker, \emph{Monopole contributions to refined Vafa-Witten invariants}, Geom. Topol. \textbf{24} (2020), 2781--2828. \arXiv{1810.00385}.

\bibitem[Laa2]{Laa2} T.~Laarakker, \emph{Vertical Vafa-Witten invariants}, Selecta Math. \textbf{27} (2021). \arXiv{1906.01264}.

\bibitem[LM1]{LM1} J.~Labastida and M.~Mari\~no, \emph{Non-Abelian Monopoles on Four-Manifolds}, Nucl. Phys. B \textbf{448} (1995), 373--398. \hepth{9504010}.

\bibitem[LM2]{LM2} J.~Labastida and M.~Mari\~no, \emph{Polynomial invariants for $SU(2)$ monopoles}, Nucl. Phys. B \textbf{456} (1995), 633--668. \hepth{9507140}.

\bibitem[LM3]{LM3} J.~Labastida and M.~Mari\~no, \emph{Twisted $N=2$ supersymmetry with central charge and equivariant cohomology}, Comm. Math. Phys. \textbf{185} (1997), 37--71. \hepth{9603169}.

\bibitem[Leh]{Leh} M.~Lehn, \emph{Chern classes of tautological sheaves on Hilbert schemes of points on surfaces}, Invent. Math. \textbf{136} (1999), 157--207. \mathAG{9803091}.

\bibitem[LNS]{LNS} A.~Losev, N.~Nekrasov and S.~L.~Shatashvili, \emph{Issues in topological gauge theory}, Nucl. Phys. B \textbf{534} (1998), 549--611. \hepth{9711108}.

\bibitem[LT]{LT} M.~L\"ubke and A.~Teleman, \emph{The universal Kobayashi-Hitchin correspondence on Hermitian manifolds}, Mem. Amer. Math. Soc. \textbf{183} (2006). \mathDG{0402341}.

\bibitem[MM]{MM}
J.~Manschot and G.~W.~Moore,
\emph{Topological correlators of $SU(2), N=2^*$ SYM on four-manifolds},
Adv. Theor. Math. Phys. \textbf{28} (2024),  407-597. \arXiv{2104.06492}.

\bibitem[MOP1]{MOP1} A.~Marian, D.~Oprea and R.~Pandharipande, \emph{Segre classes and Hilbert schemes of points}, Ann. Sci. \'Ec. Norm. Sup\'er. (4) \textbf{50} (2017), 239--267. \arXiv{1507.00688}.

\bibitem[MOP2]{MOP2} A.~Marian, D.~Oprea and R.~Pandharipande, \emph{The combinatorics of Lehn's conjecture}, J. Math. Soc. Japan \textbf{71} (2019), 299--308. \arXiv{1708.08129}.

\bibitem[MMP]{MMP}
M.~Mari\~{n}o, G.~W. Moore, and G.~Peradze, \emph{Superconformal invariance and the
  geography of four manifolds}, Commun. Math. Phys. \textbf{205} (1999), 691--735. \hepth{9812055}.

\bibitem[Mar]{Mar} E.~Markman, \emph{On the monodromy of moduli spaces of sheaves on $K3$ surfaces}, J. Algebraic Geom. \textbf{17} (2008), 29--99. \mathAG{0305042}.

\bibitem[M1]{M1} T.~Mochizuki, \emph{A theory of the invariants obtained from the moduli stacks of stable objects on a smooth polarized surface}, \mathAG{0210211}.

\bibitem[M2]{M2} T.~Mochizuki, \emph{Donaldson Type Invariants for Algebraic Surfaces: Transition of Moduli Stacks}, Lecture Notes in Math. \textbf{1972}, Springer, 2009.

\bibitem[MW]{MW} G.~W.~Moore and E.~Witten, \emph{Integration over the $u$ plane in Donaldson theory}, Adv. Theor. Math. Phys. \textbf{1} (1997), 298--387. \hepth{9709193}.

\bibitem[NP]{NP}
N.~Nekrasov and N.~Piazzalunga,
\emph{Global Magni4icence, or: 4G Networks},
SIGMA \textbf{20} (2024), 106.
\arXiv{2306.12995}.

\bibitem[Nes]{Nes} D.~Nesterov, \emph{Enumerative mirror symmetry for moduli spaces of Higgs bundles and S-duality}, \arXiv{2302.08379}.

\bibitem[Obe]{Obe} G.~Oberdieck, \emph{Universality of descendent integrals over moduli spaces of stable sheaves on $K3$ surfaces}, SIGMA \textbf{18} (2022), 076. \arXiv{2201.03833}.

\bibitem[OT1]{OT1} J.~Oh and R.~P.~Thomas, \emph{Counting sheaves on Calabi-Yau 4-folds, I}, Duke Math. J. \textbf{172} (2023), 1333--1409. \arXiv{2009.05542}.

\bibitem[OT2]{OT2} J. Oh and R. P. Thomas, {\em Counting sheaves on Calabi-Yau 4-folds, II}, to appear in JDG (2027). \arXiv{2305.16441}.

\bibitem[OST]{OST} C.~Okonek, A.~Schmitt and A.~Teleman, \emph{Master spaces for stable pairs}, Topology \textbf{38} (1999), 117--139. \href{https://arxiv.org/abs/alg-geom/9607015}{alg-geom/9607015}.


\bibitem[OkTe]{OkTe} C.~Okonek and A.~Teleman, \emph{Quaternionic Monopoles}, Comm. Math. Phys. \textbf{180} (1996), 363--388. \href{https://arxiv.org/abs/alg-geom/9505029}{alg-geom/9505029}.


\bibitem[PTVV]{PTVV} T.~Pantev, B.~To\"en, M.~Vaqui\'e and G.~Vezzosi, \emph{Shifted symplectic structures}, Publ. Math. Inst. Hautes \'Etudes Sci. \textbf{117} (2013), 271--328. \arXiv{1111.3209}.

\bibitem[PT]{PT} V.~Pidstrigach and A.~Tyurin, \emph{Localisation of the Donaldson's Invariants along Seiberg--Witten Classes}, \href{http://arxiv.org/abs/dg-ga/9507004}{dg-ga/9507004}.

\bibitem[S1]{S1} A.~Schmitt, \emph{Moduli for decorated tuples of sheaves and representation spaces for quivers}, Proc. Indian Acad. Sci. Math. Sci. \textbf{115} (2005), 15--49. \mathAG{0401173}.

\bibitem[S2]{S2} A.~Schmitt, \emph{Global boundedness for decorated sheaves}, Int. Math. Res. Not. \textbf{2004} (2004), 3637--3671. \mathAG{0405418}.

\bibitem[Se]{Se}
A.~Sen, \emph{F theory and orientifolds,}
Nucl. Phys. B \textbf{475}, 562--578 (1996).
\hepth{9605150}


\bibitem[STV]{STV} T.~Sch\"urg, B.~To\"en and G.~Vezzosi, \emph{Derived algebraic geometry, determinants of perfect complexes, and applications to obstruction theories for maps and complexes}, J. reine angew. Math. \textbf{702} (2015), 1--40. \arXiv{1102.1150}.

\bibitem[SW]{SW}
N.~Seiberg and E.~Witten,
\emph{Monopoles, duality and chiral symmetry breaking in N=2 supersymmetric QCD},
Nucl. Phys. B \textbf{431} (1994), 484--550. \hepth{9408099}.

\bibitem[TT1]{TT1} Y.~Tanaka and R.~P.~Thomas, \emph{Vafa-Witten invariants for projective surfaces I: stable case}, J. Algebraic Geom. \textbf{29} (2020), 603--668. \arXiv{1702.08487}.

\bibitem[TT2]{TT2} Y.~Tanaka and R.~P.~Thomas, \emph{Vafa-Witten invariants for projective surfaces II: semistable case}, Pure Appl. Math. Q. \textbf{13} (2017), 517--562. \arXiv{1702.08488}.

\bibitem[T]{T} A.~Teleman, \emph{Non-abelian Seiberg-Witten theory and stable oriented pairs}, Int. J. Math. \textbf{8} (1997), 507--535. \href{https://arxiv.org/abs/alg-geom/9609020}{alg-geom/9609020}.

\bibitem[TVa]{TVa} B.~To\"en and M.~Vaqui\'e, \emph{Moduli of objects in dg-categories}, Ann. Sci. \'Ec. Norm. Sup\'er. \textbf{40} (2007), 387--444. \mathAG{0503269}.

\bibitem[VW]{VW} C.~Vafa and E.~Witten, \emph{A strong coupling test of $S$-duality}, Nucl. Phys. B \textbf{431} (1994), 3--77. \hepth{9408074}.

\bibitem[Voi]{Voi} C.~Voisin, \emph{Segre classes of tautological bundles on Hilbert schemes of surfaces}, Algebr. Geom. \textbf{6} (2019), 186--195. \arXiv{1708.06325}.

\bibitem[Wit1]{Wit1} E.~Witten, \emph{Topological quantum field theory}, Comm. Math. Phys. \textbf{117} (1988), 353--386.

\bibitem[Wit2]{Witten:1994cg} E.~Witten, \emph{Monopoles and four manifolds}, Math. Res. Lett. \textbf{1} (1994), 769--796. \hepth{9411102}.

\bibitem[Yos]{Yos} K.~Yoshioka, \emph{Moduli of stable sheaves on abelian surfaces}, Math.~Ann.~\textbf{321} (2001), 817--884. \mathAG{0009001}.
\end{thebibliography}
\end{document}